\documentclass[11pt,a4paper,leqno]{amsart}
\usepackage[width=157.75mm,height=243mm,centering,headsep=16pt]{geometry}
\usepackage{amsmath,amssymb,mathrsfs,mathtools,bm}
\usepackage{graphicx,booktabs,multirow,needspace,tikz}
\usepackage{microtype,cite,xurl,aliascnt}
\usepackage[hidelinks,bookmarksnumbered,bookmarksdepth=2]{hyperref}
\usepackage[capitalize,nameinlink,noabbrev]{cleveref}

\newtheorem{theorem}{Theorem}[section]
\newaliascnt{lemma}{theorem}
\newtheorem{lemma}[lemma]{Lemma}
\aliascntresetthe{lemma}
\newaliascnt{proposition}{theorem}
\newtheorem{proposition}[proposition]{Proposition}
\aliascntresetthe{proposition}
\newaliascnt{corollary}{theorem}
\newtheorem{corollary}[corollary]{Corollary}
\aliascntresetthe{corollary}
\numberwithin{equation}{section}

\makeatletter
\renewcommand{\l@section}{\@tocline{1}{1pt}{0pt}{2em}{\bfseries}}
\renewcommand{\l@subsection}{\@tocline{2}{0pt}{2em}{2.7em}{}}
\makeatother
\allowdisplaybreaks[2]

\newcommand{\R}{\mathbb R}
\newcommand{\C}{\mathbb C}
\newcommand{\Z}{\mathbb Z}
\newcommand{\Sp}{\mathbb S}
\newcommand{\ii}{\mathrm i}
\newcommand{\dd}{\,\mathrm d}
\newcommand{\eps}{\varepsilon}
\newcommand{\ov}{\overline}
\newcommand{\cR}{\mathcal R}
\newcommand{\re}{\operatorname{Re}}
\newcommand{\im}{\operatorname{Im}}

\title[Nonuniqueness in inverse scattering: II. Homogeneous media]{Nonuniqueness in inverse scattering\\
  from a~single~plane~wave: II. Homogeneous media}
\author[C. Wu]{Chengyu Wu}
\address[Chengyu Wu]{School of Mathematical Sciences, Beihang University,
  Beijing 100191, China, and
  School of Mathematics and Statistics,
  Xi'an Jiaotong University, Xi'an 710049, Shaanxi, China}
\email{\href{mailto:wucy99@stu.xjtu.edu.cn}{wucy99@stu.xjtu.edu.cn}}
\author[J. Yang]{Jiaqing Yang}
\address[Jiaqing Yang, corresponding author]{School of Mathematics and
  Statistics, Xi'an Jiaotong University, Xi'an 710049, Shaanxi, China}
\email{\href{mailto:jiaq.yang@mail.xjtu.edu.cn}{jiaq.yang@mail.xjtu.edu.cn}}
\thanks{Supported by the National Natural Science Foundation of China (Grant No.~12571460).}
\hypersetup{
  pdftitle={Nonuniqueness in inverse scattering from a single plane wave: II. Homogeneous media},
  pdfauthor={Chengyu Wu and Jiaqing Yang}
}

\begin{document}
\raggedbottom
\begin{abstract}
A longstanding question in inverse scattering is whether the far-field
pattern of a single plane wave at fixed frequency determines the
shape of a homogeneous penetrable medium with known material parameters.
We give a negative answer for \(d=2,3\).
Fix an incident plane wave, a transmission coefficient \(\lambda>0\)
and \(L>1\). For every sufficiently large refractive index \(q\),
we construct two media with the same parameters \(q,\lambda\) and
the same far-field pattern, nonzero in every direction.
They occupy nonsimilar strictly convex domains \(D_1\Subset D_2\)
with \(L\overline{D_1}\subset D_2\).
Moreover, keeping the wave and material parameters fixed, we can
vary the pair so that \(|D_1|\) increases strictly and the common
pattern traces a regular injective \(C^1\) curve.
To construct the pair, we rescale the problem and normalize the
total field to retain the monopole and dipole modes at zero exterior
wavenumber. We choose two concentric balls whose exterior fields
agree in both limiting modes and whose radii allow us to solve the
linearized equations at every angular order.
Exponential weights offset the growth of high angular modes under
inward continuation. For small positive values of the rescaled
exterior wavenumber, we then solve the nonlinear matching equations
by contraction. In this way we deform both boundaries simultaneously
so that the two far-field patterns agree exactly for the prescribed
plane wave.
\end{abstract}
\maketitle

{\small\setlength{\baselineskip}{10pt}\tableofcontents}
\newpage

\section{Introduction}\label{sec:intro}
\subsection{The inverse problem and the main results}\label{sec:problem}
For a single incident plane wave at a fixed frequency, the
far-field pattern is a function of the observation direction.
If the pattern is not identically zero, it detects the presence
of a scatterer.
Does it also determine the shape of a homogeneous medium whose
material parameters are known?

In 2018 Elschner and Hu \cite[question~(ii)]{EH18} asked whether the
far-field pattern for one incident plane wave determines the shape of a
penetrable obstacle when the transmission coefficient is \(\lambda=1\). They noted that uniqueness was widely expected
for a broad class of scatterers. However, for every fixed
transmission coefficient \(\lambda>0\), we construct counterexamples
for \(d=2,3\) and all sufficiently large refractive indices.
The two media have the same prescribed constant parameters but
occupy different strictly convex domains with real analytic boundaries.
Their common far-field pattern is
nonzero in every observation direction.

Let \(d\in\{2,3\}\) and let \(D\subset\R^d\) be a bounded domain
with \(C^2\) boundary and connected exterior
\(\Omega_D=\R^d\setminus\overline D\).
The medium in \(D\) has constant refractive index \(q>0\) and
transmission coefficient \(\lambda>0\). The background refractive
index is one. For a wavenumber \(k>0\) and an incident direction
\(\hat{\mathbf d}\in\Sp^{d-1}\), write
\[
 p_{\hat{\mathbf d}}(\mathbf x)=e^{\ii k\hat{\mathbf d}\cdot\mathbf x}.
\]
For this incident plane wave the exterior and interior total fields
\(U^+=U_D^+\) and \(U^-=U_D^-\) satisfy
\begin{equation}\label{eq:problem}
\begin{cases}
 (\Delta+k^2)U^+=0 &\text{in }\Omega_D,\\
 (\Delta+k^2q)U^-=0 &\text{in }D,\\
 U^+=U^-,\quad \partial_\nu U^+=\lambda\partial_\nu U^- &\text{on }\partial D.
\end{cases}
\end{equation}
Here \(\nu\) is the outward unit normal to \(D\). For acoustic pressure,
\(\lambda\) is the ratio of the exterior density to the interior density.
We write
\[
 U^+(\mathbf x)=p_{\hat{\mathbf d}}(\mathbf x)+u_D^s(\mathbf x),\qquad \mathbf x\in\Omega_D,
\]
where \(u_D^s\) is the scattered field. With
\(\varrho=|\mathbf x|\) and \(\hat{\mathbf x}=\mathbf x/\varrho\),
the radiation condition and the far-field expansion read
\begin{equation}\label{eq:farfield}
\begin{aligned}
 \varrho^{(d-1)/2}(\partial_\varrho-\ii k)u_D^s(\mathbf x)&=o(1),\\
 u_D^s(\mathbf x)&=\varrho^{-(d-1)/2}e^{\ii k\varrho}
 \bigl(u_D^\infty(\hat{\mathbf x})+O(\varrho^{-1})\bigr)
\end{aligned}
\end{equation}
as \(\varrho\to\infty\), uniformly in \(\hat{\mathbf x}\in\Sp^{d-1}\).
Here \(u_D^\infty\) is the far-field pattern. For every \(q,\lambda>0\),
existence and uniqueness for the direct problem follow from Moiola
and Spence \cite[Lemma~2.7]{MS19} with
\(a_i=a_o=A_D=n_o=1\), \(n_i=q\) and \(A_N=\lambda\).

Let \(U=U_D\) agree with \(U^+\) in \(\Omega_D\) and with \(U^-\) in \(D\).
Then \eqref{eq:problem} is equivalent to the divergence-form
equation for \(U\in H^1_{\mathrm{loc}}(\R^d)\)
\begin{equation}\label{eq:div-form}
 \nabla\cdot\bigl((1+(\lambda-1)\chi_D)\nabla U\bigr)
 +k^2\bigl(1+(\lambda q-1)\chi_D\bigr)U=0 \qquad\text{in }\R^d,
\end{equation}
where \(\chi_D\) is the indicator of \(D\).
When \(\lambda=1\), only the coefficient
of \(U\) can jump, whereas for \(\lambda\ne1\) the coefficient of
\(\nabla U\) jumps across \(\partial D\).

For fixed \(k,\hat{\mathbf d},q,\lambda\) with \((q,\lambda)\ne(1,1)\), the question is whether
\[
 u_{D_1}^\infty(\hat{\mathbf x})=u_{D_2}^\infty(\hat{\mathbf x})
 \quad\text{for all }\hat{\mathbf x}\in\Sp^{d-1}
 \qquad\Longrightarrow\qquad D_1=D_2.
\]
By Rellich's lemma and unique continuation \cite{ck}, equal patterns
give \(U_{D_1}^+=U_{D_2}^+\) in the unbounded component of
\(\R^d\setminus(\overline{D_1}\cup\overline{D_2})\).
If \(D_1\Subset D_2\), that is, \(\overline{D_1}\subset D_2\),
the Cauchy data of \(U_{D_2}^-\) on \(\partial D_2\) must therefore be
\(U_{D_1}^+\) and \(\lambda^{-1}\partial_\nu U_{D_1}^+\).
Uniqueness can fail even under this strict inclusion.

\begin{theorem}\label{thm:nested-counterexample}
Let \(d\in\{2,3\}\) and \(\lambda>0\). There exists \(Q(d,\lambda)>1\)
such that for every \(q>Q(d,\lambda)\), \(k>0\) and \(\hat{\mathbf d}\in\Sp^{d-1}\)
there are bounded strictly convex domains \(D_1\Subset D_2\) with real
analytic boundaries such that
\[
 u_{D_1}^\infty(\hat{\mathbf x})=u_{D_2}^\infty(\hat{\mathbf x})\ne0
 \qquad\text{for every }\hat{\mathbf x}\in\Sp^{d-1}.
\]
\end{theorem}

For \(d=2\), Hovsepyan and Vogelius \cite[Theorem~3.2]{HV26P}
proved that every incident plane wave detects every nonempty
strictly convex homogeneous medium with \((q,\lambda)\ne(1,1)\).
In the divergence form \eqref{eq:div-form} their two interior
coefficients are \(\lambda\) and \(\lambda q\).
Theorem~\ref{thm:nested-counterexample}, however, shows that the same
measurement can fail to distinguish two strictly nested media.
For the pairs in this theorem with \(\lambda=1\), we have \(q>1\),
so the coefficients of \(k^2U\) in \eqref{eq:div-form} satisfy
\[
 1+(q-1)\chi_{D_1}\le 1+(q-1)\chi_{D_2}
 \quad\text{in }\R^d,\qquad
 \text{strictly in }D_2\setminus\overline{D_1}.
\]
Thus the plane wave detects the presence of the medium in \(D_1\)
but fails to detect the addition of a layer of the same material.

We can choose nonspherical domains with positive
curvature for \(d=2\) and positive principal curvatures for \(d=3\).
They are symmetric about the line \(\R\hat{\mathbf d}\) for \(d=2\)
and invariant under rotations about it for \(d=3\). Since changing
\(k\) or \(\hat{\mathbf d}\) amounts to dilating or rotating the pair,
the same \(Q(d,\lambda)\) works for all wavenumbers and directions.

The two domains can differ in shape as well as in size. We call
\(D_1,D_2\) similar if \(D_2=\mathbf a+c O D_1\) for some \(\mathbf a\in\R^d\),
\(c>0\) and orthogonal map \(O\). All dilations below are about
the origin.

\begin{corollary}\label{cor:ratio}
Fix \(d\in\{2,3\}\), \(\lambda>0\) and \(L>1\).
There are radii \(0<r<R\) with \(R/r>L\) such that for every
\(\delta>0\) there exists \(Q=Q(d,\lambda,L,\delta)>1\)
with the following property. For every \(q>Q\), \(k>0\) and
\(\hat{\mathbf d}\in\Sp^{d-1}\), we can choose nonspherical domains
as in Theorem~\ref{thm:nested-counterexample} that are not similar
and satisfy \(L\overline{D_1}\subset D_2\).
The rescaled domains \(k\sqrt q\,D_j\) are star-shaped about the
origin, and their radial functions \(\varrho_j\) satisfy
\[
 \|\varrho_1-r\|_{C^2(\Sp^{d-1})}+\|\varrho_2-R\|_{C^2(\Sp^{d-1})}<\delta.
\]
\end{corollary}

By compactness, \(L'\overline{D_1}\subset D_2\) for some \(L'>L\).
Thus \(|D_2|\ge (L')^d|D_1|\), and in every direction \(D_2\) is
at least \(L'\) times as wide as \(D_1\). Since \(L\) is arbitrary,
no upper bound on these ratios can be uniform in \(q\).

For the radii \(r,R\) above and any sufficiently small fixed \(\delta>0\),
\[
 k\operatorname{diam}D_j\asymp q^{-1/2}\longrightarrow0
 \qquad(q\to\infty,\ j=1,2).
\]
Thus both domains are small compared with the incident wavelength,
while their rescaled diameters remain of order one. Here and below,
\(f\lesssim g\) or \(g\gtrsim f\) means \(|f|\le C|g|\), and
\(f\asymp g\) means \(f\lesssim g\) and \(g\lesssim f\).
The constants are independent of the varying parameters and indices
but may depend here on \(r,R,\delta\).

Let \(B_s\) be the open ball of radius \(s\) centered at the origin.
For fixed \(k,a>0\), both domains lie in \(B_a\) once \(q\) is large
enough. For \(d=3\), a single plane wave determines a
sound-soft obstacle known to lie in this ball if \(ka<\pi\)
\cite{ck}. For homogeneous penetrable media, by contrast, no condition
\(ka<c\) with \(c>0\) independent of \(q\) can guarantee uniqueness,
even for fixed \(\lambda\).

Even for a fixed incident wave and fixed material parameters,
the common far-field pattern can vary continuously with the pair
of domains. We call a family
of domains \(C^1\) if its radial functions are \(C^1\) maps from
the parameter interval into \(C^2(\Sp^{d-1})\).

\begin{corollary}\label{cor:family}
Fix \(d,\lambda,L\) as in Corollary~\ref{cor:ratio}.
The radii \(r,R\) can be chosen so that for every \(\delta>0\)
there exist \(Q>1\) and a nonempty open interval \(I\subset(0,\infty)\)
with the following property.
For every \(q>Q\), \(k>0\) and \(\hat{\mathbf d}\in\Sp^{d-1}\),
there is a \(C^1\) family of pairs \(D_1(\tau)\Subset D_2(\tau)\),
\(\tau\in I\), satisfying the conclusions of Corollary~\ref{cor:ratio}.
The volume \(|D_1(\tau)|\) increases strictly, and the common far-field pattern
\[
 I\ni\tau\longmapsto u_{D_1(\tau)}^\infty=u_{D_2(\tau)}^\infty
\]
defines a regular injective \(C^1\) curve in \(C(\Sp^{d-1})\).
\end{corollary}

In fact, the modulus of the common far-field pattern is strictly
monotone in \(\tau\) in every fixed observation direction.
For \(\mathbf a\in\R^d\), the translated total field is
\(U_{D+\mathbf a}(\mathbf x)=e^{\ii k\hat{\mathbf d}\cdot\mathbf a}
U_D(\mathbf x-\mathbf a)\). Hence \eqref{eq:farfield} gives
\[
 u_{D+\mathbf a}^\infty(\hat{\mathbf x})
 =e^{\ii k(\hat{\mathbf d}-\hat{\mathbf x})\cdot\mathbf a}
 u_D^\infty(\hat{\mathbf x}).
\]
This phase factor has modulus one, so no two patterns on the
curve are related by translation.
In Section~\ref{sec:discussion} we ask whether two strictly convex
domains with real analytic boundaries must be nested if they give
the same nonzero pattern, whether a third can give that pattern and whether two
linearly independent incident directions suffice for uniqueness.

\subsection{Historical background and related work}\label{sec:literature}
In 1984 Ramm \cite{Ramm84} considered the simultaneous recovery
of the interface and both material parameters of a homogeneous
medium in \(\R^3\) from the far-field pattern of a single plane wave.
When both
parameters are known, only the interface remains to be determined.
A local graph of the interface and the far-field pattern each depend
on \(d-1\) real variables.

In 1990 Isakov \cite{Isa90} proved uniqueness results for the inverse
transmission problem with all incident directions at a fixed frequency.
His argument uses solutions with a singularity approaching the interface.
Kirsch and Kress \cite{KK93} subsequently simplified this approach
using boundary integral equations. With all incident directions
available, one can approximate such singular solutions by
superpositions of plane waves. This step has no direct analogue
for a single prescribed incident wave.

Full far-field data also give information about the support of an
inhomogeneity. For \(d=3\), \(\lambda=1\) and \(q>1\), the factorization
method characterizes the support away from transmission eigenvalues
\cite{ck}. For \(\lambda=1\), monotonicity tests give information about
the support under geometric and local sign conditions \cite{GH18}.

With a single incident plane wave, uniqueness is known for several
special classes of media. For \(\lambda=1\) and \(q\ne1\), Hu, Li,
and Liu \cite{HLL15} proved that among homogeneous balls one far-field
pattern determines the center, the radius and even the refractive
index. In Corollary~\ref{cor:ratio}, by contrast, two nonspherical
media with the same prescribed material parameters give the same
far-field pattern. By taking \(q\) sufficiently large, we can make
their rescaled boundaries arbitrarily close in \(C^2\) to two
concentric spheres.
Since the spheres have \emph{different} radii, our examples leave
open the question of local injectivity near a single prescribed ball.

Geometric singularities can also force uniqueness. Label two distinct
convex polygons so that a vertex of \(D_1\) lies outside
\(\overline{D_2}\). If their far-field patterns agreed, the exterior
field of \(D_2\), analytic near that vertex, would satisfy the
transmission conditions with the interior field of \(D_1\) on both
sides of the corner. For a jump in the potential, scattering results exclude
such pairs at rectangular and planar corners \cite{BPS14,EH15,PSV17}
and at edges and circular cones \cite{EH18} under the respective
contrast and regularity hypotheses. For a jump in the principal
coefficient, the planar results of Cakoni and Xiao \cite{CX21} also
depend on the angle and the local behavior of the field.

Under local regularity and contrast assumptions at the vertices,
Hu, Salo, and Vesalainen \cite{HSV16} proved uniqueness for convex
planar polygons even when the two potentials are unknown and may
differ. Elschner and Hu \cite{EH18} obtained a corresponding result
for convex polyhedra in \(d=3\) under contrast and regularity
assumptions at the vertices.
Bl\aa sten and Liu studied the recovery
of piecewise constant indices \cite{BL20}, stability of shape
determination \cite{BL21} and scattering near points of large
curvature \cite{BLC21}. For \(\lambda=1\), Li, Hu, and Yang
\cite{LHY18,LHY23} studied weakly singular points, where a higher
derivative of a local boundary graph has a jump. Under their
hypotheses a single plane wave distinguishes two planar media
if such a point on one interface lies on the boundary of the
unbounded common exterior and outside the closure of the other
medium.

For a real analytic interface, however, the transmission conditions
present no such local obstruction. By the Cauchy--Kovalevskaya theorem,
analytic Cauchy data \(U^+\) and \(\lambda^{-1}\partial_\nu U^+\)
on \(\partial D\) determine a local solution of the interior Helmholtz
equation. The question is whether this solution extends regularly
throughout \(D\).

A related continuation problem arises in the study of non-scattering
media. When the far-field pattern vanishes, the incident plane wave
itself supplies the exterior Cauchy data. An interior transmission eigenpair alone
does not give such an example, since its background component need
not be the restriction of that plane wave
\cite{CCH23}. For regularity and constructions in the absence
of scattering see \cite{CV23,SS21}, and for finiteness results
see \cite{VX21}. For scattering of plane waves by planar media,
see also Hovsepyan and Vogelius \cite{HV25,HV26,HV26P}.

Cakoni and Levitin \cite{CL26} perturb a disk to construct strictly
convex planar domains with analytic boundaries and \(\lambda=1\)
that do not scatter the prescribed radial Herglotz wave
\[
 J_0(k|\mathbf x|)=\frac1{2\pi}\int_0^{2\pi}
 e^{\ii k\mathbf x\cdot(\cos\phi,\sin\phi)}\dd\phi .
\]
Their construction uses a conformal map and works at any fixed
frequency for a range of contrasts. The prescribed radial wave
supplies both Cauchy data on the unknown curve, whereas in our
problem the data on the outer boundary depend on the field scattered
by the inner domain. Moreover, the linear term in the expansion of the plane wave at
the origin is \(\ii k\hat{\mathbf d}\cdot\mathbf x
=\ii k|\mathbf x|\cos\theta\), where \(\theta\) is measured from
the incident direction. The factor \(\cos\theta\) couples neighboring
angular orders in the linearized equations.

The analogous question for sound-soft obstacles is Schiffer's
problem. In Part~I \cite{WYobstacle} we constructed two obstacles
with the same far-field pattern for a single plane wave, using a
common component as a reflector. Here, by
Theorem~\ref{thm:nested-counterexample}, each medium can occupy
a single strictly convex domain.

\subsection{Main ideas of the proof}\label{sec:ideas}
We formulate the construction as a transmission problem with two
free boundaries. Moving \(\partial D_1\) changes the exterior field,
while moving \(\partial D_2\) changes the surface on which that field
must match a regular interior solution. We deform two concentric
balls whose exterior fields agree in a limiting problem. The
difficulty is to find radii that give this exact match and also
allow us to solve the linearized equations at every angular order.

Suppose \(D_1\Subset D_2\) and solve the direct problem for \(D_1\).
By Rellich's lemma and unique continuation, the far-field patterns agree
if and only if \(U_{D_1}^+=U_{D_2}^+\) in \(\Omega_{D_2}\).
Thus we seek an interior field \(V\) satisfying
\[
 \begin{cases}
 (\Delta+k^2q)V=0 &\text{in }D_2,\\
 V=U_{D_1}^+,\quad \lambda\partial_\nu V=\partial_\nu U_{D_1}^+
 &\text{on }\partial D_2.
 \end{cases}
\]
The field \(U_{D_1}^+\) is analytic near \(\partial D_2\). If this
boundary is real analytic, the Cauchy data determine \(V\) in a
collar of \(\partial D_2\). To test whether \(V\) extends regularly
throughout \(D_2\), we continue it inward through the shell
\(D_2\setminus\overline{D_1}\) and match it to a regular solution
in \(D_1\). Since \(\partial D_1\) is an artificial interface
for \(V\), the two pieces must agree there in both value and gradient.

To find a starting configuration, measure lengths in units of \(1/(k\sqrt q)\)
and take the first axis along the incident direction. Let \(x\) denote
the coordinate along this axis. The rescaled equations and incident wave are
\[
 (\Delta+1)U^-=0,\qquad
 (\Delta+\eps^2)U^+=0,\qquad
 u_\eps=e^{\ii\eps x},\qquad \eps=q^{-1/2}.
\]
As \(q\to\infty\), the exterior equation approaches Laplace's equation,
while the interior radial solutions continue to oscillate. This
allows different radii to give the same exterior field. To retain
the incident direction lost in the limit \(u_\eps\to1\), we use
\[
 \cos(\eps x)\longrightarrow 1,\qquad
 \frac{\sin(\eps x)}{\eps}\longrightarrow x .
\]
For the total field \(U\) of \(D_1\), however, the same scaling
requires care when \(d=2\). On a fixed enclosing circle, the exterior
Dirichlet-to-Neumann operator acts on constants by an eigenvalue
whose imaginary part decays only as \(|\log\eps|^{-2}\). Thus the
boundary equation for \(\im U/\eps\) would contain an unbounded
coefficient multiplying the mean of \(\re U\). To avoid this difficulty,
we normalize \(U\) by a complex scalar \(\beta_\eps\) and consider
the two real fields
\[
 E_0=\re(\beta_\eps U),\qquad
 E_1=\frac{\im(\beta_\eps U)}{\eps\re\beta_\eps}.
\]
In both dimensions we can choose \(\beta_\eps\) so that this transformation
is invertible for small \(\eps>0\) and both fields have limits as
\(\eps\downarrow0\) (Lemma~\ref{lem:direct}). Since the interior
equation and the transmission conditions have real coefficients,
we can match \(E_0\) and \(E_1\) separately and then invert the
transformation to recover the complex field. Only the original
scattered field is required to be outgoing.

To see how the static limit leads to a pair of matched balls,
take \(D_1=B_s\) and write \(x=\varrho\cos\theta\). At \(\eps=0\)
we use \(E_0,E_1\) for the limiting fields. For a nonresonant
radius \(s\), their exterior parts \(E_0^+,E_1^+\) have the form
(Lemma~\ref{lem:static})
\[
 E_0^+ =
 \begin{cases}
 \log\varrho-A(s),&d=2,\\
 1+A(s)/\varrho,&d=3,
 \end{cases}
 \qquad
 E_1^+=\left(\varrho+\frac{C(s)}{\varrho^{d-1}}\right)\cos\theta .
\]
The angular factors \(1\) and \(\cos\theta\) correspond to the
monopole and dipole modes, respectively.
For two nonresonant radii \(0<r<R\), the
exterior fields of \(B_r\) and \(B_R\) agree for \(\varrho\ge R\)
exactly when
\[
 A(r)=A(R),\qquad C(r)=C(R).
\]
The transmission conditions determine \(A(s)\) and \(C(s)\) from
the regular interior radial solutions \(b_0\) and \(b_1\), respectively.
We exploit their oscillation to find matched pairs with \(r\) near
a zero of \(b_0\) and \(R\) near a much larger zero of \(b_1\).
We also require \(C(r)=C(R)=-M\) with \(M>R^d\), which gives
a contraction at high angular orders when \(\lambda\ne1\).

For \(\eps>0\) the plane wave contains all angular orders. The two
scalar equations for \(r,R\) give way to two equations for functions
on \(\partial D_1\), one for each real field \(E_j\). We therefore
deform both spheres while preserving symmetry about the incident
axis. To first order the boundaries have radial functions
\[
 r+h(\theta),\qquad R+H(\theta),
\]
respectively. The displacements enter on different scales. Even the planar
harmonic function \((R/\varrho)^n\cos(n\theta)\) grows in amplitude
by a factor \((R/r)^n\) on continuation from \(R\) to \(r\).
We therefore pair \(h_n\) with \(\widetilde H_n=(R/r)^n H_n\),
using Fourier coefficients for \(d=2\) and Legendre coefficients
for \(d=3\). In these variables we seek to solve
\[
 \mathcal F(h,\widetilde H,\eps)=0,\qquad \mathcal F(0,0,0)=0,
\]
where the origin represents the matched balls and \(\mathcal F\)
measures the mismatch across \(\partial D_1\). We need spaces in
which this map is differentiable in the shapes and its linearization
has a bounded inverse once two scalar parameters are fixed.

For each normalized field \(E_j\) of \(D_1\), \(j=0,1\), we seek an
interior field \(V_j\) in \(D_2\) by matching two pieces \(V_j^+\)
and \(V_j^-\) across the artificial interface \(\partial D_1\).
Omitting the index \(j\), we write
\[
 V^+=E^++W\quad\text{in }D_2\setminus\overline{D_1},\qquad
 V^-=E^-+W_{\mathrm{in}}\quad\text{in }D_1 .
\]
The correction in the shell satisfies
\[
 \begin{cases}
 (\Delta+1)W=-(1-\eps^2)E^+ &\text{in }D_2\setminus\overline{D_1},\\
 W=0,\quad \partial_\nu W=(\lambda^{-1}-1)\partial_\nu E^+
 &\text{on }\partial D_2 .
 \end{cases}
\]
For \(\lambda=1\) both Cauchy data vanish, so the inward integration
requires no boundary derivative of \(E^+\).

On the reference shell \(0\le\zeta=\log(\varrho/r)\le\log(R/r)\)
the weight \(e^{n\zeta}\) offsets the inward growth of mode \(n\).
With this weight, solving the second-order radial equation gains
only one angular derivative. We therefore map a periodic strip
conformally onto the deformed shell, so that the planar Laplacian
in the new coordinates involves only first derivatives of the map
(Figure~\ref{fig:geometry}). Varying the strip width lets us prescribe
the two normal variations independently. For \(\lambda=1\) we use
the Laurent expansion of the map to recover one more angular
derivative in the integral for \(\nabla W\).

For \(d=3\), we work in a meridian plane with transverse coordinate
\(y\) and control the term \(y^{-1}\partial_y\) at the axis \(y=0\).
The conformal map uses Fourier series, whereas separation of variables
uses Legendre polynomials. A weighted norm equivalence lets us pass
between the two representations (Lemmas~\ref{lem:bases}
and~\ref{lem:velocities}).

On a circle the tangential derivative determines the trace up to
a constant. We therefore impose two conditions on the regular
correction \(W_{\mathrm{in}}\) solving \((\Delta+1)W_{\mathrm{in}}=0\)
in \(D_1\). The traces of \(V^+,V^-\) on \(\partial D_1\) must have
the same average with respect to \(\dd\theta\) on the reference circle,
and the components of their gradients along the fixed tangent
\((-\sin\theta,\cos\theta)\) to this circle must agree. This choice
keeps derivatives of the deformed boundary out of the projection.
In meridian coordinates
the remaining gradient jump is
\[
 \nabla V_j^+-\nabla V_j^-=\cR_j(\theta)(\cos\theta,\sin\theta)
 \quad\text{on }\partial D_1,\qquad j=0,1.
\]
If \(\cR_j=0\), the value jump is constant and hence zero by the
average condition. Let \(\Pi_0\) denote the spherical mean on the
reference unit sphere. For \(d=3\) it generally differs from the
meridian average used to fix the value jump. Omitting the mean of
the second residual, we define
\[
 \mathcal F(h,\widetilde H,\eps)
 =\bigl(\cR_0,(\operatorname{Id}-\Pi_0)\cR_1\bigr).
\]
At the matched balls with \(\eps=0\), both \(V_j\) are regular throughout \(B_R\),
so their gradient jumps vanish and \(\mathcal F(0,0,0)=0\).

To see why the omitted mean also vanishes, suppose \(\mathcal F=0\).
Then \(V_0\) extends across \(\partial D_1\) and \(\cR_1=\alpha\) is constant.
The value jump of \(V_1\) is also proportional to \(\alpha\).
By the transmission conditions and Green's second identity for
\(E_0,E_1\), the boundary integral for \(V_0^+,V_1^+\) on
\(\partial D_2\) vanishes. Applying the same identity in the shell
and in \(D_1\) leaves only the jumps on \(\partial D_1\), giving
\[
 \alpha\bigl(|\partial B_r|\,V_0(r)+o(1)\bigr)=0
 \quad\text{as }(h,\widetilde H,\eps)\to(0,0,0).
\]
Here \(V_0\) is the regular radial field in \(B_R\) at the matched balls.
Since \(V_0(r)\ne0\), the factor in parentheses stays nonzero and
\(\alpha=0\) (Lemma~\ref{lem:missing}).

To linearize at the matched balls, we compare at \(R\) the exterior
variations produced by moving the two spheres separately. At each
angular order a radial Wronskian relates their difference to the
gradient jump at \(r\) (Lemmas~\ref{lem:ball-response} and~\ref{lem:linearized-jumps}).
Since \(E_0\) is radial, its equation at order \(n\) involves only
\(h_n,\widetilde H_n\). For \(E_1\) the factor \(\cos\theta\)
couples neighboring orders. For \(d=2\),
\[
 2\cos\theta\cos(n\theta)=\cos((n-1)\theta)+\cos((n+1)\theta),
\]
and the Legendre recurrence has the same two shifts for \(d=3\).
We set \(h_1=0\) to remove axial translations to first order and
leave \(h_0=\tau\) free. With these two coefficients prescribed,
the monopole equations at orders zero and one determine
\(\widetilde H_0,\widetilde H_1\). For \(m\ge2\), the monopole
equation at order \(m\) and the dipole equation at order \(m-1\)
form a \(2\times2\) system for \((\widetilde H_m,h_m)\). Its
right-hand side depends only on the prescribed data and the
coefficients already determined at order \(m-2\).

Even if each system is invertible, the coefficients might
grow too fast to define analytic boundaries. For large \(m\) we
eliminate the outer coefficients and obtain
\[
 h_m=\mathfrak a_m h_{m-2}+\widetilde f_m,\qquad
 \lim_{m\to\infty}|\mathfrak a_m|<1,
\]
where \(\widetilde f_m\) depends only on the prescribed data. For
\(\lambda\ne1\) the limit is at most \(R^d/M<1\). When \(\lambda=1\),
the terms proportional to \(\lambda-1\) vanish, so the linearized
map preserves angular regularity. In this case the contraction
follows from bounds on ratios of consecutive Bessel functions.
Since the recurrence advances two orders at a time, an exponential
weight \(\omega^m\) preserves the contraction provided \(\omega>1\)
is close enough to one that \(\omega^2\lim|\mathfrak a_m|<1\).
Combining the resulting tail estimate with the finitely many
lower orders gives a bounded inverse (Lemma~\ref{lem:linear-iso}).

Moving either radius to avoid a singular system would generally
destroy the static match. We therefore construct an array of exact
matches, with rows indexed by zeros of \(b_0\) and columns by much
larger zeros of \(b_1\). For each pair of zeros we solve the two
matching equations for nearby radii \(r,R\). The spacing of these
radii and the oscillation of the Bessel functions allow us to count
the resonant pairs.

For any fixed finite set of orders, all nonresonant pairs pass the
recurrence tests once the radii are large enough. At intermediate
orders, failure forces a product of two factors to be small.
We estimate the factor at \(r\) along rows and the factor at \(R\)
along columns. For \(m\) large compared with \(r\) but still below
\(R+2\), only the outer factors enter the count. For \(m\ge R+2\),
Bessel ratios give the required bound directly when \(\lambda=1\).
When \(\lambda\ne1\), we extend the determinant equation to real
orders and count the pairs for which a root is an integer.

We balance the two radial scales so that \(R/r\to\infty\) uniformly
over the array. With the cutoff for the low orders fixed, we bound
the upper limit of the excluded proportion as the array grows.
This bound tends to zero as the cutoff increases (Table~\ref{tab:loss}).

With the radii and weight fixed, set \(h_0=\tau\) and \(h_1=0\).
The derivative of \(\mathcal F\) in the remaining shape variables
is continuous down to \(\eps=0\). Using its inverse at the origin,
we solve the nonlinear problem by contraction. The solutions are
continuous in \((\tau,\eps)\) and \(C^1\) in \(\tau\).
For small \(\eps>0\), recombining \(V_0\) and \(V_1\) gives the
interior field for \(D_2\), so the two far-field patterns agree.

At \((\tau,\eps)=(0,0)\) the variation in \(\tau\) has a nonzero
component of order two on each sphere. After division by the respective
radii, these components have different \(L^2(\Sp^{d-1})\) norms.
To compare the deformed domains, we divide the support function
\(s_D(\hat{\mathbf y})=\sup_{\mathbf x\in D}\mathbf x\cdot\hat{\mathbf y}\),
\(\hat{\mathbf y}\in\Sp^{d-1}\), by its spherical mean and take the
\(L^2\) norm of its degree-two component. This quantity is invariant
under similarities. The two
norms are positive and distinct on a short interval of positive
\(\tau\) for all sufficiently small \(\eps>0\), so neither domain
is a ball and the domains are not similar. Since \(h_0=\tau\),
the mean normal velocity of the inner boundary is one at
\((\tau,\eps)=(0,0)\), and the inner volume increases strictly
on this interval.

On a fixed sphere \(\partial B_T\) enclosing both domains, the
constant angular mode of the scattered field gives the leading
term in the far-field representation. It dominates the error
uniformly in the observation direction, so the common far-field
pattern is nowhere zero. We choose the radii so that the spherical
mean of \(E_0^+\) on \(\partial B_T\) has nonzero
\(\tau\)-derivative at the origin. Differentiating the far-field
formula then shows that the modulus of the pattern is strictly
monotone in \(\tau\) in every fixed direction.

Sections~\ref{sec:static} and~\ref{sec:space} derive the static
responses and construct the matching map, respectively.
Section~\ref{sec:der} gives the local family under the conditions
on the radii in Table~\ref{tab:conditions}. Section~\ref{sec:unit}
supplies such radii. Section~\ref{sec:conclusion} proves the main
results in the original variables, and Section~\ref{sec:discussion}
asks what one or two incident waves determine.

\section{Scaling, separation of variables and static matching}\label{sec:static}
\subsection{The rescaled problem and its angular modes}\label{sec:scaling}
Rotate coordinates so that the first axis points in the incident
direction and multiply lengths by \(k\sqrt q\). Until
Section~\ref{sec:conclusion}, \(D\) denotes a rescaled domain.
With \(\eps=q^{-1/2}\) and
\(\mathbf x=(x,\mathbf x')\in\R\times\R^{d-1}\),
the rescaled fields satisfy
\[
 \begin{cases}
 (\Delta+\eps^2)U^+=0&\text{in }\Omega_D,\\
 (\Delta+1)U^-=0&\text{in }D,\\
 U^+=U^-,\quad\partial_\nu U^+=\lambda\partial_\nu U^-&\text{on }\partial D,
 \end{cases}
 \qquad u_\eps(x)=e^{\ii\eps x}.
\]
Here \(u_\eps\) is the incident wave and \(U^+-u_\eps\) is outgoing
at wavenumber \(\eps\). Scaling both normal derivatives by the same
factor leaves \(\lambda\) unchanged.

We seek domains invariant under every orthogonal map fixing the
first axis pointwise. This means reflection symmetry across the
\(x\)-axis for \(d=2\) and axial symmetry about that line for \(d=3\).
The incident wave has the same symmetry, so uniqueness of the direct
problem gives \(U(\mathbf x)=\widehat U(x,|\mathbf x'|)\).
For \(d=3\) we restrict \(U\) to a \emph{meridian plane}, that is,
a plane through the axis. In both dimensions we take \(y=|\mathbf x'|\)
on the upper half-plane and extend \(\widehat U\) evenly to \(y<0\).
When \(d=3\), the two transverse derivatives give
\(\Delta_{\mathbf x'}U=\widehat U_{yy}+\widehat U_y/y\) for \(y>0\).
Thus the exterior and interior operators are \(L_\eps,L_1\), where
\[
 L_\kappa \widehat U=\widehat U_{xx}+\widehat U_{yy}+\frac{d-2}{y}\widehat U_y+\kappa^2 \widehat U .
\]
If \(\widehat U\) is even and \(C^2\), \(\widehat U_y/y\to \widehat U_{yy}(x,0)\) as \(y\to0\).
For \(d=3\), \(y>0\) and transverse indices \(k,j\), we have
\[
 \partial_k\partial_j U=\frac{\widehat U_y}{y}\delta_{kj}
 +\left(\widehat U_{yy}-\frac{\widehat U_y}{y}\right)\frac{x_k x_j}{y^2}.
\]
Since also \(\widehat U_{xy}(x,0)=0\), the Hessian extends continuously
across the axis.

For \(d=3\), we also need to extend the equation across the axis
when we have bounds only on the field and its first derivatives.
Suppose \(U\) solves \((\Delta+\kappa^2)U=0\) where \(y=|\mathbf x'|>0\)
and \(U,\nabla U\) are locally bounded up to the axis. For a smooth
test function compactly supported in the domain, integrate by parts on \(y>a\).
The part of the cylinder \(y=a\) meeting the support has area
\(O(a)\), so the boundary terms vanish as \(a\downarrow0\).
The equation therefore holds across the axis in distributions and hence
classically by interior elliptic regularity.

Write \(x=\varrho\cos\theta\), \(y=\varrho\sin\theta\).
On the meridian circle of radius \(\varrho\) we expand even
functions in cosines for \(d=2\) and in Legendre polynomials
for \(d=3\). We call this the natural angular basis and use the
normalization
\[
 f(\theta)=
 \begin{cases}
 f_0+2\sum_{n\ge1}f_n\cos(n\theta),&d=2,\\
 \sum_{n\ge0}f_n P_n(\cos\theta),&d=3.
 \end{cases}
\]
Here \(P_n\) is the Legendre polynomial with \(P_n(1)=1\).
For \(d=2\), \(f_n\) is the Fourier coefficient at either \(n\)
or \(-n\). Let \(\Pi_n\) denote orthogonal projection in
\(L^2(\Sp^{d-1})\) onto all spherical harmonics of degree \(n\).
For the symmetric functions above and \(n\ge1\), \(\Pi_n f\) is
\(2f_n\cos(n\theta)\) for \(d=2\) and \(f_n P_n(\cos\theta)\) for \(d=3\). We identify \(\Pi_0 f\) with its scalar value. With the
meridian mean
\(\langle f\rangle=(2\pi)^{-1}\int_0^{2\pi}f(\theta)\dd\theta\),
the spherical mean is
\[
 \Pi_0 f=f_0=
 \begin{cases}
 \langle f\rangle,&d=2,\\
 \frac12\int_0^\pi f(\theta)\sin\theta\dd\theta,&d=3 .
 \end{cases}
\]
For example, when \(d=3\), the meridian and spherical means of
\(\cos^2\theta\) are \(1/2\) and \(1/3\), respectively.

Multiplication by \(\cos\theta\) couples adjacent orders. For \(d=3\),
we use
\begin{equation}\label{eq:legendre-shift}
 (2n+1)\cos\theta\,P_n(\cos\theta)
 =(n+1)P_{n+1}(\cos\theta)+nP_{n-1}(\cos\theta)\qquad(n\ge1).
\end{equation}
At order zero, \(\cos\theta\,P_0=P_1\).

With \(p=d-2\), the operator in polar coordinates is
\[
 L_\kappa=\partial_\varrho^2+\frac{d-1}{\varrho}\partial_\varrho
 +\frac{\mathcal L}{\varrho^2}+\kappa^2,\qquad
 \mathcal L=\partial_\theta^2+p\cot\theta\,\partial_\theta .
\]
The eigenvalue of \(\mathcal L\) at order \(n\) is \(-n(n+p)\).
The corresponding regular radial solution for \(L_1\) is
\[
 b_n(s)=\begin{cases}
 J_n(s),&d=2,\\
 j_n(s),&d=3,
 \end{cases}
\]
where \(J_n,j_n\) are the cylindrical and spherical Bessel functions
of the first kind. We follow Colton and Kress for the radial equations,
recurrences and orthogonality relations. Their fixed-order asymptotics
\cite[(2.42), (3.82)]{ck} give the normalization at infinity.

For \(s>0\), set \(b_{-1}(s)=-J_1(s)\) for \(d=2\) and
\(b_{-1}(s)=\cos(s)/s\) for \(d=3\) to include \(n=0\) in the
recurrence. For such \(s\) and \(n\ge0\) with \(b_n(s)\ne0\),
let \(d_n(s)\) be the scaled logarithmic derivative and \(\mu_n(s)\)
the factor in the static flux condition below. The identities for
\(d_n\) and \(d_n'\) follow from the recurrences and the radial equation.
\begin{align}
 d_n(s)&\coloneqq \frac{s b_n'(s)}{b_n(s)}=n-\frac{s b_{n+1}(s)}{b_n(s)}
 =\frac{s b_{n-1}(s)}{b_n(s)}-(n+p),\label{eq:rad}\\
 \mu_n(s)&\coloneqq n+p+\lambda d_n(s),\qquad
 s d_n'(s)=n(n+p)-s^2-p d_n(s)-d_n(s)^2.\label{eq:ric}
\end{align}
For estimates as \(n\to\infty\), separate the leading power of
\(s\) by writing
\[
 b_n(s)=\frac{s^n\widehat b_n(s)}{\prod_{j=1}^n(2j+p)}.
\]
The denominator is \(2^n n!\) for \(d=2\) and \((2n+1)!!\)
for \(d=3\). The radial equation
\(b_n''+((d-1)/s)b_n'+(1-n(n+p)/s^2)b_n=0\) gives
\begin{equation}\label{eq:series}
 \begin{gathered} \widehat b_n(s)=\sum_{h=0}^\infty v_h(s),\qquad v_0(s)=1,\qquad\\
 v_h(s)=-\frac{s^2}{2h(2n+p+2h)}\,v_{h-1}(s)\quad(h\ge1).\end{gathered}
\end{equation}
For \(0\le s\le S\) and \(n\ge1\), the recurrence gives
\(|v_h(s)|\le(S^2/(4n))^h/h!\). Summation yields
\(\widehat b_n(s)=1+O_S(n^{-1})\), and termwise differentiation gives
\[
 |s\widehat b_n'(s)|\le\sum_{h\ge1}2h|v_h(s)|
 \le \frac{S^2}{2n}\exp\bigl(S^2/(4n)\bigr).
\]
Thus \(d_n(s)=n+s\widehat b_n'(s)/\widehat b_n(s)=n+O_S(n^{-1})\)
uniformly for \(0<s\le S\) as \(n\to\infty\).

\subsection{Static transmission problems on balls}\label{sec:balls}
Setting \(\eps=0\) in the rescaled equations for \(B_s\) gives
\begin{equation}\label{eq:static-pde}
 \begin{cases}
 \Delta E^+=0&\text{in }\R^d\setminus\overline{B_s},\\
 (\Delta+1)E^-=0&\text{in }B_s,\\
 E^+=E^-,\quad\partial_\varrho E^+=\lambda\partial_\varrho E^-&
 \text{on }\partial B_s .
 \end{cases}
\end{equation}
We seek two real solutions \(E_j=(E_j^+,E_j^-)\), \(j=0,1\), of
\eqref{eq:static-pde}, regular at the origin and normalized at infinity by
\[
 E_0^+=
 \begin{cases}
  \log\varrho+O(1),&d=2,\\
  1+O(\varrho^{-1}),&d=3,
 \end{cases}
 \qquad
 E_1^+=\varrho\cos\theta+O(\varrho^{1-d}),
\]
uniformly in direction as \(\varrho\to\infty\). We call \(E_0\) and
\(E_1\) the static monopole and dipole fields, respectively.

For the exterior mode \(\varrho^{-(n+p)}\), the operator
\(s\partial_\varrho\) at \(\varrho=s\) multiplies the trace by
\(-(n+p)\). For the regular interior mode the multiplier is
\(d_n(s)\) when \(b_n(s)\ne0\). Thus the flux condition involves
the difference
\[
 -(n+p)-\lambda d_n(s)=-\mu_n(s).
\]
We call a reference radius \(s>0\) nonresonant if
\begin{equation}\label{eq:regular}
 b_n(s)\ne0,\qquad \mu_n(s)\ne0\qquad(n\ge0).
\end{equation}
The first condition excludes interior Dirichlet eigenmodes.
The second ensures uniqueness under each normalization at infinity.

\Needspace{3\baselineskip}
\begin{lemma}\label{lem:static}
For each nonresonant radius \(s\), the static monopole and dipole
fields \(E_0,E_1\) exist and are unique. Their exterior parts are
\begin{equation}\label{eq:fields}
\begin{aligned}
 E_0^+(\varrho)&=
 \begin{cases}\log\varrho-A(s),&d=2,\\1+A(s)/\varrho,&d=3,\end{cases}\\
 E_1^+(\varrho,\theta)&=\bigl(\varrho+C(s)/\varrho^{d-1}\bigr)\cos\theta
 \qquad(\varrho\ge s).
\end{aligned}
\end{equation}
We denote the traces and scaled exterior derivatives by
\[
 \begin{aligned}
 E_0^+(s)&=F_s,& s\partial_\varrho E_0^+(s)&=Y_{0s},\\
 E_1^+(s,\theta)&=X_s\cos\theta,&
 s\partial_\varrho E_1^+(s,\theta)&=Y_{1s}\cos\theta .
 \end{aligned}
\]
Then
\begin{equation}\label{eq:static-resp}
\begin{gathered}
 F_s=\frac1{\mu_0(s)},\qquad X_s=\frac{d s}{\mu_1(s)},\qquad
 Y_{0s}=1-pF_s,\quad Y_{1s}=ds-(d-1)X_s,\\
 A(s)=\begin{cases}\log s-F_s,&d=2,\\s(F_s-1),&d=3,\end{cases}
 \qquad C(s)=s^{d-1}(X_s-s).
\end{gathered}
\end{equation}
\end{lemma}
\begin{proof}
For uniqueness, let \(W\) be the difference of two solutions with
the same normalization. In each spherical harmonic of degree \(n\),
the exterior radial factor is a multiple of \(\varrho^{-(n+p)}\).
In particular, for \(d=2\) the logarithmic terms cancel at order
zero, leaving only a constant. The corresponding interior factor is
a multiple of \(b_n(\varrho)\) by regularity at the origin. Thus the
transmission conditions give
\[
 \mu_n(s)\Pi_n W^+(s,\cdot)=0\qquad(n\ge0).
\]
By \eqref{eq:regular} the common trace vanishes in every degree,
so both fields \(W^\pm\) vanish.

For existence, take the exterior fields in \eqref{eq:fields}.
Continuity across \(\partial B_s\) determines the interior fields
\[
 E_0^-=F_s\frac{b_0(\varrho)}{b_0(s)},\qquad
 E_1^-=X_s\frac{b_1(\varrho)}{b_1(s)}\cos\theta .
\]
Differentiating \eqref{eq:fields} and imposing the flux conditions gives
\[
 \begin{aligned}
 Y_{0s}&=1-pF_s=\lambda d_0(s)F_s,\\
 Y_{1s}&=s-(d-1)C(s)/s^{d-1}=d s-(d-1)X_s=\lambda d_1(s)X_s .
 \end{aligned}
\]
Thus \(\mu_0(s)F_s=1\) and \(\mu_1(s)X_s=ds\), so both trace
coefficients are nonzero. Evaluating \eqref{eq:fields} at \(s\)
gives \(A(s)\) and \(C(s)\) as in \eqref{eq:static-resp}. With these
coefficients the fields satisfy both transmission conditions and
the prescribed normalizations.
\end{proof}

By \eqref{eq:fields}, two balls of nonresonant radii \(0<r<R\)
give the same exterior fields for \(\varrho\ge R\) precisely when
both \(A\) and \(C\) agree at \(r\) and \(R\). We seek such radii
satisfying
\begin{equation}\label{eq:pair}
 A(r)=A(R),\qquad C(r)=C(R)=-M,\qquad M>R^d.
\end{equation}
The extra condition \(M>R^d\) on the matched pair gives
\[
 X_s=s(1-M/s^d)<0\quad(s=r,R)
\]
and ensures a strict contraction at large orders for \(\lambda\ne1\).
For \(\lambda=1\) the contraction follows instead from bounds on
Bessel ratios.

Throughout the construction \(\rho=r/R\) denotes the radius ratio
and \(\varrho=|\mathbf x|\) the radial coordinate.

\section{Analytic formulation of the matching problem}\label{sec:space}
Fix \(r<R\) satisfying \eqref{eq:regular} and \eqref{eq:pair}.
For nearby domains \(D_1\Subset D_2\), the normalized fields of
\(D_1\) prescribe Cauchy data on \(\partial D_2\). We continue
each interior field inward through the shell and compare it with
a regular solution in \(D_1\). We form the matching map from the
gradient jumps across \(\partial D_1\), omitting one scalar equation
by Lemma~\ref{lem:missing}. The weights and coordinates below allow
us to differentiate this map with respect to both boundaries.

\subsection{Weighted analytic spaces and conformal coordinates}\label{sec:coordinates}
\begin{figure}[!htbp]
\centering
\begin{tikzpicture}[font=\footnotesize,scale=.92]
\definecolor{edge}{RGB}{30,61,94}
\definecolor{soft}{RGB}{218,231,243}
\fill[soft] (0,0) ellipse (1.6 and 1.31);
\fill[white] (0,0) ellipse (.78 and .93);
\draw[black!65,line width=.38pt] (0,0) circle (1.85) (0,0) circle (.41);
\draw[black!70,line width=.52pt,densely dotted] (0,0) circle (.85) (0,0) circle (1.46);
\draw[edge,line width=.85pt] (0,0) ellipse (.78 and .93);
\draw[edge,line width=.9pt,dash pattern=on 3.5pt off 2.1pt] (0,0) ellipse (1.6 and 1.31);
\node[font=\scriptsize] at (0,0) {$D_1$};
\draw[edge,line width=.48pt] (1.14,.15)--(1.64,1.49) node[above,text=black] {shell};
\begin{scope}[shift={(2.48,-.62)}]
\draw[->] (-.12,0)--(6.48,0) node[right] {$\zeta$};
\draw[->] (0,-.08)--(0,1.94) node[above] {$\sigma(\zeta)$};
\draw[densely dotted] (0,1.28) node[left] {$\ell$}--(4.4,1.28);
\draw[densely dotted] (4.4,0)--(4.4,1.28) (6.12,0)--(6.12,1.28);
\draw[edge,very thick] (0,0)--(1.72,0)--(4.4,1.28)--(6.12,1.28);
\foreach \x/\a in {0/-b,1.72/0,4.4/\ell,6.12/L_T}
{\draw (\x,.07)--(\x,-.07) node[below=2pt] {$\a$};}
\node at (.86,-.85) {inner collar};
\node at (3.06,-.85) {shell};
\node at (5.26,-.85) {outer collar};
\fill[edge] (1.72,0) circle (1.45pt) node[above left,text=black] {$\partial D_1$};
\fill[edge] (4.4,1.28) circle (1.45pt) node[above,text=black] {$\partial D_2$};
\end{scope}
\end{tikzpicture}
\caption{Meridian section and weight exponent \(\sigma\).
The shaded shell lies between \(\partial D_1\) (solid) and
\(\partial D_2\) (dashed). The dotted circles have radii \(r,R\)
and the thin solid circles have radii \(s_-,T\).}\label{fig:geometry}
\end{figure}
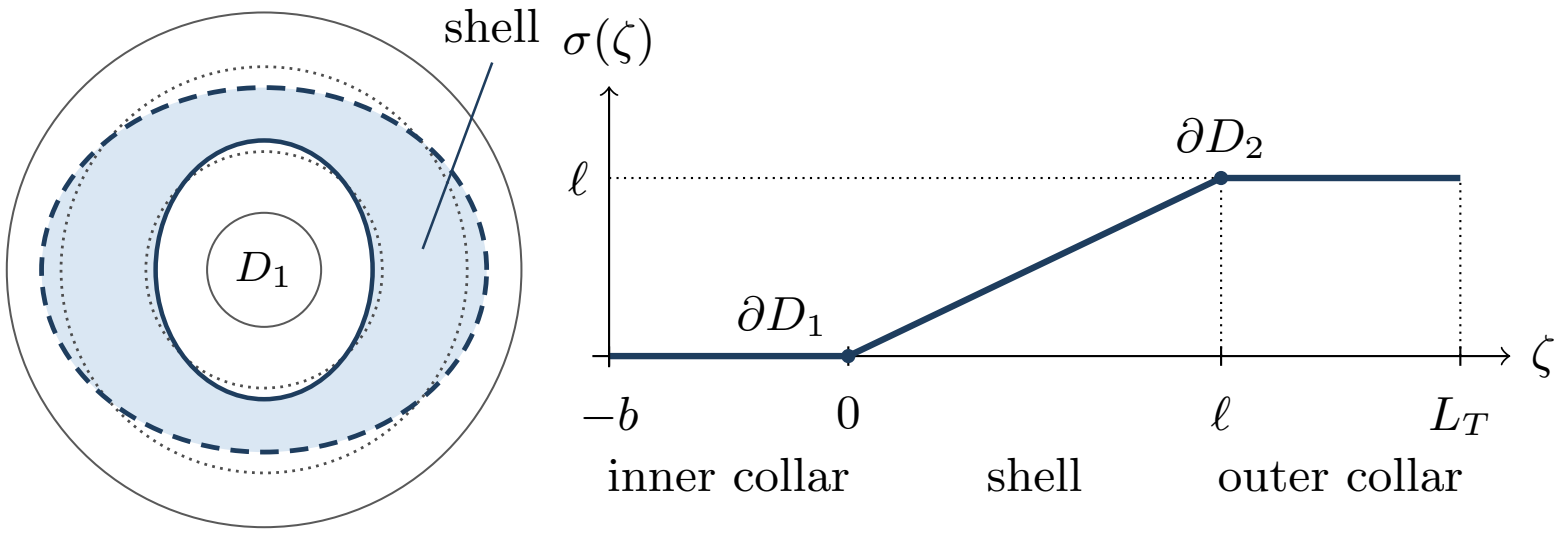

On the reference annulus use the logarithmic radius
\[
 \zeta=\log(\varrho/r),\qquad 0\le \zeta\le\ell_0=\log(R/r)=-\log\rho.
\]
For a perturbed shell we use a strip \(0\le\zeta\le\ell\)
of width \(\ell\) close to \(\ell_0\). We include a collar on
each side, extending to fixed circles of radii \(s_-=re^{-b}<1\)
and \(T=re^{L_T}>R\), where \(b,L_T>0\).
For \(s_-<1\), all \(b_n(s_-)\) are nonzero by \eqref{eq:series},
so we can extend traces regularly into \(B_{s_-}\).
In Figure~\ref{fig:geometry} the interiors of \(J_-=[-b,0]\),
\(J_0=[0,\ell]\) and \(J_+=[\ell,L_T]\) correspond to the inner
collar \(D_1\setminus\overline{B_{s_-}}\), the shell
\(D_2\setminus\overline{D_1}\) and the outer collar
\(B_T\setminus\overline{D_2}\), respectively.
To compensate for the growth of angular modes under inward
continuation, we increase the weight outwards across the shell and keep
it constant on each collar. Its exponent is
\[
 \sigma(\zeta)=\begin{cases}
  0,&\zeta\in[-b,0],\\
  \zeta,&\zeta\in[0,\ell],\\
  \ell,&\zeta\in[\ell,{L_T}].
 \end{cases}
\]

We use polynomial weights to count angular derivatives while keeping
the exponential weight fixed. The equations involve up to two
derivatives of the coordinate map on the collars and only one in
the shell. Taking \(m_0=4\) leaves two derivatives even on the
collars, enough to control curvature. For the exponential weight
we combine \(e^{|n|\sigma(\zeta)}\) with \(\omega^{|n|}\), choosing
\(\omega>1\) close to one in Section~\ref{sec:inverse}.

In both dimensions we use Fourier coefficients for the norms and
the Laurent series defining the coordinates. When \(d=3\), separation of
variables and the linearized equations use Legendre coefficients,
so we need to compare the weighted norms in these two bases.

Write \(\mathbb T=\R/(2\pi\Z)\) and \(t=e^{\ii\theta}\).
For \(a\ge0\) let \(\mathcal A_a\) be the complex Banach space of
series \(f(\theta)=\sum_{n\in\Z} f_n t^n\) with weighted \(\ell^1\) norm
\[
 |f|_a=\sum_{n\in\Z}(1+|n|)^a\omega^{|n|}|f_n|<\infty,
\]
and denote the coefficient space by \(\ell^1_{a,\omega}\).
We use the same norm notation for a series and its coefficients.
For the shapes we use the closed real subspace of even real functions
\(\widetilde{\mathcal A}_a=\{f\in\mathcal A_a:f_{-n}=f_n\in\R\}\).
For gradients we take series \(g\) with real Fourier coefficients,
or equivalently \(g(-\theta)=\ov{g(\theta)}\), so that \(\re g\)
is even and \(\im g\) is odd.

On a closed radial interval \(J\) with continuous weight exponent
\(\sigma\colon J\to[0,\infty)\), let \(\mathcal X_a(J)\) be the
space of series \(f(\zeta,\theta)=\sum_{n\in\Z} f_n(\zeta)t^n\)
with \(f_n\in C(J)\) and finite norm
\[
 \|f\|_a=\sum_{n\in\Z}(1+|n|)^a\omega^{|n|}\sup_{\zeta\in J}e^{|n|\sigma(\zeta)}|f_n(\zeta)|.
\]
Taking the supremum before summation allows a separate estimate
for the radial integral at each order. At \(\zeta=0\) the trace
norm is \(|\cdot|_a\), while at \(\zeta=\ell\) the \(n\)-th coefficient
carries the extra weight \(e^{|n|\ell}\).

We call the exponent \(a\) in the polynomial weight
\((1+|n|)^a\) the \emph{index} of the norm.
Since \(1+|m+j|\le(1+|m|)(1+|j|)\) and
\(|m+j|\le|m|+|j|\), the convolution formula makes
\(\mathcal A_a\) and \(\mathcal X_a(J)\) Banach algebras.
Angular differentiation maps \(\mathcal A_{a+1}\) boundedly into
\(\mathcal A_a\) and \(\mathcal X_{a+1}(J)\) into \(\mathcal X_a(J)\).

For odd \(f\), division by \(\sin\theta\) gives an even function
with \(|f/\sin\theta|_a\le C_\omega |f|_a\), and likewise in
\(\mathcal X_a(J)\). To see this, write
\(f=\sum_{n\ge1}2\ii f_n\sin(n\theta)\). By the identity
\begin{equation}\label{eq:sin-div}
 \frac{\sin(n\theta)}{\sin\theta}=\sum_{j=0}^{n-1}t^{n-1-2j}\qquad(n\ge1),
\end{equation}
the output frequencies are \(m=n-1-2j\). We have
\[
 |m|-n=-1-2\min\{j,n-1-j\},\qquad
 \sum_{j=0}^{n-1}\omega^{|m|-n}\le 2\sum_{j=0}^\infty\omega^{-1-2j},
\]
and \(1+|m|\le1+n\). Summing proves both bounds, since also
\(e^{|m|\sigma}\le e^{n\sigma}\). We use them at the two poles
when estimating \(y^{-1}\partial_y\).

We next compare the two bases for \(d=3\). For an even function
write \(f_k^{\mathrm F}\) and \(f_n^{\mathrm L}\) for its Fourier
and Legendre coefficients, respectively.

\begin{lemma}\label{lem:bases}
Let \(a\ge0\) and \(\omega>1\). For even functions of \(\theta\),
the Fourier and Legendre norms satisfy
\[
 \begin{aligned}
 f(\theta)&=\sum_{n=0}^\infty f_n^{\mathrm L}P_n(\cos\theta),\\
 |f|_a&=\sum_{k\in\Z}(1+|k|)^a\omega^{|k|}|f_k^{\mathrm F}|
 \asymp\sum_{n=0}^\infty(1+n)^{a-1/2}\omega^n|f_n^{\mathrm L}|.
 \end{aligned}
\]
For \(f(\zeta,\theta)=\sum_{n\ge0}f_n^{\mathrm L}(\zeta)P_n(\cos\theta)\)
the corresponding equivalence is
\begin{equation}\label{eq:leg-norm}
 \|f\|_{\mathcal X_a(J)}\asymp
 \sum_{n\ge0}(1+n)^{a-1/2}\omega^n
 \sup_{\zeta\in J} e^{n\sigma(\zeta)}|f_n^{\mathrm L}(\zeta)|.
\end{equation}
The constants in \eqref{eq:leg-norm} are independent of \(J\)
and of the nonnegative weight exponent \(\sigma\).
\end{lemma}
\begin{proof}
Factor the Legendre generating function as
\((1-2z\cos\theta+z^2)^{-1/2}=(1-zt)^{-1/2}(1-zt^{-1})^{-1/2}\).
The coefficient of \(z^n\) gives
\[
 P_n(\cos\theta)=\sum_{j=0}^n \kappa_j\kappa_{n-j}t^{n-2j},\qquad
 \kappa_j\coloneqq 4^{-j}\binom{2j}{j}\le(j+1)^{-1/2},
\]
where the bound follows by induction using
\(\kappa_{j+1}/\kappa_j=(2j+1)/(2j+2)\le\sqrt{(j+1)/(j+2)}\).
For \(0\le j\le n/2\),
\[
 \kappa_{n-j}\le\sqrt{2/(1+n)},\qquad 1+|n-2j|\le1+n,\qquad
 \omega^{|n-2j|}=\omega^n\omega^{-2j}.
\]
Summing the geometric series and using symmetry in \(j,n-j\)
gives \(|P_n(\cos\theta)|_a\le C_\omega(1+n)^{a-1/2}\omega^n\).

Conversely, \(\cos(n\arccos s)\) is a polynomial of degree \(n\),
and its Legendre expansion stops at order \(n\). Writing
\(\cos(n\theta)=\sum_{k=0}^n\alpha_{n,k}P_k(\cos\theta)\), we use
Cauchy--Schwarz and \(\int_{-1}^1P_k(s)^2\dd s=2/(2k+1)\) to obtain
\[
 |\alpha_{n,k}|=\frac{2k+1}{2}\left|\int_{-1}^1 \cos(n\arccos s)P_k(s)\dd s\right|
 \le\frac{2k+1}{2}\sqrt{2}\,\sqrt{\frac{2}{2k+1}}=\sqrt{2k+1}.
\]
For \(0\le k\le n\) we have
\((1+k)^{a-1/2}\sqrt{2k+1}\le\sqrt2(1+n)^a\).
Summing \(\omega^{k-n}\) gives the reverse estimate
\[
 \sum_{k=0}^n(1+k)^{a-1/2}\omega^k|\alpha_{n,k}|
 \le C_\omega(1+n)^a\omega^n .
\]
In both directions the estimates use absolute values and the
output order \(k\) never exceeds the input order \(n\). Thus
\(e^{-(n-k)\sigma(\zeta)}\le1\) before we take the supremum in
\(\zeta\), which proves \eqref{eq:leg-norm}.

When we parametrize each radial interval affinely by \([0,1]\)
below, the weight exponent at a fixed parameter becomes an affine
function of \(\ell\) with slope in \([0,1]\). Differentiating the
extra exponential factor in \(\ell\) therefore costs at most \(n-k\)
each time. For any fixed integer \(l\ge1\) we have
\[
 j^l\omega^{-j}\le C_{\omega,l}\omega^{-j/2}\qquad(j\ge0).
\]
With \(j=n-k\), the remaining geometric factor is summable, so both
changes of basis remain bounded after \(l\) derivatives in \(\ell\).
\end{proof}

A general change of coordinates introduces second derivatives of
the map into the Laplacian. In the shell the varying weight allows
us to recover only one angular derivative when solving the
second-order equation. We therefore use a conformal map there,
so that the planar Laplacian changes only by a scalar factor.
On the collars the constant weight lets us recover two angular
derivatives and thus use smooth cutoffs near the fixed circles.

Write \(j_+=\max(j,0)\). For \(\ell\) near \(\ell_0\) and a small
real sequence \(\xi=(\xi_j)_{j\in\Z}\in\ell^1_{m_0,\omega}\), define
the meridian map in the shell by
\begin{equation}\label{eq:map}
 Z(\zeta,\theta)=x(\zeta,\theta)+\ii y(\zeta,\theta)
 =r e^\zeta t+\sum_{j\in\Z}\xi_j e^{j\zeta-2\ell j_+}t^j
 \qquad(0\le\zeta\le\ell).
\end{equation}
The Laurent series in \(e^{\zeta+\ii\theta}\) makes \(Z\)
holomorphic in \(\zeta+\ii\theta\), so \(Z_\theta=\ii Z_\zeta\).
We included \(e^{-2\ell j_+}\) because
\[
 e^{|j|\zeta+j\zeta-2\ell j_+}
 =\begin{cases}1,& j\le0,\\ e^{-2j(\ell-\zeta)},&j>0\end{cases}
 \quad\le1\qquad (0\le\zeta\le\ell).
\]
At \(\zeta=\ell\) the displacement coefficient is \(\xi_j e^{-|j|\ell}\).

On the collars we extend the displacement \(Z-re^\zeta t\)
so that it vanishes near the fixed end circles. Choose smooth
\(\chi_\pm\colon[0,1]\to[0,1]\) with \((\chi_-,\chi_+)=(0,1)\)
near \(0\) and \((\chi_-,\chi_+)=(1,0)\) near \(1\). Set
\begin{equation}\label{eq:collars}
 Z(\zeta,\theta)=\begin{cases}
  r e^\zeta t+\chi_-\!\left(\dfrac{\zeta+b}{b}\right)\displaystyle\sum_{j\in\Z}\xi_j e^{-2\ell j_+}t^j,
  &\zeta\in[-b,0],\\[10pt]
  r e^\zeta t+\chi_+\!\left(\dfrac{\zeta-\ell}{{L_T}-\ell}\right)\displaystyle\sum_{j\in\Z}\xi_j e^{-|j|\ell}t^j,
  &\zeta\in[\ell,{L_T}].
 \end{cases}
\end{equation}

At \(\zeta=0,\ell\) the maps in \eqref{eq:collars} agree with
\eqref{eq:map} as functions of \(\theta\), so both \(Z\) and
\(Z_\theta\) are continuous across the interfaces. The map is
smooth on each piece but need not be conformal on the collars,
so \(Z_\zeta\) may jump.

Both the intervals and the norms depend on \(\ell\). To differentiate
with respect to the shapes, we put the functions on a fixed interval
and include the varying weight in their coefficients. Parametrize
each \(J\) by \(\alpha\in[0,1]\) using
\[
 \zeta_{J_-}(\alpha)=b(\alpha-1),\qquad
 \zeta_{J_0}(\alpha)=\ell\alpha,\qquad
 \zeta_{J_+}(\alpha)=\ell+\alpha(L_T-\ell).
\]
The map
\[
 (\mathcal T_J f)_n(\alpha)=e^{|n|\sigma(\zeta_J(\alpha))}f_n(\zeta_J(\alpha))\qquad(\alpha\in[0,1],\ n\in\Z)
\]
is a linear isometry from \(\mathcal X_a(J)\) onto
\(\mathcal Y_a=\ell^1_{a,\omega}(C([0,1]))\), with norm
\(\sum_n(1+|n|)^a\omega^{|n|}\|g_n\|_{C([0,1])}\).
We evaluate boundary traces at \(\alpha=0,1\).

\begin{lemma}\label{lem:chart}
For \((\xi,\ell)\) sufficiently close to \((0,\ell_0)\) in
\(\ell^1_{m_0,\omega}\times\R\) with real coefficients \(\xi_j\), the map \(Z\) in
\eqref{eq:map}--\eqref{eq:collars} has the following properties.

\textup{(i)}
The map is injective on \([-b,L_T]\times\mathbb T\) and has positive
Jacobian on each piece. The curves at \(\zeta=0,\ell\), rotated
about the first axis when \(d=3\), bound strictly convex domains
\(D_1\Subset D_2\) with real analytic boundaries and positive
principal curvatures. Their radial functions depend continuously
on \((\xi,\ell)\) in \(C^2(\Sp^{d-1})\).

\textup{(ii)}
For \(J\in\{J_-,J_0,J_+\}\), the map
\[
 (\xi,\ell)\longmapsto
 \bigl(\mathcal T_J\partial_\zeta^j Z\bigr)_{j=0}^2
 \in\prod_{j=0}^2\mathcal Y_{m_0-j}
\]
is \(C^1\).
\end{lemma}
\begin{proof}
Since \(m_0=4\), \(\mathcal A_{m_0}\) embeds continuously into
\(C^4(\mathbb T)\). For small \(|\xi|_{m_0}\) and \(|\ell-\ell_0|\),
the chart is close to \(re^\zeta t\) in \(C^4\) on each piece.
Its Jacobian
\(\im(\ov{Z_\zeta}Z_\theta)\) stays positive, as does
\(\partial_\theta\varphi\) for the physical angle \(\varphi=\arg Z\).
For fixed \(\zeta\), the curve winds once around the origin by
closeness to the reference circle. Hence \(\theta\mapsto\varphi\)
is a diffeomorphism of \(\mathbb T\).
Along a ray the radius increases because
\[
 \left.\frac{\partial |Z|}{\partial\zeta}\right|_{\varphi}
 =\frac{\im(\ov{Z_\zeta}Z_\theta)}{|Z|\,\partial_\theta\varphi}>0 .
\]
Continuity across the two interfaces therefore gives global injectivity.
The curves \(Z(0,\mathbb T)\) and \(Z(\ell,\mathbb T)\) bound
\(D_1\Subset D_2\) for \(d=2\). For \(d=3\), they generate the two
boundaries by rotation about the first axis. Since \(\xi_j\) is
real, \(Z(\zeta,-\theta)=\ov{Z(\zeta,\theta)}\), so \(x\) is even
and \(y\) is odd in \(\theta\). At either pole \(\theta_0=0,\pi\)
we have \(y_\theta\ne0\). Thus \(\theta-\theta_0\) is an odd
analytic function of \(y\), and \(x\) is analytic in \(y^2\).
Replacing \(y^2\) by the sum of the squares of the two transverse
coordinates proves analyticity also at the poles for \(d=3\).

Inverting \(\theta\mapsto\varphi\) gives radial functions
\(\varrho_1,\varrho_2\) that depend continuously on \((\xi,\ell)\)
in the \(C^2\) norm in the polar angle. To obtain continuity in
\(C^2(\Sp^{d-1})\) for \(d=3\), we must also control the spherical
Hessian at the poles. For a function \(f(\varphi)\) its eigenvalues
are \(f''(\varphi)\) and \(\cot\varphi\,f'(\varphi)\). Since \(f'\)
vanishes at both poles, the latter term is bounded by \(\|f''\|_\infty\)
and tends to \(f''\) at each pole. The same estimate applies to differences.
Closeness to the reference spheres in \(C^2(\Sp^{d-1})\) preserves
strict convexity and positivity of the principal curvatures.

To prove (ii), we first express radial derivatives on the fixed interval.
In mode \(n\) the operator
\(\mathcal T_J\partial_\zeta\mathcal T_J^{-1}\) is
\[
 \begin{cases}
  (\zeta_J')^{-1}\partial_\alpha,& J=J_-,J_+,\\
  \ell^{-1}\partial_\alpha-|n|,& J=J_0.
 \end{cases}
\]
Multiplication by \(|n|\) maps \(\mathcal Y_{a+1}\) boundedly
into \(\mathcal Y_a\). Thus for \(g=\mathcal T_J f\) the two triples
\[
 (g,\partial_\alpha g,\partial_\alpha^2 g),\qquad
 (\mathcal T_J f,\mathcal T_J\partial_\zeta f,
                  \mathcal T_J\partial_\zeta^2 f)
\]
are related by a bounded invertible linear map on
\(\mathcal Y_{m_0}\times\mathcal Y_{m_0-1}\times\mathcal Y_{m_0-2}\).
Indeed, expand the first two powers of the operator above, using
\(\partial_\alpha=\ell(\mathcal T_{J_0}\partial_\zeta\mathcal T_{J_0}^{-1}+|n|)\)
for the inverse on the shell. Both maps depend smoothly on \(\ell\).

For the coordinate map, the \(j\)-th coefficient of
\(\mathcal T_J(Z-re^\zeta t)\) is
\[
 \begin{cases}
 \chi_-(\alpha)\xi_j e^{-2\ell j_+},& J=J_-,\\
 \xi_j e^{-2\ell j_+(1-\alpha)},&J=J_0,\\
 \chi_+(\alpha)\xi_j,&J=J_+ .
 \end{cases}
\]
On \(J_+\) the weight cancels \(e^{-|j|\ell}\).
On the other two intervals, \(\sup_{s\ge0}s^k e^{-s}<\infty\)
for \(k=1,2\) bounds the first two \(\ell\)-derivatives of
the multipliers uniformly in \(j,\alpha\). Each radial derivative
contributes at most one factor \(C(1+|j|)\), absorbed by lowering
the index by one. The same bounds thus hold for both radial
derivatives in their respective spaces. As the width changes from
\(\ell\) to \(\ell'\), the uniform second derivative bounds give a
Taylor remainder \(O(|\ell'-\ell|^2)\) in operator norm for the part
linear in \(\xi\). The reference term \(re^\zeta t\) depends smoothly
on \(\ell\) in the fixed coordinates, which proves (ii).
\end{proof}

In these coordinates pointwise multiplication becomes
\[
 \bigl(\mathcal T_J(fg)\bigr)_n(\alpha)
 =\sum_{m+j=n}e^{-(|m|+|j|-|n|)\sigma(\zeta_J(\alpha))}(\mathcal T_J f)_m(\alpha)(\mathcal T_J g)_j(\alpha).
\]
Let \(L_{m,j}=|m|+|j|-|m+j|\ge0\). Each \(\ell\)-derivative of
the exponential contributes at most a factor \(L_{m,j}\).
The first two \(\ell\)-derivatives of multiplication in these coordinates
are bounded bilinear maps, since the ratio of exponential weights gives
\(L_{m,j}^k\omega^{-L_{m,j}}\le C_{\omega,k}\) for \(k=1,2\).
For changes of basis and division by \(\sin\theta\), the same
derivative bounds follow from the estimate on differences of orders
in the proof of Lemma~\ref{lem:bases} and the expansion \eqref{eq:sin-div}.

To vary the two boundaries independently, we use their normal
velocities at the reference spheres. Let
\(\delta\mapsto(\xi_\delta,\ell_\delta)\) be a \(C^1\) path through
\((0,\ell_0)\) at \(\delta=0\), and denote the outward normal
velocities of the inner and outer spheres by \(h,H\), respectively.
Set \(\widetilde H_n=\rho^{-n}H_n\) for \(n\ge0\), using Fourier
coefficients for \(d=2\) and Legendre coefficients for \(d=3\).

\begin{lemma}\label{lem:velocities}
The map
\[
 (\dot\xi,\dot\ell)\longmapsto(h,\widetilde H)
\]
is a bounded linear isomorphism from the real subspace of
\(\ell^1_{m_0,\omega}\times\R\) with real Laurent coefficients
onto \(\widetilde{\mathcal A}_{m_0}^2\).
\end{lemma}
\begin{proof}
At the reference spheres the outward unit normal is \(t=e^{\ii\theta}\).
Dots denote derivatives at zero, taken at fixed \((\zeta,\theta)\)
for the shell map \(Z_\delta\).
At the outer boundary the endpoint \(\ell_\delta\) also moves. By \eqref{eq:map},
\[
 \begin{aligned}
 \dot Z(0,\theta)&=\sum_{j\in\Z}\dot\xi_j\rho^{2j_+}t^j,\\
 \left.\frac{\dd}{\dd \delta} Z_\delta(\ell_\delta,\theta)\right|_{\delta=0}
 &=\dot Z(\ell_0,\theta)+R\dot\ell\,t
 =\sum_{j\in\Z}\dot\xi_j\rho^{|j|}t^j+R\dot\ell\,t .
 \end{aligned}
\]
Projecting the velocities onto \(t\) gives \(h,H\), respectively.
In both dimensions we take Fourier coefficients and weight the
outer velocity to obtain
\begin{equation}\label{eq:disp-coords}
\begin{gathered}
 h_0^{\mathrm F}=\rho^{2}\dot\xi_1,\qquad
 H_0^{\mathrm F}=\rho^{-1} h_0^{\mathrm F}+R\dot\ell,\\
 2h_n^{\mathrm F}=\rho^{2(n+1)}\dot\xi_{1+n}+\dot\xi_{1-n},\qquad
 2\rho^{-n}H_n^{\mathrm F}=\rho\dot\xi_{1+n}+\rho^{-1}\dot\xi_{1-n}\quad(n\ge1).
\end{gathered}
\end{equation}
Each coefficient of \(\dot\xi\) occurs in exactly one of these systems.
Solving gives
\begin{gather*}
 \dot\xi_1=\rho^{-2} h_0^{\mathrm F},\qquad
 \dot\ell=R^{-1}(H_0^{\mathrm F}-\rho^{-1} h_0^{\mathrm F}),\\
 \dot\xi_{1+n}=\frac{2(\rho^{-n}H_n^{\mathrm F}-\rho^{-1}h_n^{\mathrm F})}{\rho(1-\rho^{2n})},
 \qquad \dot\xi_{1-n}=2h_n^{\mathrm F}-\rho^{2(n+1)}\dot\xi_{1+n}\quad(n\ge1).
\end{gather*}
Since \(\rho(1-\rho^{2n})\ge\rho(1-\rho^2)>0\), these inverses
are uniformly bounded in \(n\ge1\) for fixed radii. The forward
matrices are also uniformly bounded, and shifting the indices by
one changes the weights by at most a fixed factor. Thus the map
to the pair with Fourier coefficients \(h_k^{\mathrm F}\) and
\(\rho^{-|k|}H_k^{\mathrm F}\) is an isomorphism onto
\(\widetilde{\mathcal A}_{m_0}^2\). This proves the assertion for \(d=2\).

For \(d=3\), the linearized equations use Legendre coefficients.
For the outer displacement we must undo the Legendre weight
before changing basis, then apply the Fourier weight. With the
superscripts introduced before \eqref{eq:leg-norm}, the steps are
\[
 \widetilde H_n^{\mathrm L}
 \ \longmapsto\ H_n^{\mathrm L}=\rho^n\widetilde H_n^{\mathrm L}
 \ \longmapsto\ H_k^{\mathrm F}
 \ \longmapsto\ \rho^{-|k|}H_k^{\mathrm F}.
\]
For example, if the weighted Legendre series is \(P_2(\cos\theta)\),
then \(H=\rho^2(1+3\cos(2\theta))/4\). Its constant Fourier coefficient
is \(\rho^2/4\), whereas converting the weighted series directly gives
\(1/4\). The identity
\((\omega/\rho)^n|H_n^{\mathrm L}|=\omega^n|\widetilde H_n^{\mathrm L}|\)
allows us to apply Lemma~\ref{lem:bases}
to \(H\) at base \(\omega/\rho\). The resulting Fourier norm is
exactly the norm of \((\rho^{-|k|}H_k^{\mathrm F})_k\) at base
\(\omega\). Applying the same lemma to \(\widetilde H\) at base
\(\omega\) shows that the conversion above and its inverse are
bounded. The inner velocity \(h\) needs no change of weight.
\end{proof}

Denote the inverse in Lemma~\ref{lem:velocities} by \(\mathcal C\).
We take \((h,\widetilde H)\) as shape coordinates by setting
\[
 (\xi,\ell-\ell_0)=\mathcal C(h,\widetilde H).
\]
At the reference spheres \(h,H\) give the first normal variations.
For finite displacements the polar angle also changes, so we
reparametrize the two curves to obtain their radial functions.

\subsection{The direct transmission problem and its static limit}\label{sec:direct}
For \(\eps>0\), let \(U\) be the unique total field for \(D_1\)
with incident wave \(u_\eps=e^{\ii\eps x}\) (Section~\ref{sec:problem}).
We seek two real fields whose values and first two radial derivatives
have limits in the weighted spaces as \(\eps\to0\). To retain the
angular dependence of the incident wave, we must resolve terms
of order \(\eps\). For \(d=2\), however, the eigenvalue of the
exterior Dirichlet-to-Neumann operator on constants tends to zero
only logarithmically. We first impose the static condition on
this mode, then recover the outgoing solution by solving one
scalar equation.

The outer interface is auxiliary in this subsection. Of the conditions
on the radii we use only \eqref{eq:regular} at \(s=r\).

For \(d=2\) let \(\mathscr H_n=H_n^{(1)}\) be the outgoing Hankel
function and for \(d=3\) let \(\mathscr H_n=h_n^{(1)}\) be the
outgoing spherical Hankel function. On \(\partial B_T\) we
multiply the exterior Dirichlet-to-Neumann operator by \(T\), since
\(\partial_\zeta=T\partial_\varrho\) there. By separation of
variables \cite{ck}, the resulting operator \(N\) is diagonal
in the natural angular basis, with eigenvalues
\[
 N_n(z)=\frac{z\mathscr H_n'(z)}{\mathscr H_n(z)},\qquad z=\eps T\quad(n\ge0).
\]

The constant mode behaves differently in the two dimensions. For \(d=3\),
\(N_0(z)=-1+\ii z\), whereas for \(d=2\) the series in
\cite[(3.74)--(3.75)]{ck} and their termwise derivatives give
\[
 N_0(z)^{-1}=\log(z/2)+\gamma_E-\ii\pi/2+O\bigl(z^2(1+|\log z|)^2\bigr)\qquad(d=2),
\]
where \(\gamma_E\) is Euler's constant. In particular,
\(\im N_0(\eps T)\asymp|\log\eps|^{-2}\) for \(d=2\), so the
coefficient of \(\Pi_0\re U\) in the boundary equation for
\(\im U/\eps\) would grow like \(1/(\eps|\log\eps|^2)\).
To remove this term we replace the constant eigenvalue by its
static value, defining \(\widetilde N\) in both dimensions by
\begin{equation}\label{eq:modified}
 \widetilde N_0=-p,\qquad \widetilde N_n=N_n(z)\quad(n\ge1).
\end{equation}
Define the static operator \(\mathcal N\) by
\(\mathcal N\Pi_n v=-(n+p)\Pi_n v\) for \(n\ge0\).
For an even complex trace \(v=\sum_{n\in\Z}v_n t^n\), set
\[
 |v|_{a,\ell}=\sum_{n\in\Z}(1+|n|)^a(\omega e^\ell)^{|n|}|v_n|.
\]

\begin{lemma}\label{lem:modified-dtn}
For sufficiently small \(\eps>0\),
\begin{equation}\label{eq:modified-small}
 \sup_{n\ge0}|\widetilde N_n+n+p|\le C\eps^2(1+|\log\eps|).
\end{equation}
Moreover, uniformly for \(\ell\) near \(\ell_0\),
\[
 \begin{aligned}
 |\widetilde N v|_{m_0-1,\ell}+|\mathcal N v|_{m_0-1,\ell}
 &\le C|v|_{m_0,\ell},\\
 |(\widetilde N-\mathcal N)v|_{m_0,\ell}
 &\le C\eps^2(1+|\log\eps|)|v|_{m_0,\ell}.
 \end{aligned}
\]
For fixed \(\ell\), the difference \(\widetilde N-\mathcal N\)
is continuous in \(\eps\) in operator norm at index \(m_0\),
with value zero at \(\eps=0\).
\end{lemma}
\begin{proof}
For \(n\ge1\) the Hankel recurrence gives
\(Q_n(z)\coloneqq N_n(z)+n+p=z\mathscr H_{n-1}(z)/\mathscr H_n(z)\), so
\[
 Q_1(z)=-\frac{z^2}{N_0(z)},\qquad Q_{n+1}(z)=\frac{z^2}{2n+p-Q_n(z)}\quad(n\ge1).
\]
For small \(z=\eps T>0\), \(|Q_1(z)|=O(z^2(1+|\log z|))<1/2\).
Induction gives \(|Q_{n+1}(z)|\le z^2/n\) for \(n\ge1\), proving
\eqref{eq:modified-small}. Since \(\mathcal N\) has eigenvalues
\(-(n+p)\), the two trace estimates follow directly for \(d=2\)
and by Lemma~\ref{lem:bases} at base \(\omega e^\ell\) for \(d=3\).
For \(n>n_0\ge1\) the eigenvalues of \(\widetilde N-\mathcal N\)
have modulus at most \(z^2/n_0\). Truncating to \(n\le n_0\) thus
approximates this difference in operator norm uniformly for small
\(z\). Since each retained eigenvalue varies continuously with
\(\eps>0\), so does the operator, and \eqref{eq:modified-small}
gives continuity at zero with \(\widetilde N(0)=\mathcal N\).
\end{proof}

The same estimates hold with \(T\) replaced by \(s\in[T,2T]\).
Integrating the logarithmic derivative for \(n\ge1\) gives
\[
 \left|\frac{\mathscr H_n(\eps\varrho)}{\mathscr H_n(\eps T)}\right|
 =\exp\left(\int_T^\varrho \re N_n(\eps s)\frac{\dd s}{s}\right)
 \le\left(\frac{T}{\varrho}\right)^{n+p}\exp\bigl(C\log(\varrho/T)\bigr),
\]
for \(T\le\varrho\le2T\). The eigenvalue bound and the radial
equation give factors at most \(C(1+n)\) and \(C(1+n)^2\) for
one and two radial derivatives. The constant mode is smooth for
each fixed \(\eps>0\).

By Lemma~\ref{lem:modified-dtn}, the modified boundary condition
is a small perturbation of its static limit. We now formulate the
transmission problem on the three intervals of Section~\ref{sec:coordinates},
with \((\partial_\zeta-\widetilde N)E=g\) at \(\zeta=L_T\).
For the coefficients \(e_n\) of \(E\) in the natural angular basis,
we impose \(e_n'(-b)=d_n(s_-)e_n(-b)\), where the prime denotes \(\partial_\zeta\). Since \(s_-<1\),
the alternating series \eqref{eq:series} gives
\(\widehat b_n(s_-)\ge1-s_-^2/[2(2n+p+2)]\ge1-s_-^2/4>0\).
In particular \(d_n(s_-)\) is defined for all \(n\), and for
\(0\le\varrho\le s_-\),
\[
 \left|\frac{b_n(\varrho)}{b_n(s_-)}\right|\le\frac{4}{3}\left(\frac{\varrho}{s_-}\right)^n.
\]
Multiplying each boundary coefficient by \(b_n(\varrho)/b_n(s_-)\)
gives a uniformly convergent series on \(\overline{B_{s_-}}\).
Its sum is regular at the origin because it solves the Helmholtz
equation in distributions. Near \(s_-\) the radial equation and the
exponential weights also give convergence after differentiation,
so the radial derivative of mode \(n\) at \(s_-\) is
\(b_n'(s_-)e_n(-b)/b_n(s_-)\), as required.
In Section~\ref{sec:glue} we use this regular extension to derive
the inner boundary condition \eqref{eq:core} for \(W_{\mathrm{in}}\).

In the coordinates \((\zeta,\theta)\) the metric has coefficients
\(\mathsf g_{kj}=\re(Z_k\ov{Z_j})\), \(k,j\in\{\zeta,\theta\}\).
On \(J_0\) conformality gives
\(\mathsf g_{\zeta\zeta}=\mathsf g_{\theta\theta}=|Z_\zeta|^2\), \(\mathsf g_{\zeta\theta}=0\)
and \(|Z_\zeta|^2E_y=y_\zeta E_\zeta+y_\theta E_\theta\).
For \(y\ne0\),
\[
 \nabla_{\zeta,\theta}\log|y|=(1,\cot\theta)+
 \nabla_{\zeta,\theta}\log\left(\frac{y}{r e^\zeta\sin\theta}\right).
\]
Multiplying \(L_\eps E=0\) by \(|Z_\zeta|^2\) therefore gives
\begin{equation}\label{eq:pull}
 E_{\zeta\zeta}+p E_\zeta+\mathcal L E
 +p\nabla_{\zeta,\theta}\log\left(\frac{y}{r e^\zeta\sin\theta}\right)\cdot\nabla_{\zeta,\theta}E
 +\eps^2|Z_\zeta|^2 E=0 \qquad\text{on }J_0.
\end{equation}
At the poles we extend the quotient by continuity. By \eqref{eq:sin-div},
\[
 \left\|\frac{y}{r e^\zeta\sin\theta}-1\right\|_{\mathcal X_{m_0}(J_0)}
 \le C|\xi|_{m_0}.
\]
For \(C|\xi|_{m_0}<1\) the power series for the logarithm about
one converges in this algebra. Its gradient belongs to
\(\mathcal X_{m_0-1}(J_0)\). No second derivative of \(Z\) enters
\eqref{eq:pull}, so the last two terms map
\[
 (E,E_\zeta,E_{\zeta\zeta})\in
 \mathcal X_{m_0}(J_0)\times\mathcal X_{m_0-1}(J_0)
 \times\mathcal X_{m_0-2}(J_0)
 \quad\text{into }\mathcal X_{m_0-1}(J_0).
\]

On the collars \(J_\pm\) set
\(\mathcal J=\sqrt{\det\mathsf g}\), \(\mathsf g^{kj}=(\mathsf g^{-1})_{kj}\) and
sum over repeated indices. Take \(\varsigma=1\) on \(J_-\)
and \(\varsigma=\eps\) on \(J_+\). Multiplying \(L_\varsigma E=0\)
by \(r^2e^{2\zeta}\) gives
\[
 r^2 e^{2\zeta}\Bigl[\mathcal{J}^{-1}\partial_k(\mathcal{J}\mathsf g^{kj}\partial_j E)
 +p y^{-1}\mathsf g^{kj}y_k\partial_j E+\varsigma^2 E\Bigr]=0 \qquad\text{on }J_\pm.
\]
Here \(\mathsf g^{k\zeta}y_k\) is odd in \(\theta\) and \(\mathsf g^{k\theta}y_k\)
is even. Since \(E\) is even, the numerator
\[
 (\mathsf g^{k\zeta}y_k)E_\zeta+(\mathsf g^{k\theta}y_k)E_\theta
\]
is odd. We divide by \(\sin\theta\) using \eqref{eq:sin-div}
and multiply by \(\sin\theta/y\), which is bounded in
\(\mathcal X_{m_0}(J_\pm)\) by the same argument as on the shell.
The coefficients \(\partial_k(\mathcal J \mathsf g^{kj})\) contain second
derivatives of \(Z\), so on a collar the perturbation takes values
in \(\mathcal X_{m_0-2}(J_\pm)\).

We impose continuity of \(E\) at both interfaces. At \(\zeta=0\)
the normal derivatives satisfy \(\partial_\nu E^+=\lambda\partial_\nu E^-\),
while at \(\zeta=\ell\) they agree because the two charts there
describe the same exterior field. Since
\(\partial_\nu E=(\mathsf g^{\zeta\zeta})^{-1/2}\mathsf g^{\zeta j}\partial_j E\)
uses only first derivatives of \(Z\), the changes in these two
boundary equations have trace index \(m_0-1\).

For the reference problem we take \(Z=re^\zeta t\) and \(\eps=0\)
at fixed \(\ell\) near \(\ell_0\). Thus on the three intervals
\(J_-,J_0,J_+\) we solve
\[
 E_{\zeta\zeta}+pE_\zeta+\mathcal L E
 +\mathbf1_{J_-}r^2e^{2\zeta}E=f,
\]
where \(f\) equals \(f_-,f_{\mathrm{sh}},f_+\), respectively.
We retain the regularity condition at \(-b\), impose continuity
of \(E\) at both interfaces and prescribe
\[
 j_1=E_\zeta(0^+)-\lambda E_\zeta(0^-),\quad
 j_2=E_\zeta(\ell^+)-E_\zeta(\ell^-),\quad
 e_n'({L_T})+(n+p)e_n({L_T})=g_n .
\]
The collar data have index \(m_0-2\), while the shell and boundary
data have index \(m_0-1\). The traces at \(\zeta=\ell,L_T\) carry
the extra weight \(e^{|n|\ell}\) in Fourier mode \(n\).

Let \(\mathscr Y\) be the product of these six data spaces after
applying \(\mathcal T_J\) to the volume data and the corresponding
trace weights to \(j_1,j_2,g\). For the solution triples
\((\mathcal T_J E,\mathcal T_J\partial_\zeta E,
\mathcal T_J\partial_\zeta^2 E)\) we use the fixed space
\[
 \mathscr X=\prod_{J\in\{J_-,J_0,J_+\}}\prod_{k=0}^2\mathcal Y_{m_0-k}.
\]
We use even angular series and the sum norm in both spaces.

\begin{lemma}\label{lem:annulus-inverse}
Assume \eqref{eq:regular} at \(s=r\). For \(\ell\) near \(\ell_0\)
the reference problem has a unique solution for each datum in
\(\mathscr Y\). The solution operators
\(S_\ell\colon\mathscr Y\to\mathscr X\) are uniformly bounded
for \(\ell\) near \(\ell_0\) and depend \(C^1\) on \(\ell\) in
operator norm.
\end{lemma}
\begin{proof}
For large \(n\) we first place the potential term
\(-r^2e^{2\zeta}E\) on the right in \(J_-\). Write \(f_n\) for the
resulting right side at order \(n\) on each interval. The homogeneous
equation for \(e_n''+pe_n'-n(n+p)e_n=f_n\) has solutions
\(e^{n\zeta}\) and \(e^{-(n+p)\zeta}\). To integrate each in its
direction of decay, set
\[
 w_n^+=\frac{e_n'+(n+p)e_n}{2n+p},\qquad w_n^-=\frac{n e_n-e_n'}{2n+p},
\]
so that \(e_n=w_n^++w_n^-\), \(e_n'=n w_n^+-(n+p)w_n^-\), and
\[
 (w_n^+)'=n w_n^++\frac{f_n}{2n+p},\qquad
 (w_n^-)'=-(n+p)w_n^--\frac{f_n}{2n+p}.
\]
On \([\zeta_-,\zeta_+]\) integrate \(w_n^+\) backward from
\(\zeta_+\) and \(w_n^-\) forward from \(\zeta_-\).
After multiplication by the weight \(e^{n\sigma(\zeta)}\), the
kernels acting on the weighted right side are
\[
 \begin{aligned}
 &e^{-n(s-\zeta+\sigma(s)-\sigma(\zeta))} &&(s\ge\zeta),\\
 &e^{-(n+p)(\zeta-s)+n(\sigma(\zeta)-\sigma(s))} &&(s\le\zeta).
 \end{aligned}
\]
On a collar \(\sigma\) is constant, so integrating either kernel
gives \(O(n^{-1})\) and the factor \((2n+p)^{-1}\) brings the
bound to \(O(n^{-2})\). In the shell both kernels are still
bounded by one, but the forward kernel reduces to \(e^{-p(\zeta-s)}\).
Its integral is bounded by \(\ell\), so we obtain only \(O(n^{-1})\)
on \(J_0\). This explains the additional derivative required of
\(f_{\mathrm{sh}}\).

At the outer end \(w_n^+(L_T)=g_n/(2n+p)\). At the inner end
\(e_n'(-b)=d_n(s_-)e_n(-b)\), so
\[
 w_n^-(-b)=\frac{n-d_n(s_-)}{n+p+d_n(s_-)}\,w_n^+(-b)=O(n^{-2})w_n^+(-b).
\]
Let \((\zeta_1,\zeta_2)=(0,\ell)\), and take \(\lambda_*=\lambda\)
at the first interface and \(\lambda_*=1\) at the second.
At \(\zeta_*=\zeta_j\), \(j=1,2\), denote the common value of \(e_n\) by
\(e_*\) and set \(\mathscr J_n=e_n'(\zeta_*^+)-\lambda_*e_n'(\zeta_*^-)\).
Then
\[
 (n+p+\lambda_* n)e_*=(2n+p)\bigl(w_n^+(\zeta_*^+)+\lambda_* w_n^-(\zeta_*^-)\bigr)-\mathscr J_n,
\]
so the two amplitudes approaching an interface determine the two
leaving it. Here direction refers to integration in \(\zeta\).
For \(j=1,2\), denote the weighted incoming amplitudes by
\(a_j^\pm\) and the outgoing ones by \(\widehat a_j^\pm\),
with superscripts indicating the side of the interface. Explicitly,
\[
 \begin{aligned}
 a_j^-&=e^{n\sigma(\zeta_j)}w_n^-(\zeta_j^-),&
 a_j^+&=e^{n\sigma(\zeta_j)}w_n^+(\zeta_j^+),\\
 \widehat a_j^-&=e^{n\sigma(\zeta_j)}w_n^+(\zeta_j^-),&
 \widehat a_j^+&=e^{n\sigma(\zeta_j)}w_n^-(\zeta_j^+).
 \end{aligned}
\]
Since \(w_n^++w_n^-=e_*\) on either side, putting
\(\Lambda_n=n+p+\lambda_*n\) gives
\[
 \binom{\widehat a_j^-}{\widehat a_j^+}
 =\left[\frac{2n+p}{\Lambda_n}
 \begin{pmatrix}\lambda_*&1\\ \lambda_*&1\end{pmatrix}-\operatorname{Id}\right]\binom{a_j^-}{a_j^+}
 -\frac{e^{n\sigma(\zeta_j)}\mathscr J_n}{\Lambda_n}\binom11 .
\]
The matrix is uniformly bounded for \(n\ge1\), and the coefficient
of the weighted jump is \(O(n^{-1})\). Integrating the two scalar
equations on the three intervals gives
\begin{equation}\label{eq:transfers}
 \begin{aligned}
 a_{1}^-&=A_1+\mathfrak r_n \widehat a_{1}^-,& a_{1}^+&=B_1+e^{-2n\ell}\widehat a_{2}^-,\\
 a_{2}^-&=A_2+e^{-p\ell}\widehat a_{1}^+,& a_{2}^+&=B_2,
 \end{aligned}
\end{equation}
where \(|\mathfrak r_n|\le Cn^{-2}\) by the condition at \(-b\)
and the two decaying factors on \(J_-\). The terms \(A_j,B_j\)
come from the integrals and the end data just estimated.

Omitting \(\mathfrak r_n\widehat a_1^-\) and
\(e^{-2n\ell}\widehat a_2^-\) makes \eqref{eq:transfers} triangular
even with the factor \(e^{-p\ell}\), which equals one for \(d=2\).
Indeed, \(a_1^-=A_1\) and \(a_1^+=B_1\) determine
\(\widehat a_1^-,\widehat a_1^+\) at the first interface. We can
then compute \(a_2^-\), which together with \(a_2^+=B_2\) determines
\(\widehat a_2^-,\widehat a_2^+\) at the second interface.
Thus the triangular system has a uniformly bounded inverse.
The two omitted terms have operator norm \(O(n^{-2})\) for
\(\ell\) near \(\ell_0>0\), so a Neumann series on the four incoming
amplitudes restores them for all large \(n\).

For one mode put
\(\|v_n\|_J=\sup_{\zeta\in J}e^{n\sigma(\zeta)}|v_n(\zeta)|\).
Before restoring the interior potential, we combine the integral and
interface estimates to obtain
\[
 \begin{aligned}
 \max_J\|e_n\|_J
 &\le \frac{C}{n^2}\bigl(\|f_n\|_{J_-}+\|f_n\|_{J_+}\bigr)
       +\frac Cn\|f_n\|_{J_0}\\
 &\quad+\frac Cn\bigl(|(j_1)_n|+e^{n\ell}(|(j_2)_n|+|g_n|)\bigr).
 \end{aligned}
\]
The same bound holds for \(w_n^\pm\). In particular, inserting
\(-r^2e^{2\zeta}e_n\) as a source on \(J_-\) defines an operator
of norm \(O(n^{-2})\) on the field values. A second Neumann series
restores this potential for \(n\ge n_0\), with \(n_0\) large enough.

For \(0\le n<n_0\), the homogeneous solutions satisfying the end
conditions on \([-b,0]\) and \([0,L_T]\) are multiples of
\(b_n(re^\zeta)\) and \(e^{-(n+p)\zeta}\), respectively.
The latter is constant when \(n=p=0\).
The determinant of the transmission conditions at \(\zeta=0\) is proportional to
\(b_n(r)\mu_n(r)\ne0\) by \eqref{eq:regular}.
Variation of constants gives a bounded inverse for each such mode,
uniform for \(\ell\) near \(\ell_0\) by continuity in the endpoints.

For large \(n\), the bounds on \(w_n^\pm\) control the first
derivative through \(e_n'=nw_n^+-(n+p)w_n^-\). The radial
equation gives the second derivative on each interval as
\(E''=f-pE'-\mathcal L E-\mathbf1_{J_-}r^2e^{2\zeta}E\),
where \(f\) is the prescribed volume datum and we take one-sided
values at the endpoints. Summing over the modes and using
\eqref{eq:leg-norm} for \(d=3\) gives
\begin{equation}\label{eq:direct-apriori}
\begin{aligned}
 \sum_{J\in\{J_-,J_0,J_+\}}\sum_{k=0}^2\|\partial_\zeta^k E\|_{\mathcal X_{m_0-k}(J)}
 &\le C\Bigl(\|f_-\|_{m_0-2}+\|f_{\mathrm{sh}}\|_{m_0-1}+\|f_+\|_{m_0-2}\\
 &\qquad+|j_1|_{m_0-1}+|j_2|_{m_0-1,\ell}+|g|_{m_0-1,\ell}\Bigr)
\end{aligned}
\end{equation}
uniformly for \(\ell\) near \(\ell_0\). Thus
\[
 \sup_{|\ell-\ell_0|\le a_0}\|S_\ell\|_{\mathcal L(\mathscr Y,\mathscr X)}\le C
\]
for some \(a_0>0\).

To differentiate \(S_\ell\), hold the data in \(\mathscr Y\)
fixed. For a collar of length \(a(\ell)\ge a_*>0\) with bounded
first two derivatives and \(j=0,1,2\), we have
\[
 \int_0^1 |\partial_\ell^j e^{-na(\ell)\alpha}|\dd \alpha
 \le C\int_0^1(1+n^2\alpha^2)e^{-na_*\alpha}\dd \alpha
 \le \frac C{1+n}.
\]
The same bound holds with \(n+p\) in place of \(n\), and for the
backward shell kernel with \(a(\ell)=2\ell\).
The forward kernel \(e^{-p\ell(\alpha_1-\alpha_2)}\) for
\(\alpha_1\ge\alpha_2\) has bounded derivatives. The factors at
the endpoints satisfy the corresponding pointwise bounds since
\(x^j e^{-x}\le C_j e^{-x/2}\). Substituting the interface
relations into \eqref{eq:transfers} gives a system for the four
incoming amplitudes whose matrix \(B\) has uniformly bounded first
and second \(\ell\)-derivatives. The same holds for its inverse
by the uniform inverse bound and \((B^{-1})'=-B^{-1}B'B^{-1}\).
We can also increase \(n_0\) so that in the Neumann series for the inner
potential, the \(m\)-th power of the operator on field values and the
first two \(\ell\)-derivatives of that power are bounded by \(C(1+m)^2
2^{-m}\). The finitely many remaining systems
depend smoothly on their endpoints.

For \(d=3\), first remove \(e^{|k|\sigma}\) from the Fourier coefficients,
expand the resulting function in Legendre polynomials and multiply
its \(n\)-th Legendre coefficient by \(e^{n\sigma}\).
After solving the radial equations, reverse these steps.
The bounds in the proof of Lemma~\ref{lem:bases} apply to both changes of basis
and their first two \(\ell\)-derivatives. The uniform second
derivative estimates give a quadratic Taylor remainder in operator
norm, so \(S_\ell\) is \(C^1\) in this norm.
\end{proof}

We now vary the two boundaries and allow \(\eps>0\). In the
transformed equations on the shell and collars we prescribe the
same six types of data. The two flux data are now the physical
jumps multiplied by \(r\) and \(re^\ell\), respectively, and the
outer condition is \((\partial_\zeta-\widetilde N)E=g\).

\Needspace{6\baselineskip}
\begin{lemma}\label{lem:perturbed-inverse}
Assume \eqref{eq:regular} at \(s=r\). For \((h,\widetilde H)\) near
zero in \(\widetilde{\mathcal A}_{m_0}^2\) and small \(\eps\ge0\), the modified transmission problem has a
unique solution for each datum in \(\mathscr Y\). Its solution
operator \(\mathscr B_\eps\colon\mathscr Y\to\mathscr X\) and its
first Fr\'echet derivative in \((h,\widetilde H)\) are uniformly
bounded and jointly continuous in \((h,\widetilde H,\eps)\).
For each fixed shape,
\[
 \|\mathscr B_\eps-\mathscr B_0\|_{\mathcal L(\mathscr Y,\mathscr X)}
 \le C\eps^2(1+|\log\eps|)\qquad(\eps>0),
\]
uniformly over these shapes. The same estimate holds for the
first shape derivative of the difference.
\end{lemma}
\begin{proof}
At fixed \(\ell\), subtract the perturbed equations from the
reference equations and denote the difference on triples by
\(\mathcal P\colon\mathscr X\to\mathscr Y\). Both problems impose
continuity of values. We treat the three components on each interval
as independent when evaluating \(\mathcal P\), so no radial
differentiation of arbitrary elements of \(\mathscr X\) is needed.
In the circular chart \(\partial_\zeta=\varrho\partial_\varrho\), so
\[
 j_1=r(\partial_\nu E^+-\lambda\partial_\nu E^-)|_{\varrho=r},
 \qquad
 j_2=re^\ell\bigl(\partial_\nu E\big|_{\ell^+}-\partial_\nu E\big|_{\ell^-}\bigr).
\]
On each perturbed boundary \(\partial D_j\) we take both derivatives
along the outward normal of \(D_j\) and include the changes in these
flux equations in \(\mathcal P\). In the shell the second derivatives
of the field cancel upon subtraction, so this component of \(\mathcal P\)
has index \(m_0-1\). At \(L_T\), the boundary row applies \(\widetilde
N-\mathcal N\) to the trace. In the natural angular basis this difference
has eigenvalues \(\widetilde N_n+n+p\). For \(d=3\) we conjugate
this diagonal operator by the weighted changes of basis in the
proof of Lemma~\ref{lem:annulus-inverse}. Thus the row and its
\(\ell\)-derivative are jointly continuous in \((\ell,\eps)\).
Combining the collar and trace estimates with
Lemmas~\ref{lem:chart}, \ref{lem:modified-dtn} and~\ref{lem:annulus-inverse}
gives
\[
 \|\mathcal P\|\le C\bigl(|\xi|_{m_0}+\eps^2(1+|\log\eps|)\bigr),
 \qquad \|S_\ell\mathcal P\|\le\tfrac12
\]
for small perturbations, with the bound extended by continuity
to \(\eps=0\). For data \(f\in\mathscr Y\), write \(\mathbf E\)
for the collection of triples. Moving \(\mathcal P\mathbf E\)
to the right gives
\[
 \mathbf E=S_\ell(f+\mathcal P\mathbf E),\qquad
 \mathbf E=(\operatorname{Id}-S_\ell\mathcal P)^{-1}S_\ell f .
\]
Since \(\mathbf E\) lies in the range of \(S_\ell\), applying
\(\mathcal T_J^{-1}\) to its three components on each interval
gives \((E,\partial_\zeta E,\partial_\zeta^2 E)\).
This proves existence, and every solution satisfies the same
fixed point equation, giving uniqueness. The Neumann series and
the product estimates of Section~\ref{sec:coordinates} give the
asserted bounds and continuity for the solution operator and its
shape derivative.

At fixed shape, write \(\mathcal P_\eps\) for the perturbation.
Since \(\mathscr B_\eps=(\operatorname{Id}-S_\ell\mathcal P_\eps)^{-1}S_\ell\),
we have
\[
 \mathscr B_\eps-\mathscr B_0
 =\mathscr B_\eps(\mathcal P_\eps-\mathcal P_0)\mathscr B_0.
\]
Only the exterior volume terms and the outer boundary operator
change with \(\eps\). The former carry a factor \(\eps^2\), and
the change in the latter is controlled by \eqref{eq:modified-small}. The product and
basis estimates above give
\(\|\mathcal P_\eps-\mathcal P_0\|=O(\eps^2(1+|\log\eps|))\),
also after one shape derivative. Applying the product rule to the
identity above gives both estimates for the inverse difference.
\end{proof}

On \(\partial B_T\) we have \(N-\widetilde N=\delta_\eps\Pi_0\)
with \(\delta_\eps=N_0(\eps T)+p\). Thus restoring the outgoing
condition amounts to finding the constant part of the modified
boundary datum. This scalar equation also gives the normalization
in Section~\ref{sec:ideas}.

\begin{lemma}\label{lem:direct}
Assume \eqref{eq:regular} at \(s=r\). There exist \(\eps_1>0\) and
a neighborhood of \((0,0)\) in \(\widetilde{\mathcal A}_{m_0}^2\)
such that for \((h,\widetilde H)\) in this neighborhood and
\(0<\eps<\eps_1\) there is a complex scalar \(\beta_\eps\) with
\(\re\beta_\eps>0\) for which
\[
 E_0=\re(\beta_\eps U),\qquad
 E_1=\frac{\im(\beta_\eps U)}{\eps\re\beta_\eps}
\]
are real solutions of the rescaled transmission equations for \(D_1\).
The transformation from \((\re U,\im U)\) to \((E_0,E_1)\) is invertible.

On each \(J\in\{J_-,J_0,J_+\}\) their pullbacks satisfy
\[
 \partial_\zeta^k E_j\in\mathcal X_{m_0-k}(J)
 \qquad (k=0,1,2,\quad j=0,1).
\]
For each \(J,k,j\), the function \(\mathcal T_J\partial_\zeta^k E_j\)
and its Fr\'echet derivative in \((h,\widetilde H)\) depend jointly
continuously on \((h,\widetilde H,\eps)\) down to \(\eps=0\),
with values in \(\mathcal Y_{m_0-k}\) and the corresponding space
of bounded operators, respectively.

At \(\eps=0\) the limiting fields satisfy
\[
 (\partial_\zeta-\mathcal N)E_0=1,\qquad
 (\partial_\zeta-\mathcal N)E_1=dT\cos\theta\qquad(\zeta=L_T).
\]
For a perturbed domain the second condition allows a monopole
term in \(E_1^+-\varrho\cos\theta\), constant for \(d=2\) and
proportional to \(\varrho^{-1}\) for \(d=3\). This term vanishes
for the centered ball.
At \((h,\widetilde H,\eps)=(0,0,0)\) the limiting exterior fields
on \(r\le\varrho\le T\) are the restrictions of \eqref{eq:fields}
with \(s=r\), paired with the corresponding regular interior fields
in \(B_r\).
\end{lemma}
\begin{proof}
Write
\[
 \mathfrak f=(\partial_\zeta-N)u_\eps\big|_{\varrho=T},\qquad
 \mathfrak f_0=\Pi_0 \mathfrak f.
\]
To separate the unknown mean from the prescribed higher modes,
apply Lemma~\ref{lem:perturbed-inverse} with zero volume and jump
data. Let \(U_0,U_1\) be the two auxiliary solutions with
\((\partial_\zeta-\widetilde N)U_j=\phi_j\) on \(\partial B_T\), where
\(\phi_0=1\) and \(\phi_1=(\operatorname{Id}-\Pi_0)\mathfrak f/(\ii\eps)\).
On \(\partial B_T\) the expansion
\(u_\eps=1+\ii\eps T\cos\theta+O(\eps^2)\) gives
\[
 \mathfrak f_0=-N_0(\eps T)+O(\eps^2),\qquad
 \phi_1=dT\cos\theta+O(\eps).
\]
The factor \(d\) comes from \(1-N_1(\eps T)=d+O(\eps^2(1+|\log\eps|))\).

These expansions hold in the weighted data space, including after
one shape derivative. Indeed, for small fixed \(a_0>0\) the plane
wave series converges at every fixed index with exponential base
\(\omega e^{\ell_0+2a_0}\). For \(|\ell-\ell_0|\le a_0\) the remaining
factor \(e^{-a_0|n|}\) compensates both for the growth
\(N_n=O(1+n)\) and for the factor \(|n|\) from differentiating
the trace weight.

For the candidate \(U^c=\gamma_\eps U_0+\ii\eps U_1\) the nonconstant
modes of \((\partial_\zeta-N)U^c\) already agree with those of
\(\mathfrak f\). Matching the mean on \(\partial B_T\) requires
\(\gamma_\eps-\delta_\eps\Pi_0 U^c=\mathfrak f_0\).
Solving this scalar equation gives
\begin{equation}\label{eq:normalize}
 U^c=\gamma_\eps U_0+\ii\eps U_1,\qquad
 \gamma_\eps=\frac{\mathfrak f_0+\ii\eps\delta_\eps\Pi_0 U_1}
 {1-\delta_\eps\Pi_0 U_0},\qquad
 \beta_\eps=\frac{1}{\gamma_\eps}.
\end{equation}
Since \(\delta_\eps\to0\) and the auxiliary traces are bounded,
the denominator tends to one. The numerator is asymptotic to
\(-N_0(\eps T)\) in both dimensions, so \(\gamma_\eps\ne0\)
for small \(\eps>0\). Combining the mean and the higher modes gives
\[
 (\partial_\zeta-N)U^c
 =\gamma_\eps+\ii\eps\phi_1-\delta_\eps\Pi_0 U^c
 =\mathfrak f=(\partial_\zeta-N)u_\eps .
\]
Thus \(U^c-u_\eps\) extends to an outgoing solution in
\(\R^d\setminus\overline{B_T}\) with matching value and normal
derivative on \(\partial B_T\). Since \(U^c\) also extends regularly
into \(B_{s_-}\) and satisfies the transmission conditions on
\(\partial D_1\), uniqueness gives \(U^c=U\).

By \eqref{eq:normalize} and \(\Pi_0\phi_1=0\), the mean of
\((\partial_\zeta+p)(\beta_\eps U)\) on \(\partial B_T\) is one.
For \(d=3\), \(\mathfrak f_0\to1\) and \(\delta_\eps=\ii\eps T\to0\),
so \(\beta_\eps\to1\). For \(d=2\), substituting
\(\delta_\eps=N_0(\eps T)\sim-|\log\eps|^{-1}\) and
\(\mathfrak f_0=-N_0(\eps T)+O(\eps^2)\) into \eqref{eq:normalize} gives
\[
 \beta_\eps=-N_0(\eps T)^{-1}+\Pi_0 U_0+o(1),\qquad
 \frac{\beta_\eps}{|\log\eps|}\to1,\qquad \im\beta_\eps=O(1).
\]
These estimates hold in \(C^1\) with respect to \((h,\widetilde H)\),
since \(\mathfrak f_0,\delta_\eps\) are independent of shape and the
auxiliary traces and their shape derivatives are uniformly bounded.

To estimate \(\im U_0\), we subtract the conjugate problem from
the original one. The datum for \(U_0\) is real, and only the outer
operator \(\widetilde N\) has complex coefficients. Thus
\(U_0-\ov{U_0}\) solves the same transmission equations with outer datum
\((\widetilde N-\ov{\widetilde N})\ov{U_0}\), where the bar on
the operator conjugates its eigenvalues. By
Lemmas~\ref{lem:modified-dtn} and~\ref{lem:perturbed-inverse},
\(\|\im U_0\|=O(\eps^2(1+|\log\eps|))\) in the fixed solution space.
The same bound holds for the shape derivative, since the inverse
and the changes of basis have bounded first derivatives.
Now \(\beta_\eps U=U_0+\ii\eps\beta_\eps U_1\), so
\begin{equation}\label{eq:real-fields}
\begin{aligned}
 E_0&=\re(\beta_\eps U)=\re U_0-\eps\im(\beta_\eps U_1),\\
 E_1&=\frac{\im(\beta_\eps U)}{\eps\re\beta_\eps}
 =\frac{\im U_0}{\eps\re\beta_\eps}+\re U_1-\frac{\im\beta_\eps}{\re\beta_\eps}\,\im U_1 .
\end{aligned}
\end{equation}
Since \(\re\beta_\eps>0\) for small \(\eps>0\), this real linear
change of variables has inverse
\begin{equation}\label{eq:undo}
 U=\beta_\eps^{-1}\bigl(E_0+\ii\eps(\re\beta_\eps)E_1\bigr).
\end{equation}
In both dimensions, as \(\eps\to0\),
\[
 \eps\beta_\eps\to0,\qquad
 \frac{\im U_0}{\eps\re\beta_\eps}\to0,\qquad
 \frac{\im\beta_\eps}{\re\beta_\eps}\im U_1\to0
\]
in \(C^1\) with respect to \((h,\widetilde H)\).
By Lemma~\ref{lem:perturbed-inverse} and the expansion of \(\phi_1\),
the auxiliary solutions \(U_0,U_1\) converge in the same norm to
the static solutions with outer data \(1,dT\cos\theta\), respectively.
These solutions are real by uniqueness, so \eqref{eq:real-fields}
identifies them with the limits of \(E_0,E_1\). For \(D_1=B_r\),
the fields in Lemma~\ref{lem:static} with \(s=r\) satisfy these
outer conditions by \eqref{eq:fields}, which gives the claimed
identification at the reference ball.
\end{proof}

\subsection{Continuation and matching of the interior fields}\label{sec:glue}
Let \(E\) be either \(E_0\) or \(E_1\) from Lemma~\ref{lem:direct}.
Using the exterior field \(E^+\), known throughout
\(D_2\setminus\overline{D_1}\), we seek a regular solution of
\[
 L_1V=0\quad\text{in }D_2,\qquad
 V=E^+,\quad \partial_\nu V=\lambda^{-1}\partial_\nu E^+
 \quad\text{on }\partial D_2 .
\]
We construct \(V\) in two pieces by adding corrections to \(E^+\) and \(E^-\),
\[
 V^+=E^++W \quad\text{in }D_2\setminus\overline{D_1},\qquad
 V^-=E^-+W_{\mathrm{in}} \quad\text{in }D_1.
\]
Subtracting \(E^+\) in the shell gives the Cauchy problem for
\(W\) in Lemma~\ref{lem:shell}.
At the inner boundary we choose \(W_{\mathrm{in}}\) so that
\(V^+\) and \(V^-\) have the same meridian mean and the same
directional derivative along the unit tangent to the reference
circle at angle \(\theta\). Setting the remaining component
of the gradient jump to zero gives one real equation on
\(\partial D_1\) for each choice of \(E\).

For this component we use the index
\[
 a=\begin{cases}m_0,&\lambda=1,\\m_0-1,&\lambda\ne1.\end{cases}
\]
For \(\lambda\ne1\), the prescribed normal derivative
\(\partial_\nu W=(\lambda^{-1}-1)\partial_\nu E^+\) on \(\partial D_2\)
has index \(m_0-1\). When \(\lambda=1\), both outer data vanish
and the linearized equations map shapes of index \(m_0\) to data
of the same index (Section~\ref{sec:inverse}). In this case we must
recover one derivative in the shell integral and keep it when taking
the inner trace.

For a real function \(W\) even in \(y\), represent its gradient
in the meridian plane by \(g=W_x-\ii W_y\). The Fourier
coefficients of \(g\) are real since \(W_x\) is even and \(W_y\)
is odd in \(\theta\). In particular
\(g^\sharp(\theta)\coloneqq g(-\theta)=\ov{g(\theta)}\).
Identifying \(\mathbf a=(a_x,a_y)\) with \(a_x+\ii a_y\) gives
\(\nabla W\cdot\mathbf a=\re(\mathbf a g)\).
We use real linear integral equations on the closed subspace
where \(g\) has real Fourier coefficients and \(W\) is real and even.

\Needspace{3\baselineskip}
\begin{lemma}\label{lem:shell}
For \((h,\widetilde H)\) small in \(\widetilde{\mathcal A}_{m_0}^2\) and
small \(\eps\ge0\), the Cauchy problem
\[
 L_1 W=-(1-\eps^2)E^+\quad\text{in }D_2\setminus\overline{D_1},\qquad
 W=0,\quad \partial_\nu W=(\lambda^{-1}-1)\partial_\nu E^+\quad\text{on }\partial D_2
\]
has a unique solution with \((g,W)\in\mathcal X_a(J_0)^2\) in shell
coordinates, where \(g=W_x-\ii W_y\).
The pair \((\mathcal T_{J_0}g,\mathcal T_{J_0}W)\) is \(C^1\) in
\((h,\widetilde H)\) with values in \(\mathcal Y_a^2\).
This pair and its shape derivative are jointly continuous in
\((h,\widetilde H,\eps)\) up to \(\eps=0\).
\end{lemma}
\begin{proof}
Since \(W=0\) at \(\zeta=\ell\), its gradient there is normal.
Thus \(g(\ell)=(\lambda^{-1}-1)\partial_\nu E^+\ov\nu\), where
\(\nu=-\ii Z_\theta/|Z_\theta|\) is the outward unit normal.
Write \(2\partial_{\ov Z}=\partial_x+\ii\partial_y\) and
\(2\partial_Z=\partial_x-\ii\partial_y\).
Holomorphy of \(Z=x+\ii y\) in \(\zeta+\ii\theta\) gives
\[
 (\partial_\zeta+\ii\partial_\theta)g=2\ov{Z_\zeta}\partial_{\ov Z}g.
\]
For \(g=W_x-\ii W_y\) we have
\(2\partial_{\ov Z}g=\Delta_{x,y}W\) and
\((g^\sharp-g)/(Z-\ov Z)=W_y/y\). Substituting
\(\Delta_{x,y}W=L_1W-W-p W_y/y\) gives the first-order system
\begin{align}
 g_\zeta+\ii g_\theta&=-\ov{Z_\zeta}\left(W+(1-\eps^2)E^+
 +p\,\frac{g^\sharp-g}{Z-\ov Z}\right),\label{eq:g}\\
 W_\zeta&=\re(Z_\zeta g),\qquad W(\ell)=0.\label{eq:w}
\end{align}
Let \(f\) be the right side of \eqref{eq:g}. For each Fourier mode, solving \(g_n'-n g_n=f_n\) backward from \(\ell\) gives
\[
 g_n(\zeta)=e^{-n(\ell-\zeta)}g_n(\ell)-\int_\zeta^\ell e^{-n(s-\zeta)}f_n(s)\dd s\qquad(n\in\Z).
\]
For \(n<0\) the factor \(e^{|n|(\ell-\zeta)}\) amplifies the
outer datum. To compensate we write
\(\widehat g_n(\zeta)=e^{|n|\zeta}g_n(\zeta)\), and likewise for the
other functions. The kernel acting on \(\widehat f_n\) becomes
\[
 e^{|n|\zeta-n(s-\zeta)-|n|s}
 =e^{-(n+|n|)(s-\zeta)}
 =\begin{cases}1,&n<0,\\e^{-2n(s-\zeta)},&n\ge0.\end{cases}
\]
Thus the weight cancels the growth exactly. Writing \([v]_n\) for the
\(n\)-th Fourier coefficient of \(v\), we have
\[
 [W]_n(\zeta)=-\int_\zeta^\ell[\re(Z_\zeta g)]_n(s)\dd s .
\]
The corresponding weighted kernel is \(e^{-|n|(s-\zeta)}\le1\).

Put \(F=(g,W)\) and write \(\mathcal K_{\xi,\ell}F\) for the terms
linear in \(F\) in the two integrals. The remaining terms depend
only on the outer datum and \(E^+\). To estimate the iterates,
first take \(\xi=0\) with \(\ell\) near \(\ell_0\) and put
\(\mathcal K=\mathcal K_{0,\ell}\). Then \(Z=re^\zeta t\), so
\[
 \frac{g^\sharp-g}{Z-\ov Z}
 =\frac{1}{r e^\zeta}\frac{g^\sharp-g}{2\ii\sin\theta}.
\]
To estimate the integrands we convolve the absolute values of
the weighted coefficients in each product, taking radial suprema
coefficient by coefficient only for the known multipliers.
Reflection interchanges \(n\) and \(-n\), and the finite sums in
\eqref{eq:sin-div} bound division by \(\sin\theta\) on odd inputs
at index \(a\). Since both weighted kernels have modulus at most
one, we obtain a bounded positive operator \(B\) on
\(\ell^1_{a,\omega}\times\ell^1_{a,\omega}\), independent of the
radial variable, such that
\[
 |(\widehat{\mathcal K F})_n(\zeta)|\le\int_\zeta^\ell (B|\widehat F(s)|)_n\dd s
 \qquad(0\le \zeta\le\ell).
\]
Iterating before taking the radial supremum gives an integral
over \(\zeta\le s_1\le\cdots\le s_j\le\ell\), a region of volume
\((\ell-\zeta)^j/j!\). Let \(\mathbf M=(\mathbf M_n)_{n\in\Z}\), where
\(\mathbf M_n=\sup_{s\in[0,\ell]}|\widehat F_n(s)|\) componentwise.
Then
\[
 |(\widehat{\mathcal K^j F})_n(\zeta)|\le\frac{(\ell-\zeta)^j}{j!}\,(B^j\mathbf M)_n,\qquad
 \|\mathcal K^j\|\le\frac{\ell^j}{j!}\,\|B\|^j\quad(j\ge1).
\]
For the last bound we take the supremum in each mode and then
sum. Since \(\|B\|\) is bounded uniformly for \(\ell\) near
\(\ell_0\), the series \(\sum_{j\ge0}\mathcal K^j\) converges
in operator norm to \((\operatorname{Id}-\mathcal K)^{-1}\) uniformly in \(\ell\).

We now compare \(\mathcal K_{\xi,\ell}\) and \(\mathcal K_{0,\ell}\)
on the fixed space \(\mathcal Y_a^2\). When \(\lambda\ne1\),
\(a=m_0-1\), so \(Z_\zeta\in\mathcal X_a(J_0)\).
The product estimates of Section~\ref{sec:coordinates} give
\(C^1\) dependence of the coefficients and a change of
\(O(|\xi|_{m_0})\) in the integral operator.

For \(\lambda=1\) the outer gradient datum vanishes. We need
\[
 \|\mathcal K_{\xi,\ell}-\mathcal K_{0,\ell}\|_{\mathcal L(\mathcal Y_{m_0}^2)}
 \le C|\xi|_{m_0}
\]
and \(C^1\) dependence in this operator norm. Before integration
the factor \(j\) in the expansion below gives only an
\(\mathcal X_{m_0-1}(J_0)\) bound.
\[
 Z_\zeta-r e^\zeta t=\sum_{j\in\Z}j\xi_j e^{j\zeta-2\ell j_+}t^j .
\]

Radial integration compensates for the factor \(|j|\).
In \eqref{eq:w}, multiply the \(j\)-th mode of
\(Z_\zeta-re^\zeta t\) by mode \(n-j\) of \(g\).
The ratio of the exponential weights is
\[
 \frac{\omega^{|n|}}{\omega^{|j|}\omega^{|n-j|}}
 =\omega^{-L},\qquad L=|j|+|n-j|-|n|\ge0 .
\]
Since \(|j|\le|n|+L/2\), we have
\(|j|\omega^{-L}\le |n|+C_\omega\). The weighted kernel obtained by integrating
\eqref{eq:w} then gives
\[
 \int_\zeta^\ell (|n|+C_\omega)e^{-|n|(s-\zeta)}\dd s\le 1+C_\omega\ell,
\]
uniformly in \(n\) and \(\zeta\). Taking real parts preserves the
bound since the weights are even in \(n\).

In \eqref{eq:g}, conjugation takes frequency \(j\) of \(Z_\zeta\)
to \(-j\), so the input mode is \(n+j\). Combining the output weight,
the backward kernel, the Laurent coefficient and the inverse input
weight gives the exponent
\[
 |n|\zeta-n(s-\zeta)+js-2\ell j_+-|n+j|s
 =-(n+|n|)(s-\zeta)+\bigl(|n|+j-|n+j|\bigr)s-2\ell j_+.
\]
If \(j>0\), then \(|n|-|n+j|\le j\), so the sum of the last two terms is
at most \(-2j(\ell-s)\). If \(j<0\), each of these terms is nonpositive.
After applying the polynomial weight inequality for products,
the remaining factor in the integrand is bounded by
\[
 |j|\,e^{-2j_+(\ell-s)}\,\omega^{-(|j|+|n+j|-|n|)}\,e^{-(n+|n|)(s-\zeta)}.
\]
For \(j>0\), integration gives
\(\int_\zeta^\ell j e^{-2j(\ell-s)}\dd s\le1/2\).
For \(j=-m<0\) and \(n<0\) we use
\(m\omega^{-(m+|n-m|-|n|)}=m\omega^{-2m}\le C_\omega\).
For \(j=-m<0\) and \(n\ge0\) we combine the bounds
\[
 m\omega^{-2(m-n)_+}\le n+C_\omega,\qquad
 \int_\zeta^\ell(n+C_\omega)e^{-2n(s-\zeta)}\dd s\le\tfrac12+C_\omega\ell.
\]
Set \(\mathfrak z=Z_\zeta-re^\zeta t\) and denote integration
from \(\zeta\) to \(\ell\) with kernels \(e^{-n(s-\zeta)}\)
and \(1\) in mode \(n\) by \(\mathcal I_g\) and \(\mathcal I_W\),
respectively. For \(u,g\in\mathcal X_{m_0}(J_0)\), taking
the supremum in each weighted mode before summing gives
\[
 \|\mathcal I_g(\ov{\mathfrak z}u)\|_{m_0}+
 \|\mathcal I_W(\re(\mathfrak z\,g))\|_{m_0}
 \le C|\xi|_{m_0}\bigl(\|u\|_{m_0}+\|g\|_{m_0}\bigr).
\]
By \eqref{eq:sin-div} the quotient in \eqref{eq:g} is bounded
at index \(m_0\), and \(\sin\theta/y\) changes by
\(O(|\xi|_{m_0})\) in the same algebra. Applying the integral
estimate to \(u=W+p(g^\sharp-g)/(Z-\ov Z)\) and treating the
smooth reference factor separately gives the required bound on
\(\mathcal K_{\xi,\ell}-\mathcal K_{0,\ell}\).

To differentiate these integral operators in \(\ell\), we hold the
weighted input sequences in \(\mathcal Y_{m_0}\) fixed and set
\(\zeta=\ell\alpha,\ s=\ell\beta\). The integral now runs from \(\alpha\) to \(1\), with
\(\dd s=\ell\dd\beta\). For terms involving \(\mathfrak z\) or \(\ov{\mathfrak z}\), combining the weights, the kernel and the Laurent
coefficient gives a radial factor \(e^{-\ell u_*}\) with
\(u_*\ge0\) independent of \(\ell\). For \(k=1,2\),
\(u_*^k e^{-\ell u_*}\le C_k e^{-\ell u_*/2}\) uniformly near
\(\ell_0>0\). Halving the exponents changes only the constants
in the preceding integral bounds. Section~\ref{sec:coordinates}
gives the corresponding bounds for multiplication and division by
\(\sin\theta\). Thus the estimates for the integrated products hold
through two \(\ell\)-derivatives, giving \(C^1\) dependence in
operator norm.

Substitute \(u=(1-\eps^2)E^+\) in the integral with
\(\ov{\mathfrak z}\). The product rule uses only the first shape
derivative of \(E^+\) from Lemma~\ref{lem:direct}.
The same reasoning applies to the smooth part of \(\ov{Z_\zeta}\).
For \(\lambda\ne1\) the outer gradient datum has index \(m_0-1\),
and for \(\lambda=1\) it vanishes. Its weighted propagation factor
\(e^{-(n+|n|)\ell(1-\alpha)}\) and its first two \(\ell\)-derivatives
are uniformly bounded by the same exponential estimate.

Since \((\operatorname{Id}-\mathcal K_{0,\ell})^{-1}\) is uniformly bounded, a
Neumann series for small \(\xi\) gives a unique pair \((g,W)\)
in \(\mathcal X_a(J_0)^2\). In the fixed spaces the shape
derivative of the inverse of \(A=\operatorname{Id}-\mathcal K_{\xi,\ell}\) is
\(-A^{-1}(DA)A^{-1}\). The bounds above and Lemma~\ref{lem:direct}
therefore give joint continuity of the pair and its shape derivative
down to \(\eps=0\).

The integral system treats \(g\) and \(W\) as separate unknowns. We must
therefore verify that \(g=W_x-\ii W_y\). The vectors \(Z_\zeta\)
and \(Z_\theta\) form a basis, and \eqref{eq:w} already gives
\(W_\zeta=\re(Z_\zeta g)\). It therefore suffices to prove
\(W_\theta=\re(Z_\theta g)\).

By \eqref{eq:sin-div} and the invertibility of \(y/\sin\theta\),
the right side \(f\) of \eqref{eq:g} belongs
to \(\mathcal X_{a-1}(J_0)\). Thus \(g_n'=ng_n+f_n\) gives
\(g_\zeta\in\mathcal X_{a-1}(J_0)\), and \eqref{eq:w} gives the
same bound for \(W_\zeta\). Since \(a\ge3\), the differentiated
series converge uniformly up to both ends, even after one angular
derivative.

The data have the stated reflection symmetries, and
\eqref{eq:g}--\eqref{eq:w} preserve them. Write \(g=u-\ii v\)
with real \(u,v\). Then \(g^\sharp=\ov g\) and
\((g^\sharp-g)/(Z-\ov Z)=v/y\) is real.
Dividing \eqref{eq:g} by \(\ov{Z_\zeta}\) and taking imaginary
parts gives \(\partial_y u-\partial_x v=0\).
In shell coordinates this says
\[
 \partial_\zeta\re(Z_\theta g)=\partial_\theta\re(Z_\zeta g)
 =\partial_\zeta W_\theta ,
\]
where we used \eqref{eq:w}. At \(\ell\) both \(W_\theta\) and
\(\re(Z_\theta g)\) vanish by the boundary data. Integrating from
\(\ell\) gives \(W_\theta=\re(Z_\theta g)\) throughout the shell,
so \(g=W_x-\ii W_y\). The real part of \eqref{eq:g} after division
by \(\ov{Z_\zeta}\) now gives \(L_1W=-(1-\eps^2)E^+\).
For \(d=3\), \(E^++W\) and its gradient are bounded up to the axis,
so \(L_1(E^++W)=0\) extends across it by Section~\ref{sec:scaling}.
The equation for \(W\) follows by subtraction, and uniqueness
follows from the integral system.
\end{proof}

To choose the correction in \(D_1\), write
\(g_{\mathrm{in}}=\partial_xW_{\mathrm{in}}-\ii\partial_yW_{\mathrm{in}}\).
Since \(E^+=E^-\) on \(\partial D_1\), the tangential derivatives
agree there. The gradient jump of \(E\) is therefore normal, with
component \((1-\lambda^{-1})\partial_\nu E^+\).
In complex notation the gradient jump of \(V\) is
\(g^*-g_{\mathrm{in}}\), where
\begin{equation}\label{eq:target}
 g^*=g(0,\cdot)+(1-\lambda^{-1})\partial_\nu E^+\,\ov\nu.
\end{equation}
Thus \(g^*\in\mathcal A_a\). Indeed, for \(\lambda\ne1\) both
terms belong to \(\mathcal A_{m_0-1}\), while for \(\lambda=1\)
the second term vanishes and \(g^*=g(0,\cdot)\in\mathcal A_{m_0}\).

The unit normal \(\nu\) to the moving boundary involves first
derivatives of the parametrization and is bounded only at index
\(m_0-1\). To avoid losing a derivative when \(\lambda=1\), we match
the gradient component along \(\ii t\), the unit tangent to the
\emph{reference} circle at angle \(\theta\). On that circle this
component determines all nonconstant modes of the trace.
On the perturbed curve \(\ii t\) need not be tangent, but its
direction is independent of the shape. We impose
\[
 L_1 W_{\mathrm{in}}=0\quad\text{in }D_1,\qquad
 \re(\ii t g_{\mathrm{in}})=\re(\ii t g^*),\quad
 \langle W_{\mathrm{in}}\rangle=\langle W\rangle\quad\text{at }\zeta=0,
\]
where \(\langle\cdot\rangle\) denotes the meridian average.
The remaining gradient jump is parallel to \(t\) and determines
the angular derivative of the value jump by \eqref{eq:value} below.
The mean condition then fixes its additive constant. We reserve
\(\Pi_0\) for the spherical average.

For \(f=\sum_m f_m t^m\) with real Fourier coefficients,
\[
 \re(\ii t f)=-\sum_{n\ge1}(f_{n-1}-f_{-n-1})\sin(n\theta).
\]
Thus for each \(n\ge1\) the prescribed component couples only
modes \(n-1\) and \(-n-1\), with coefficients independent of the
shape. In particular, \(t(g^*-g_{\mathrm{in}})\) is real and even.

\begin{lemma}\label{lem:inside}
Assume \eqref{eq:regular} at \(s=r\). For \((h,\widetilde H)\)
small in \(\widetilde{\mathcal A}_{m_0}^2\) and small \(\eps\ge0\),
there is a unique real regular solution of \(L_1W_{\mathrm{in}}=0\)
in \(D_1\) with the prescribed symmetries,
\(g_{\mathrm{in}}\in\mathcal X_a(J_-)\) and the following boundary
conditions at \(\zeta=0\),
\[
 \langle W_{\mathrm{in}}\rangle=\langle W\rangle,\qquad
 (g_{\mathrm{in}})_{n-1}-(g_{\mathrm{in}})_{-n-1}=(g^*)_{n-1}-(g^*)_{-n-1}\quad(n\ge1).
\]
The pair \((\mathcal T_{J_-}g_{\mathrm{in}},\mathcal T_{J_-}W_{\mathrm{in}})\)
is \(C^1\) in \((h,\widetilde H)\) with values in \(\mathcal Y_a^2\).
This pair and its shape derivative are jointly continuous in
\((h,\widetilde H,\eps)\) up to \(\eps=0\).
\end{lemma}
\begin{proof}
On the collar \(J_-=[-b,0]\) the weight exponent is zero.
Take \(g_{\mathrm{in}}\in\mathcal X_a(J_-)\) with real Fourier
coefficients and the meridian mean \(z_0\in C(J_-;\R)\) as independent unknowns.
Since \(Z_\theta(\zeta,-\theta)=-\ov{Z_\theta(\zeta,\theta)}\)
and \(g_{\mathrm{in}}(\zeta,-\theta)=\ov{g_{\mathrm{in}}(\zeta,\theta)}\),
\(\re(Z_\theta g_{\mathrm{in}})\) is odd and has zero mean.
We reconstruct \(W_{\mathrm{in}}\) and determine \(z_0\) by
\begin{gather*}
 W_{\mathrm{in}}(\zeta,\theta)=z_0(\zeta)+\partial_\theta^{-1}\re\bigl(Z_\theta(\zeta,\theta)g_{\mathrm{in}}(\zeta,\theta)\bigr),\\
 z_0'(\zeta)=\bigl\langle\re\bigl(Z_\zeta(\zeta,\cdot)g_{\mathrm{in}}(\zeta,\cdot)\bigr)\bigr\rangle,\qquad
 z_0(0)=\langle W(0,\cdot)\rangle,
\end{gather*}
where \(\partial_\theta^{-1}\) is the angular antiderivative of
zero mean. Since \(Z_\theta\) has index \(m_0-1\ge a-1\), the
antiderivative belongs to \(\mathcal X_a(J_-)\).

The map \eqref{eq:collars} need not be conformal. To obtain an
equation for the gradient, eliminate \(\partial_Z g_{\mathrm{in}}\)
from the two chain rules. With \(b^*=Z_\zeta/Z_\theta\), equal
to \(-\ii\) at the reference shape, we obtain
\[
 \partial_\zeta g_{\mathrm{in}}-b^*\partial_\theta g_{\mathrm{in}}
 =(\ov{Z_\zeta}-b^*\ov{Z_\theta})\partial_{\ov Z}g_{\mathrm{in}} .
\]
For a solution with gradient \(g_{\mathrm{in}}\) we must have
\(2\partial_{\ov Z}g_{\mathrm{in}}=\Delta_{x,y}W_{\mathrm{in}}
=-W_{\mathrm{in}}-{p(g_{\mathrm{in}}^\sharp-g_{\mathrm{in}})/(Z-\ov Z)}\).
We are thus led to the equation
\begin{equation}\label{eq:inside-ode}
 \partial_\zeta g_{\mathrm{in}}=b^* \partial_\theta g_{\mathrm{in}}-\frac12\bigl(\ov{Z_\zeta}-b^*\ov{Z_\theta}\bigr)
 \left(W_{\mathrm{in}}+p\,\frac{g_{\mathrm{in}}^\sharp-g_{\mathrm{in}}}{Z-\ov Z}\right)\qquad\text{on }[-b,0].
\end{equation}
Conversely, suppose \(g_{\mathrm{in}},z_0\) satisfy these equations.
The expression in parentheses on the right of \eqref{eq:inside-ode}
containing \(W_{\mathrm{in}}\) is real, while
\(Z_\theta(\ov{Z_\zeta}-b^*\ov{Z_\theta})=2\ii\im(Z_\theta\ov{Z_\zeta})\)
is purely imaginary. Multiplying by \(Z_\theta\) and taking real
parts gives
\[
 \partial_\zeta\re(Z_\theta g_{\mathrm{in}})-\partial_\theta\re(Z_\zeta g_{\mathrm{in}})
 =\re\bigl(Z_\theta(\partial_\zeta g_{\mathrm{in}}-b^*\partial_\theta g_{\mathrm{in}})\bigr)=0.
\]
By construction
\(\partial_\theta W_{\mathrm{in}}=\re(Z_\theta g_{\mathrm{in}})\),
so \(\partial_\zeta W_{\mathrm{in}}-\re(Z_\zeta g_{\mathrm{in}})\)
is independent of \(\theta\). The equation for \(z_0'\) gives this
difference mean zero, proving that \(g_{\mathrm{in}}\) is the
complex gradient of \(W_{\mathrm{in}}\). Substituting into
\eqref{eq:inside-ode} gives \(L_1W_{\mathrm{in}}=0\) in the collar.
For \(d=3\), the equation extends across the axis by Section~\ref{sec:scaling},
since \(W_{\mathrm{in}}\) and \(g_{\mathrm{in}}\) are bounded there.

At \(\zeta=-b\) we have \(Z=s_-t\). By the regular extension
in Section~\ref{sec:direct} preceding \eqref{eq:pull}, we must impose
\(s_-\partial_\varrho W_{\mathrm{in}}=\mathscr D W_{\mathrm{in}}\),
where \(\mathscr D\) acts diagonally with eigenvalues \(d_n(s_-)\)
in the natural angular basis. On this circle,
\[
 t g_{\mathrm{in}}=\partial_\varrho W_{\mathrm{in}}
                 -\ii s_-^{-1}\partial_\theta W_{\mathrm{in}} .
\]
The Fourier coefficient at \(-n\) on the left is
\((g_{\mathrm{in}})_{-n-1}\). By evenness of the trace and radial
derivative, taking this coefficient on the right gives
\begin{equation}\label{eq:core}
 (g_{\mathrm{in}})_{-n-1}=\frac{\bigl[(\mathscr D-|\partial_\theta|)W_{\mathrm{in}}\bigr]_n}{s_-}
 \qquad(n\ge0,\ \zeta=-b),
\end{equation}
where \(|\partial_\theta|\) has Fourier multiplier \(|n|\).
The nonpositive modes of \(t g_{\mathrm{in}}\) in \eqref{eq:core}
suffice to recover the full radial boundary condition. At \(-b\)
we have \(\partial_\theta W_{\mathrm{in}}=\re(\ii s_-t g_{\mathrm{in}})\),
so \((g_{\mathrm{in}})_{n-1}-(g_{\mathrm{in}})_{-n-1}
=(2n/s_-)[W_{\mathrm{in}}]_n\). Together with \eqref{eq:core}
this gives, for \(n\ge0\),
\[
 [\partial_\varrho W_{\mathrm{in}}]_n
 =\tfrac12\bigl((g_{\mathrm{in}})_{n-1}+(g_{\mathrm{in}})_{-n-1}\bigr)
 =(g_{\mathrm{in}})_{-n-1}+\frac{n}{s_-}[W_{\mathrm{in}}]_n
 =s_-^{-1}[\mathscr D W_{\mathrm{in}}]_n .
\]
Thus \(W_{\mathrm{in}}\) extends regularly into \(B_{s_-}\).

The difference \(\mathscr D-|\partial_\theta|\) is bounded on
the even subspace of \(\mathcal A_a\). For \(d=2\), its symbol
is \(d_{|n|}(s_-)-|n|=O((1+|n|)^{-1})\). For \(d=3\), expand a
Legendre mode \(P_j\) in Fourier modes \(t^k\), \(|k|\le j\).
The multiplier of each resulting term is
\(d_j(s_-)-|k|=O(1)+(j-|k|)\). The factor \(j-|k|\) is bounded
after multiplication by \(\omega^{-(j-|k|)/2}\), leaving a
summable geometric factor in the estimate of
the proof of Lemma~\ref{lem:bases}.

At the fixed inner circle the reconstruction formula gives
\[
 \begin{aligned}
 s_-^{-1}(\mathscr D-|\partial_\theta|)W_{\mathrm{in}}(-b,\cdot)
 &=s_-^{-1}d_0(s_-)z_0(-b)\\
 &\quad+s_-^{-1}(\mathscr D-|\partial_\theta|)
 \partial_\theta^{-1}\re\bigl(\ii s_-t g_{\mathrm{in}}(-b,\cdot)\bigr).
 \end{aligned}
\]
The first term is constant. In the second, angular integration maps
the odd subspace of \(\mathcal A_a\) into \(\mathcal A_{a+1}\),
where the same operator bound applies. Thus the data on the right
of \eqref{eq:core} have index \(a+1\).

For the reference map \(Z=re^\zeta t\), we have \(b^*=-\ii\), so
\(b^*\partial_\theta\) has Fourier symbol \(m\). First solve
\[
 (g_{\mathrm{in}})_m'-m(g_{\mathrm{in}})_m=f_m\quad(-b\le\zeta\le0,\ m\in\Z)
\]
with \((g_{\mathrm{in}})_{-n-1}(-b)=\alpha_n\) for \(n\ge0\) and
\((g_{\mathrm{in}})_{n-1}(0)-(g_{\mathrm{in}})_{-n-1}(0)=\beta_n\) for \(n\ge1\).
For negative modes \(m=-n-1\), integration from \(-b\) gives
\[
 (g_{\mathrm{in}})_{-n-1}(\zeta)=e^{-(n+1)(\zeta+b)}\alpha_n+\int_{-b}^\zeta e^{-(n+1)(\zeta-s)}f_{-n-1}(s)\dd s.
\]
This determines \((g_{\mathrm{in}})_{n-1}(0)
=(g_{\mathrm{in}})_{-n-1}(0)+\beta_n\) for \(n\ge1\).
We can now integrate the nonnegative modes \(m=n-1\) backward
from zero, obtaining
\[
 (g_{\mathrm{in}})_{n-1}(\zeta)=e^{-(n-1)(-\zeta)}(g_{\mathrm{in}})_{n-1}(0)-\int_\zeta^0 e^{-(n-1)(s-\zeta)}f_{n-1}(s)\dd s.
\]
Write \(\mathcal P_-(f,\alpha,\beta)\) for this solution.
Each integral is bounded by \(C\sup|f_m|/(1+|m|)\), using
\(b\sup|f_0|\) when \(m=0\). Shifting the boundary coefficients by
one changes their weighted norms by at most a constant factor. Thus
\[
 \|\mathcal P_-(f,\alpha,\beta)\|_a
 \le C\bigl(\|f\|_{a-1}+|\alpha|_a+|\beta|_a\bigr),
\]
where we set \(\alpha_n=0\) for \(n<0\) and \(\beta_n=0\) for \(n\le0\).

We now include the remaining terms at the reference shape.
Work on the closed real subspace of
\(\mathcal X_a(J_-)\times C([-b,0])\) where \(g_{\mathrm{in}}\)
has real Fourier coefficients and \(z_0\) is real.
Set \(\beta_n=(g^*)_{n-1}-(g^*)_{-n-1}\) for \(n\ge1\).
The equations take the form
\[
 (\operatorname{Id}-\mathcal K_-)(g_{\mathrm{in}},z_0)=
 \bigl(\mathcal P_-(0,0,\beta),\,\langle W(0,\cdot)\rangle\bigr),
\]
with the second entry viewed as a constant function. To define
\(\mathcal K_-\), let \(f\) be the last term on the right of
\eqref{eq:inside-ode}, including its minus sign, and let
\(\alpha_n\) be the right side of \eqref{eq:core}. Set
\[
 \mathcal K_-(g_{\mathrm{in}},z_0)=
 \left(\mathcal P_-(f,\alpha,0),\
 \zeta\mapsto\int_0^\zeta\langle\re(Z_\zeta g_{\mathrm{in}})\rangle(s)\,\dd s\right).
\]

To prove compactness of \(\mathcal K_-\) we first truncate the
angular modes and then interpolate in \(\zeta\). At the reference
shape the coefficients are smooth with finite Fourier expansions
apart from division by \(\sin\theta\) on odd inputs. Thus \(f\)
has index \(a\) by \eqref{eq:sin-div}, and \(\alpha\) has index
\(a+1\) by the trace estimate above. The bound for \(\mathcal P_-\)
at index \(a+1\) shows that the first component of \(\mathcal K_-\)
gains one angular derivative. On bounded sets, truncation to
\(|m|\le N_*\) therefore gives an error of \(O(N_*^{-1})\) in the
norm of index \(a\). For fixed \(N_*\), the mode equations bound the
radial derivatives of the retained coefficients, and the integral
in the second component gives the same control of the mean.
Piecewise linear interpolation in \(\zeta\) now gives finite-rank
approximations to \(\mathcal K_-\) in operator norm.

By the Fredholm alternative, it suffices to prove that
\(\operatorname{Id}-\mathcal K_-\) is injective.
In the kernel, \(\beta_n=0\) for \(n\ge1\) gives
\(\partial_\theta W_{\mathrm{in}}(0,\theta)
=\re(\ii r t g_{\mathrm{in}}(0,\theta))=0\).
The trace on \(\partial B_r\) is therefore constant and vanishes
since \(z_0(0)=0\). By \eqref{eq:core}, \(W_{\mathrm{in}}\) extends
regularly across the inner circle and solves \(L_1W_{\mathrm{in}}=0\)
throughout \(B_r\). Since \(b_n(r)\ne0\) for every \(n\) by
\eqref{eq:regular}, the radial expansion gives \(W_{\mathrm{in}}=0\)
in \(B_r\), whence \(g_{\mathrm{in}}=0\) and \(z_0=0\).

For nearby shapes we include \((b^*+\ii)\partial_\theta g_{\mathrm{in}}\)
in the right side \(f\) for \(\mathcal P_-\). Since \(a-1\le m_0-1\),
\[
 \|(b^*+\ii)\partial_\theta g_{\mathrm{in}}\|_{a-1}
 \le C\|b^*+\ii\|_{m_0-1}\|g_{\mathrm{in}}\|_a .
\]
By \eqref{eq:sin-div} applied to the odd numerator, the lower-order
coefficients in \eqref{eq:inside-ode} are \(C^1\) functions of the
shape at index \(m_0-1\). In reconstructing \(W_{\mathrm{in}}\),
the angular antiderivative gains one derivative, and the chart at
\(-b\) is fixed. The integral for the mean involves only \(Z_\zeta\)
and \(g_{\mathrm{in}}\). Thus the estimate for \(\mathcal P_-\) gives
a small perturbation of the reference operator on
\(\mathcal X_a(J_-)\times C([-b,0])\), continuously differentiable
in shape. A Neumann series about the reference inverse converges
uniformly.

The operator depends only on the shape, whereas the boundary data
also depend on \(\eps\). Lemma~\ref{lem:direct} controls
\(\partial_\nu E^+\) in \eqref{eq:target}, and Lemma~\ref{lem:shell}
controls \(g,W\), in both cases including the shape derivatives.
Differentiating the inverse as in Lemma~\ref{lem:shell} proves the
asserted joint continuity up to \(\eps=0\).
\end{proof}

For each field \(E_j\), \(j=0,1\), Lemmas~\ref{lem:direct}--\ref{lem:inside}
give \(V_j^+=E_j^++W_j\) in the shell and
\(V_j^-=E_j^-+W_{\mathrm{in},j}\) in \(D_1\).
We now use the gradient jumps across \(\partial D_1\) to define
the matching map. At \(\zeta=0\) we set
\begin{equation}\label{eq:F-def}
 \cR_j=t(g_j^*-g_{\mathrm{in},j})\in\widetilde{\mathcal A}_a\quad(j=0,1),\qquad
 \mathcal F(h,\widetilde H,\eps)=\bigl(\cR_0,(\operatorname{Id}-\Pi_0)\cR_1\bigr),
\end{equation}
where \(\Pi_0\) projects onto constants in the natural angular
basis. By Lemma~\ref{lem:inside}, \(\cR_j\) is real and even.
The complex gradient jump is \(g_j^*-g_{\mathrm{in},j}=\cR_j\ov t\),
which represents the vector \(\cR_j t\) in the meridian plane.
Denote the value jump by \(\mathcal S_j=(V_j^+-V_j^-)|_{\zeta=0}\). Since
\(E_j^+=E_j^-\) and \(\langle W_j-W_{\mathrm{in},j}\rangle=0\)
there, we have
\begin{equation}\label{eq:value}
 \langle \mathcal S_j\rangle=0,\qquad
 \partial_\theta \mathcal S_j=\re\bigl(Z_\theta(0,\cdot)(g_j^*-g_{\mathrm{in},j})\bigr)
 =\cR_j\,\re\bigl(\ov t Z_\theta(0,\cdot)\bigr).
\end{equation}
The meridian mean fixes the additive constant in the value jump.
For the second field, \(\operatorname{Id}-\Pi_0\) in \eqref{eq:F-def} removes the
mean of \(\cR_1\) on the reference unit sphere.

At \((h,\widetilde H,\eps)=(0,0,0)\), the exterior fields for
\(B_r\) and \(B_R\), extended by their static formulas,
agree for \(\varrho\ge R\) by \eqref{eq:pair}.
Subtract \(E_j^+\) in the shell and \(E_j^-\) in \(B_r\)
from the regular interior solution for \(B_R\). The differences
solve the two correction problems. Indeed, their values agree
on \(\partial B_r\), and
\[
 \nabla W_j-\nabla W_{\mathrm{in},j}
 =(\lambda^{-1}-1)\partial_\nu E_j^+\,\nu
 \quad\text{on }\partial B_r.
\]
This cancels the gradient jump of \(E_j\), so
\(\cR_0=\cR_1=0\) and \(\mathcal F(0,0,0)=(0,0)\).

It remains to recover the omitted mean of \(\cR_1\).
In Part~I, zero net flux recovers one scalar condition on the
Dirichlet trace. Here the same identity relates the jumps in value
and normal derivative across \(\partial D_1\). Write
\([v,w]=v\partial_\nu w-w\partial_\nu v\) on each boundary, with
\(\nu\) pointing out of the enclosed domain. For small \(\eps>0\),
\eqref{eq:real-fields} gives
\[
 [E_0^+,E_1^+]
 =\frac{|\beta_\eps|^2}{\eps\re\beta_\eps}
    \im\bigl(\overline{U^+}\partial_\nu U^+\bigr).
\]
We apply Green's second identity directly to the two real fields
so that the argument also covers \(\eps=0\).

\Needspace{3\baselineskip}
\begin{lemma}\label{lem:missing}
For \((h,\widetilde H)\) small in \(\widetilde{\mathcal A}_{m_0}^2\)
and small \(\eps\ge0\), \(\mathcal F(h,\widetilde H,\eps)=(0,0)\)
implies \(\cR_0=\cR_1=0\). Both \(V_0,V_1\) then have matching
values and gradients across \(\partial D_1\).
\end{lemma}
\begin{proof}
Suppose \(\mathcal F(h,\widetilde H,\eps)=(0,0)\).
Then \(\cR_0=0\), so \eqref{eq:F-def} and \eqref{eq:value} give
\(g_0^*-g_{\mathrm{in},0}=0\) and \(\mathcal S_0=0\). The two pieces
of \(V_0\) agree in value and gradient on \(\partial D_1\).
With \(\nu\) pointing out of \(D_1\), integration by parts gives
\[
 \int_{D_2}(\nabla V_0\cdot\nabla\phi-V_0\phi)\dd\mathbf x
 =\int_{\partial D_1}(\partial_\nu V_0^- -\partial_\nu V_0^+)\phi\dd S=0
 \quad(\phi\in C_c^\infty(D_2)).
\]
Thus \(V_0\) solves \((\Delta+1)V_0=0\) weakly and is smooth in \(D_2\).

For the second field, \((\operatorname{Id}-\Pi_0)\cR_1=0\) means that
\(\cR_1(\theta)=\alpha\) for a real constant \(\alpha\).
By reflection symmetry \(\re(\ov t Z_\theta(0,\theta))\) is odd.
Its periodic primitive \(w\) with \(\langle w\rangle=0\) is even,
and \eqref{eq:value} gives \(\mathcal S_1=\alpha w\).
On the reference circle \(Z_\theta(0,\theta)=\ii rt\), so \(w=0\).

The outward normal of the shell on its inner boundary is \(-\nu\).
The fields \(E_j^+\) solve \((\Delta+\eps^2)E_j^+=0\) in the
shell and \(E_j^-\) solve \((\Delta+1)E_j^-=0\) in \(D_1\).
At \(\partial D_1\) the values agree and
\(\partial_\nu E_j^+=\lambda\partial_\nu E_j^-\).
Applying Green's second identity in the two regions gives
\[
 \int_{\partial D_2}[E_0^+,E_1^+]\dd S
 =\int_{\partial D_1}[E_0^+,E_1^+]\dd S
 =\lambda\int_{\partial D_1}[E_0^-,E_1^-]\dd S=0.
\]
On \(\partial D_2\) we have \(V_j^+=E_j^+\) and
\(\partial_\nu V_j^+=\lambda^{-1}\partial_\nu E_j^+\).
Thus \([V_0^+,V_1^+]=\lambda^{-1}[E_0^+,E_1^+]\) there.
Both pieces of each \(V_j\) satisfy \((\Delta+1)V_j^\pm=0\).
Applying Green's identity again and using
continuity of \(V_0,\nabla V_0\) across \(\partial D_1\) gives
\begin{align*}
 0=\int_{\partial D_2}[V_0^+,V_1^+]\dd S
 &=\int_{\partial D_1}\bigl([V_0^+,V_1^+]-[V_0^-,V_1^-]\bigr)\dd S\\
 &=\int_{\partial D_1}\Bigl(V_0(\partial_\nu V_1^+-\partial_\nu V_1^-)
 -(V_1^+-V_1^-)\partial_\nu V_0\Bigr)\dd S.
\end{align*}
The meridian gradient jump \(g_1^*-g_{\mathrm{in},1}=\alpha\ov t\)
represents \(\alpha(\cos\theta,\sin\theta)\) for \(d=2\).
For \(d=3\), with azimuthal angle \(\phi\), it represents
\(\alpha(\cos\theta,\sin\theta\cos\phi,\sin\theta\sin\phi)\).
At either pole \(\cos\theta\) and \(\sin\theta/y\) extend
analytically in \(y^2\) by the proof of Lemma~\ref{lem:chart}.
The transverse components are \(\alpha(\sin\theta/y)\) times the
transverse coordinates, so the vector field is smooth there.
In both dimensions its normal component is \(\alpha\re(t\ov\nu)\).
Using \(V_1^+-V_1^-=\alpha w\), we obtain
\[
 0=\alpha\,\mathcal I(h,\widetilde H,\eps),\qquad
 \mathcal I\coloneqq \int_{\partial D_1}\bigl(V_0^+\re(t\ov\nu)-w\partial_\nu V_0^+\bigr)\dd S.
\]
At \((h,\widetilde H,\eps)=(0,0,0)\), \(\re(t\ov\nu)=1\), \(w=0\), and the
regular interior field of \(B_R\) gives
\(V_0|_{\partial B_r}=F_R b_0(r)/b_0(R)\). Hence
\[
 \mathcal I(0,0,0)=|\partial B_r|F_R\,b_0(r)/b_0(R)\ne0
\]
by \eqref{eq:regular} and \eqref{eq:static-resp}.
Since the shell traces in this integral depend continuously on
\((h,\widetilde H,\eps)\) by Lemmas~\ref{lem:direct} and~\ref{lem:shell},
\(\mathcal I\) remains nonzero near the reference configuration.
Thus \(\alpha=0\), which gives \(\cR_1=0\) and \(\mathcal S_1=0\).
The same integration by parts now applies to \(V_1\).
\end{proof}

\section{Linearization and local construction}\label{sec:der}
To compute \(D_{(h,\widetilde H)}\mathcal F(0,0,0)\), we vary the
two spheres separately. A radial Wronskian gives the gradient jump
at \(r\) from the difference of the exterior variations at \(R\).
Inverting the derivative with \(h_0,h_1\) prescribed leads to the
family in Theorem~\ref{prop:local-construction}.

\subsection{Linearized matching equations}\label{sec:variation}
In the linearized equations for a single ball, the monopole preserves
each angular order, whereas the dipole couples neighboring orders.
For a ball of radius \(s=r\) or \(s=R\), we apply Lemma~\ref{lem:direct}
with an auxiliary interface strictly between \(s\) and \(T\).
Only \(s\) needs to satisfy \eqref{eq:regular}.
For the calculation we can restrict the normal displacements to
finite sums of angular modes, since these sums are dense by truncation
and the derivatives in Lemmas~\ref{lem:direct}--\ref{lem:inside} are bounded.

We differentiate the fields at fixed spatial points but evaluate
their gradients on moving interfaces. Let \(\delta\) parametrize
a smooth path of shapes through the reference spheres at \(\delta=0\).
On each piece let \(\mathbf X_\delta\) be the chart \(Z_\delta\)
in the fixed coordinates \((\alpha,\theta)\) used in Lemma~\ref{lem:chart}(ii).
For any one of the fields
\(w_\delta=E_j^\pm,V_j^\pm\) on this piece at \(\eps=0\), both
\[
 w_\delta\circ \mathbf X_\delta,\qquad (\nabla w_\delta)\circ \mathbf X_\delta
\]
are \(C^1\) in \(\delta\) in the uniform norm up to the endpoints.
Indeed, undoing the weight at fixed \(\alpha\) multiplies the
\(n\)-th Fourier coefficient by \(e^{-|n|\sigma(\zeta_J(\alpha))}\).
Differentiating this factor in \(\ell\) costs at most \(|n|\).
Since \(\sup_n(1+|n|)^k\omega^{-|n|}<\infty\) for every fixed \(k\),
the series and their shape derivatives converge uniformly even
after any fixed number of angular derivatives.

For \(E_j^\pm\) we obtain the physical gradient from the radial
derivative in Lemma~\ref{lem:direct} and the inverse Jacobian of
the chart. For the corrections, Lemmas~\ref{lem:shell}
and~\ref{lem:inside} already give the gradient, and
\eqref{eq:g} and \eqref{eq:inside-ode} give its radial derivative.
Thus the fields have continuous second derivatives up to each
boundary. At the axis \(\partial_y w_\delta/y\) extends continuously
by oddness of the numerator and \eqref{eq:sin-div}, as in
Section~\ref{sec:scaling}.

In \(B_{s_-}\) we use the regular extension preceding
\eqref{eq:pull}, which also applies to \(W_{\mathrm{in}}\) by
\eqref{eq:core}. The bound on \(b_n(\varrho)/b_n(s_-)\) gives
uniform convergence of the series and its shape derivative.
Near \(s_-\), spatial differentiation contributes only polynomial
factors in \(n\). Near the origin, interior elliptic estimates
give differentiability of the field and gradient.

Write \(\mathbf X=\mathbf X_0\), \(w=w_0\) and use a dot for
differentiation at \(\delta=0\). Differentiating \(w_\delta\)
at a fixed physical point gives its Eulerian derivative \(Y\),
which is related to the derivatives in the moving chart by
\[
 \begin{aligned}
 Y\circ \mathbf X&=\left.\partial_\delta(w_\delta\circ\mathbf X_\delta)\right|_{\delta=0}
            -(\nabla w\circ \mathbf X)\cdot\dot{\mathbf X},\\
 \left.\partial_\delta(\nabla w_\delta\circ\mathbf X_\delta)\right|_{\delta=0}
       &=(\nabla Y)\circ \mathbf X+(D^2 w\circ \mathbf X)\dot{\mathbf X}.
 \end{aligned}
\]
The first identity follows by differentiating with the inverse
chart at a fixed physical point. For the second, use
\(D(w_\delta\circ\mathbf X_\delta)=(Dw_\delta\circ\mathbf X_\delta)D\mathbf X_\delta\).
The right side is \(C^1\) in \(\delta\) in the uniform norm, so
we may interchange the parameter and spatial derivatives on the
left. Substituting the first identity gives the second, including
the one-sided traces.

On compact subsets of each open piece the difference quotients at
fixed points converge uniformly. Testing the equation and passing to
the limit shows that \(Y\) solves the same homogeneous equation as \(w\).
Where two charts describe a single field, as for \(E_j^+\) at the
auxiliary interface, the values and physical gradients agree for
every \(\delta\). The chart velocities agree there as well, and
the reference field is smooth across the interface. The two identities
therefore give matching traces of \(Y\) and \(\nabla Y\).
Integration by parts extends the equation across the interface.

To describe the dipole response to a normal velocity \(h\) on
\(\partial B_s\), recall that the coefficient
of order \(n\ge1\) in \(h\cos\theta\) is
\(c_n^-h_{n-1}+c_n^+h_{n+1}\), where
\[
 (c_n^-,c_n^+)=\begin{cases}
  \bigl(\tfrac12,\ \tfrac12\bigr),&d=2,\\[4pt]
  \Bigl(\dfrac{n}{2n-1},\ \dfrac{n+1}{2n+3}\Bigr),&d=3
 \end{cases}\qquad(n\ge1),
\]
by \eqref{eq:legendre-shift} and its cosine analogue.
In particular, our planar normalization gives the contribution
\(h_0/2\) to the first Fourier coefficient.

\Needspace{6\baselineskip}
\begin{lemma}\label{lem:ball-response}
Let \(s\) satisfy \eqref{eq:regular} and let
\(h\in\widetilde{\mathcal A}_{m_0}\) be the outward normal velocity
of \(\partial B_s\). For \(j=0,1\), denote by \(Y_j^+\) the Eulerian
derivative of the exterior static field \(E_j^+\). The coefficient
\(Y_{j,n}^+\) of order \(n\) satisfies
\[
 Y_{j,n}^+(\varrho)=y_{j,n}(s)(\varrho/s)^{-(n+p)}
 \qquad(\varrho\ge s,\ n\ge0).
\]
Here \(y_{j,n}(s)=Y_{j,n}^+(s)\). For the orders retained in
\eqref{eq:F-def}, we have
\[
 \begin{aligned}
 y_{0,n}(s)&=G_{0,n}(s)h_n &&(n\ge0),\\
 y_{1,n}(s)&=c_n^-G_{+,n}(s)h_{n-1}+c_n^+G_{-,n}(s)h_{n+1} &&(n\ge1).
 \end{aligned}
\]
The multipliers \(G_{0,n},G_{+,n},G_{-,n}\) are given explicitly
in \eqref{eq:G} below.
\end{lemma}
\begin{proof}
For either static solution on \(B_s\), write \(E^+,E^-\)
for the exterior and interior fields, with common trace \(E\)
on \(\Gamma=\partial B_s\). Their Eulerian derivatives satisfy
\(L_0Y^+=0\) and \(L_1Y^-=0\). For a normal displacement
\(\varrho=s+\delta\,h(\theta)+O(\delta^2)\), the derivative of the outward
unit normal is \(-\nabla_\Gamma h\), where \(\nabla_\Gamma\) is
the surface gradient. A tangential velocity differentiates the
two jumps along \(\Gamma\) and hence contributes zero.
Writing \(\eta=\lambda-1\), we differentiate the transmission conditions to obtain
\begin{equation}\label{eq:shape-jump}
\begin{aligned}
 Y^+-Y^-&=-h(\partial_\nu E^+-\partial_\nu E^-)=-\eta h\partial_\nu E^-,\\
 \partial_\nu Y^+-\lambda\partial_\nu Y^-
 &=-h(\partial_\nu^2 E^+-\lambda\partial_\nu^2 E^-)
 +\nabla_\Gamma h\cdot(\nabla_\Gamma E^+-\lambda\nabla_\Gamma E^-)\\
 &=-\lambda h E-\eta\operatorname{div}_\Gamma(h\nabla_\Gamma E)
 \qquad\text{on }\partial B_s.
\end{aligned}
\end{equation}
For the last equality, write
\(\Delta=\partial_\varrho^2+((d-1)/\varrho)\partial_\varrho+\Delta_\Gamma\)
at \(\varrho=s\). The flux condition cancels the first derivatives,
so
\[
 \partial_\varrho^2 E^+-\lambda\partial_\varrho^2 E^-=
 \lambda E+\eta\Delta_\Gamma E .
\]
The surface product rule now gives \eqref{eq:shape-jump}.

On the fixed sphere \(\varrho=T\), the boundary conditions in
Lemma~\ref{lem:direct} at \(\eps=0\) read
\[
 (\partial_\zeta-\mathcal N)E_j=\phi_j^{(0)},\qquad
 \phi_0^{(0)}=1,\quad \phi_1^{(0)}=dT\cos\theta,\quad(\mathcal N f)_n=-(n+p)f_n .
\]
The data are independent of shape, so the exterior coefficient
\(Y_n^+\) satisfies \(T(Y_n^+)'(T)+(n+p)Y_n^+(T)=0\).
Writing \(y_n=Y_n^+(s)\) and extending the static mode beyond
\(T\) by the same radial equation, we obtain
\[
 Y_n^+(\varrho)=y_n(\varrho/s)^{-(n+p)}\quad(\varrho\ge s),\qquad
 (Y_n^+)'(s)=-\frac{n+p}{s}y_n,
\]
including a constant exterior mode at \(n=0\) for \(d=2\).
The regular interior mode has value
\(y_n^-=y_n+\eta(h\partial_\nu E^-)_n\) and normal derivative
\(d_n(s)y_n^-/s\). Multiplying the flux equation in
\eqref{eq:shape-jump} by \(-s\) gives
\((n+p)y_n+\lambda d_n(s)y_n^-\) on the left.
Recalling that \(\mu_n(s)=n+p+\lambda d_n(s)\), we eliminate
\(y_n^-\) to obtain
\begin{equation}\label{eq:response}
 \mu_n(s)y_n=\lambda s(h E)_n
 +\eta s\bigl(\operatorname{div}_\Gamma(h\nabla_\Gamma E)\bigr)_n
 -\lambda\eta d_n(s)(h\partial_\nu E^-)_n\qquad(n\ge0).
\end{equation}
For \(E_0\), by \eqref{eq:static-resp}, both the trace \(F_s\) and the normal derivative
\(\partial_\nu E_0^-=Y_{0s}/(\lambda s)\) are constant, so the
surface gradient vanishes and \(y_n\) depends only on \(h_n\).
For \(E_1\) the trace \(X_s\cos\theta\) and the normal derivative
\(\partial_\nu E_1^-=Y_{1s}\cos\theta/(\lambda s)\) both contain
the factor \(\cos\theta\). Thus the terms in \eqref{eq:response}
involving \(hE\) and \(h\partial_\nu E^-\) couple only adjacent
orders. To evaluate the surface divergence, we also need the
corresponding angular derivatives.

Let \(\psi_l=\cos(l\theta)\) for \(d=2\) and
\(\psi_l=P_l(\cos\theta)\) for \(d=3\). For \(l=n\pm1\) the product
rule on the unit sphere gives
\[
 2\operatorname{div}_{\Sp^{d-1}}(\psi_l\nabla_{\Sp^{d-1}}\cos\theta)
 =\mathcal L(\psi_l\cos\theta)-\cos\theta\,\mathcal L \psi_l+\psi_l\mathcal L\cos\theta .
\]
After projection onto order \(n\), the coefficient multiplying
\((\psi_l\cos\theta)_n\) in the divergence is
\[
 \frac{-n(n+p)+l(l+p)-(d-1)}{2}
 =\begin{cases}-(n+p),&l=n-1,\\ n,&l=n+1.\end{cases}
\]
For \(E_0\) the multiplier \(G_{0,n}\) preserves order \(n\).
For \(E_1\) the term with \(G_{+,n}\) raises order \(n-1\) to \(n\),
while the term with \(G_{-,n}\) lowers order \(n+1\) to \(n\).
These multipliers are
\begin{align}
 G_{0,n}(s)&=\frac{\lambda s^2 F_s-\eta Y_{0s}d_n(s)}{s\mu_n(s)},\label{eq:G}\\
 G_{+,n}(s)&=\frac{\lambda s^2 X_s-\eta\bigl(Y_{1s}d_n(s)+(n+p)X_s\bigr)}{s\mu_n(s)},\notag\\
 G_{-,n}(s)&=\frac{\lambda s^2 X_s-\eta\bigl(Y_{1s}d_n(s)-n X_s\bigr)}{s\mu_n(s)}.\notag
\end{align}
Substituting the two traces and the projected divergence into
\eqref{eq:response} gives the stated formulas for \(y_{0,n}(s)\)
and \(y_{1,n}(s)\).
\end{proof}

We now apply Lemma~\ref{lem:ball-response} with normal velocities
\(h\) at \(r\) and \(H\) at \(R\), respectively. Recall that
\(\rho=r/R\) and \(H_n=\rho^n\widetilde H_n\). Write
\(\dot{\cR}_{j,n}\) for the coefficient of order \(n\) in the
variation of \(\cR_j\) at the matched balls, taken at fixed \(\theta\).

\Needspace{6\baselineskip}
\begin{lemma}\label{lem:linearized-jumps}
Let \(0<r<R\) satisfy \eqref{eq:regular} and \eqref{eq:pair}.
For \((h,\widetilde H)\in\widetilde{\mathcal A}_{m_0}^2\), the
coefficients of \(D_{(h,\widetilde H)}\mathcal F(0,0,0)[h,\widetilde H]\)
are given by
\[
 \frac{\dot{\cR}_{j,n}}{K_n}
 =\rho^{-n}y_{j,n}(R)-\rho^p y_{j,n}(r)
 \qquad (j=0,1,\ n\ge j),
\]
where
\begin{equation}\label{eq:factor}
 K_n\coloneqq\frac{\rho^n R^p b_n(R)\mu_n(R)}{\lambda r^{d-1}b_n(r)}.
\end{equation}
For fixed \(r,R\) we have \(|K_n|\asymp1+n\). The proof gives
the explicit system \eqref{eq:rows} in the displacement coefficients.
\end{lemma}
\begin{proof}
At the moving outer boundary we compare \((E_j^+,V_j^+)\) from the
two-domain construction with the exterior and interior fields for
the perturbed outer ball alone. Both problems have the same displacement \(H\) at \(R\) and
the same right-hand side \(\phi_j^{(0)}\) in the boundary
condition at \(T\). A dot on a field
now denotes its derivative at a fixed spatial point.

For the outer ball alone, let \(Y_{j,R}^\pm\) be the derivatives
from Lemma~\ref{lem:ball-response} with \(H\) in place of \(h\). The field \(Y_{j,R}^-\)
is regular throughout \(B_R\), and \(Y_{j,R}^+\) has coefficients
\(y_{j,n}(R)\) at \(R\).

At the reference spheres the exterior fields agree for \(\varrho\ge R\)
by \eqref{eq:pair}, and \(V_j^+,V_j^-\) are the two restrictions of
the regular interior field of \(B_R\). Thus when we subtract the
differentiated transmission conditions at \(R\), all terms from
moving the boundary and varying the normal cancel.

Set \(\widetilde V_j=\dot V_j^\pm-Y_{j,R}^-\) on the two sides of
\(\partial B_r\). Subtracting the same regular field preserves the
jumps at \(r\), and \(L_1\widetilde V_j=0\) in
\(B_R\setminus\partial B_r\). At \(R\) the exterior variation
\(\dot E_j^+\) from the inner sphere has coefficient
\(\rho^{n+p}y_{j,n}(r)\).
The subtracted conditions therefore give
\[
 z_{j,n}\coloneqq \widetilde V_{j,n}(R)=\rho^{n+p}y_{j,n}(r)-y_{j,n}(R),\qquad
 \widetilde V_{j,n}'(R)=-\frac{n+p}{\lambda R}\,z_{j,n}.
\]
To relate these data to the jumps at \(r\), recall that at the
reference spheres \(\cR_j=0\) and \(Z_\theta(0,\cdot)=\ii rt\),
so both factors in the last product of \eqref{eq:value} vanish.
For the boundary functions \(\mathcal S_j,\cR_j\) we differentiate at
fixed \(\theta\). Equation \eqref{eq:value} then gives
\(\partial_\theta\dot{\mathcal S}_j=0\) and \(\langle\dot{\mathcal S}_j\rangle=0\).
Hence the linearized value jump \(\dot{\mathcal S}_j\) vanishes. Since \(V_j^+\)
and \(V_j^-\) have the same gradient and Hessian there, the terms
due to the motion of the inner sphere cancel in both jumps.
The linearized gradient jump is radial by \eqref{eq:F-def}.
Consequently,
\[
 \begin{aligned}
 \widetilde V_{j,n}(r^+)-\widetilde V_{j,n}(r^-)&=0,\\
 \widetilde V_{j,n}'(r^+)-\widetilde V_{j,n}'(r^-)&=\dot{\cR}_{j,n}.
 \end{aligned}
\]
Both \(b_n\) and \(f=\widetilde V_{j,n}\) satisfy the radial
Bessel equation on \((0,r)\) and \((r,R)\). Hence
\(\varrho^{d-1}(b_n f'-b_n' f)\) is constant on each interval and
vanishes on \((0,r)\) by regularity at the origin.
Since \(f\) is continuous at \(r\), the terms \(b_n'(r)f(r)\)
cancel in the jump. Evaluating the same Wronskian at \(R\) gives
\begin{equation}\label{eq:wronskian}\begin{aligned}
 r^{d-1} b_n(r)\dot{\cR}_{j,n}
 &=R^{d-1}\Bigl(b_n(R)\widetilde V_{j,n}'(R)-b_n'(R)\widetilde V_{j,n}(R)\Bigr)\\
 &=-\frac{R^p b_n(R)}{\lambda}\bigl(n+p+\lambda d_n(R)\bigr)z_{j,n}
 =-\frac{R^p b_n(R)\mu_n(R)}{\lambda}\,z_{j,n}.
\end{aligned}\end{equation}
The factor \(\rho^n\) in \(H_n=\rho^n\widetilde H_n\)
compensates for the growth \(b_n(R)/b_n(r)\sim\rho^{-n}\)
in \eqref{eq:wronskian}. For fixed \(r,R\), \eqref{eq:series} therefore gives
\(|K_n|\asymp1+n\) in \eqref{eq:factor}. Using this normalization
and substituting for \(z_{j,n}\) in \eqref{eq:wronskian}, we obtain
\[
 \frac{\dot{\cR}_{j,n}}{K_n}
 =-\rho^{-n}z_{j,n}
 =\rho^{-n}y_{j,n}(R)-\rho^p y_{j,n}(r).
\]
For the orders retained in \eqref{eq:F-def}, the single-sphere
formulas with \(H_n=\rho^n\widetilde H_n\) now give
\begin{equation}\label{eq:rows}
\begin{aligned}
 \frac{\dot{\cR}_{0,n}}{K_n}
 &=G_{0,n}(R)\widetilde H_n-\rho^p G_{0,n}(r)h_n\qquad(n\ge0),\\
 \frac{\dot{\cR}_{1,n}}{K_n}
 &=c_n^-\Bigl(\rho^{-1} G_{+,n}(R)\widetilde H_{n-1}-\rho^p G_{+,n}(r)h_{n-1}\Bigr)\\
 &\qquad+c_n^+\Bigl(\rho G_{-,n}(R)\widetilde H_{n+1}-\rho^p G_{-,n}(r)h_{n+1}\Bigr)
 \qquad(n\ge1).
\end{aligned}
\end{equation}
The factors \(\rho^{-1},\rho\) in the second row come from
\(\rho^{-n}H_{n-1}\) and \(\rho^{-n}H_{n+1}\), respectively.
\end{proof}

\subsection{Invertibility and local construction}\label{sec:inverse}\label{sec:local}
In the system \eqref{eq:rows} of Lemma~\ref{lem:linearized-jumps},
once we prescribe \(h_0,h_1\), the equations for
\(\dot{\cR}_{0,0},\dot{\cR}_{0,1}\) determine
\(\widetilde H_0,\widetilde H_1\) under the conditions below.
For \(m\ge2\) we group the equations by their two unknowns of order \(m\).
\[
 \begin{array}{c|cc}
 \text{coefficient of }\dot{\cR}_j&\text{unknowns}&\text{previous coefficients}\\ \hline
 \dot{\cR}_{0,m} &\widetilde H_m,h_m &\text{none}\\
 \dot{\cR}_{1,m-1} &\widetilde H_m,h_m &\widetilde H_{m-2},h_{m-2}
 \end{array}.
\]
For example, the equations for \(\dot{\cR}_{0,2}\) and
\(\dot{\cR}_{1,1}\) determine \(\widetilde H_2,h_2\) using the
known \(\widetilde H_0,h_0\). The even and odd orders thus advance
separately in steps of two. A nonzero determinant at each step
allows us to solve for every coefficient, but to bound the inverse
in the analytic norm we also need a contraction at large orders.
We determine the limiting multiplier for each value of \(\lambda\)
and use the equations at \(m=2\) to see how a change in \(h_0\)
affects both boundaries.

\Needspace{7\baselineskip}
\begin{lemma}\label{lem:rec-general}
Let \(\lambda\ne1\) and let \(0<r<R\) satisfy \eqref{eq:regular}
and \eqref{eq:pair}. Assume that
\begin{align}
 T_m&\coloneqq \rho G_{-,m-1}(R)G_{0,m}(r)-G_{-,m-1}(r)G_{0,m}(R)\ne0
 \qquad(m\ge2),\label{eq:T}\\
 &G_{0,0}(R)G_{0,1}(R)G_{0,2}(R)G_{0,2}(r)\ne0,\label{eq:initial}\\
 &\rho^{-1} G_{+,1}(R)G_{0,0}(r)-G_{+,1}(r)G_{0,0}(R)\ne0.\label{eq:low}
\end{align}
For prescribed \(h_0,h_1\) and arbitrary data
\((\dot{\cR}_{0,n})_{n\ge0},(\dot{\cR}_{1,n})_{n\ge1}\),
\eqref{eq:rows} determines all remaining coefficients uniquely.
In the homogeneous system, for all sufficiently large \(m\),
\begin{equation}\label{eq:contract}
 h_m=\mathfrak a_m h_{m-2},\qquad
 |\mathfrak a_m|\longrightarrow\kappa_*
 \coloneqq\frac{2(1-\rho^d)}{d(1-\rho^2)}\,\frac{R^d}{M}<1.
\end{equation}
If \((h_0,h_1)=(1,0)\) in this system, then
\(h_2\widetilde H_2\ne0\).
\end{lemma}
\begin{proof}
Two useful nonvanishing properties already follow from
\eqref{eq:regular}. Indeed, \(d_0(s)=-s b_1(s)/b_0(s)\), so
\(Y_{0s}=\lambda d_0(s)F_s\ne0\). Using
\(d_1(s)=s b_0(s)/b_1(s)-(d-1)\) in \eqref{eq:G} gives
\(G_{0,1}(s)=-Y_{0s}/s\ne0\).

Condition \eqref{eq:low} explains why changing the two radii alone
does not suffice. For the constant displacement \(h=1\),
differentiating \eqref{eq:fields} at a fixed exterior point gives
\[
 G_{0,0}(s)=
 \begin{cases}-A'(s),&d=2,\\ A'(s)/s,&d=3,\end{cases}
 \qquad G_{+,1}(s)=C'(s)/s^{d-1}.
\]
In the equation for \(E_1\) with \(d=2\), the factor \(1/2\) from the first Fourier
coefficient of \(\cos\theta\) occurs on both sides. Thus
\eqref{eq:low} is equivalent to
\[
 A'(r)C'(R)-A'(R)C'(r)\ne0 .
\]
The two matching equations therefore have an invertible Jacobian
in \(r,R\). Since no nonzero variation of the radii alone preserves
the match to first order, a change in the mean inner radius
requires a higher angular mode.

Write \(f_n=\dot{\cR}_{0,n}/K_n\) and
\(g_n=\dot{\cR}_{1,n}/K_n\). By \eqref{eq:initial} we can solve the
first row of \eqref{eq:rows} at \(n=0,1\) for \(\widetilde H_0,\widetilde H_1\)
with \(h_0,h_1\) prescribed. For \(m\ge2\) we solve
\begin{equation}\label{eq:matrix}
 \underbrace{\begin{pmatrix}
  G_{0,m}(R)&-\rho^p G_{0,m}(r)\\
  c_{m-1}^+\rho G_{-,m-1}(R)&-c_{m-1}^+\rho^p G_{-,m-1}(r)
 \end{pmatrix}}_{\mathsf M_m}
 \binom{\widetilde H_m}{h_m}
 =\binom{f_m}{g_{m-1}-\mathfrak b_{m-1}},
\end{equation}
where
\[
 \mathfrak b_{m-1}=c_{m-1}^-\bigl(\rho^{-1}G_{+,m-1}(R)\widetilde H_{m-2}
 -\rho^pG_{+,m-1}(r)h_{m-2}\bigr).
\]
The determinant is \(c_{m-1}^+\rho^p T_m\ne0\) by \eqref{eq:T}.

As \(n\to\infty\), \(d_n(s)=n+O(n^{-1})\) and
\(\mu_n(s)=(1+\lambda)n+O(1)\), so \eqref{eq:G} gives
\[
 \bigl(G_{0,n}(s),G_{+,n}(s),G_{-,n}(s)\bigr)
 \longrightarrow -\frac{\eta}{s(1+\lambda)}\bigl(Y_{0s},Y_{1s}+X_s,Y_{1s}-X_s\bigr).
\]
We have \(Y_{0s}=1\) for \(d=2\) and \(Y_{0s}=-A(s)/s\)
for \(d=3\). Hence \(A(r)=A(R)\) gives \(Y_{0r}/Y_{0R}=\rho^{-p}\).
For large \(n\) the first row of \eqref{eq:rows} now gives
\[
 \widetilde H_n=\rho^p\frac{G_{0,n}(r)}{G_{0,n}(R)}h_n
 +\frac{f_n}{G_{0,n}(R)}
 =(\rho^{-1}+o(1))h_n+O(|f_n|).
\]
To find the limiting coefficient of the recurrence, set \(f=g=0\)
and substitute \(\widetilde H_{n\pm1}=(\rho^{-1}+o(1))h_{n\pm1}\)
in the second row of \eqref{eq:rows}. By \eqref{eq:static-resp}
and \eqref{eq:pair},
\[
 X_s=s-M/s^{d-1},\qquad Y_{1s}=s+(d-1)M/s^{d-1}.
\]
After division by \(-\eta/[R(1+\lambda)]\), the coefficients of
\(c_n^-h_{n-1}\) and \(c_n^+h_{n+1}\) tend respectively to
\begin{align*}
 \rho^{-2}(Y_{1R}+X_R)-\rho^{p-1}(Y_{1r}+X_r)
 &=2R\rho^{-2}(1-\rho^d),\\
 (Y_{1R}-X_R)-\rho^{p-1}(Y_{1r}-X_r)
 &=-\frac{dM(1-\rho^2)}{\rho^2R^{d-1}}.
\end{align*}
Since \(c_n^-/c_n^+\to1\), the modulus of the multiplier taking
\(h_{n-1}\) to \(h_{n+1}\) tends to the absolute value of the ratio
of these limits, namely \(\kappa_*\) in \eqref{eq:contract}.
By \eqref{eq:pair}, \(R^d/M<1\), while the first factor in \(\kappa_*\)
equals one for \(d=2\) and \(2(1+\rho+\rho^2)/(3(1+\rho))\) for \(d=3\).
The latter is less than one since
\(3(1+\rho)-2(1+\rho+\rho^2)=(1-\rho)(1+2\rho)>0\).

To see how a change in the mean inner radius affects both shapes,
take \((h_0,h_1)=(1,0)\) in the homogeneous system. The first row gives
\(\widetilde H_0=\rho^p G_{0,0}(r)/G_{0,0}(R)\), so at \(m=2\) we have
\[
 \mathfrak b_1=c_1^-\rho^p
 \left[\rho^{-1}G_{+,1}(R)\frac{G_{0,0}(r)}{G_{0,0}(R)}
       -G_{+,1}(r)\right]\ne0
\]
by \eqref{eq:low}. Thus at least one of \(\widetilde H_2,h_2\)
is nonzero. Since \(G_{0,2}(R)G_{0,2}(r)\ne0\), the first row
then forces both coefficients to be nonzero.
\end{proof}

When \(\lambda=1\), the leading terms in the large-order limits
of the three multipliers vanish. In this case the multipliers
in \eqref{eq:G} share a factor
\(\mathcal B_n(s)=s/\mu_n(s)\), well defined for \(n\ge0\) by
\eqref{eq:regular}. We have \(G_{0,n}(s)=F_s\mathcal B_n(s)\) and
\(G_{\pm,n}(s)=X_s\mathcal B_n(s)\), with
\(\mathcal B_n(s)=b_n(s)/b_{n-1}(s)\) for \(n\ge1\) by \eqref{eq:rad}.

Since \(\mathcal B_n(R)\sim R/(2n+p)\), its decay cancels the growth
of \(K_n\). Thus \(|K_n\mathcal B_n(R)|\asymp1\), and the linearized
map preserves the angular regularity index as required for \(a=m_0\).
Dividing both rows of \eqref{eq:rows} by \(\mathcal B_n(R)\)
gives the common divisor \(K_n\mathcal B_n(R)\) for the residuals.
With
\[
 \gamma_n=\mathcal B_n(r)/\mathcal B_n(R),\qquad
 L_*=F_r/F_R,\qquad \beta_*=X_r/(L_* X_R),
\]
the homogeneous equations reduce to
\begin{align}
 \widetilde H_n&=\rho^p L_*\gamma_n h_n\qquad(n\ge0),\label{eq:unit}\\
 0&=c_n^-\Bigl(\frac{\rho^{-1}\gamma_{n-1}}{\gamma_n}-\beta_*\Bigr)h_{n-1}
 +c_n^+\Bigl(\frac{\rho\gamma_{n+1}}{\gamma_n}-\beta_*\Bigr)h_{n+1}\qquad(n\ge1).\notag
\end{align}
To compute the first three ratios, use \(b_0'=-b_1\) and
\(d_1(s)=ds/X_s-(d-1)\). The recurrences and flux conditions give
\[
 \mathcal B_0(s)=sF_s,\qquad
 \mathcal B_1(s)=\frac{X_s}{d}=-\frac{Y_{0s}}{s F_s},\qquad
 \mathcal B_2(s)=\frac{1-d_1(s)}s=-\frac{d M}{s^d X_s}.
\]
Combining these identities with \(Y_{0r}/Y_{0R}=\rho^{-p}\) gives
\begin{equation}\label{eq:ratios}
 \gamma_0=\rho L_*,\quad
 \gamma_1=\frac{X_r}{X_R}=\frac{\rho^{1-d}}{L_*},\quad
 \gamma_2=\frac{\rho^{-d}}{\gamma_1}=\rho^{-1} L_*,\quad
 \beta_*=\frac{\gamma_1}{L_*}=\frac{\rho^{1-d}}{L_*^2}.
\end{equation}

\Needspace{6\baselineskip}
\begin{lemma}\label{lem:rec-unit}
Let \(\lambda=1\) and let \(0<r<R\) satisfy \eqref{eq:regular}
and \eqref{eq:pair}. Assume that \(\beta_*>2/\rho\) and
\begin{equation}\label{eq:unitbound}
 \sup_{n\ge1}\left|\frac{\rho\gamma_{n+1}}{\gamma_n}\right|<\beta_*.
\end{equation}
For prescribed \(h_0,h_1\) and arbitrary data in \eqref{eq:rows},
the remaining coefficients are uniquely determined.
In the homogeneous system \(h_m=\mathfrak a_m h_{m-2}\) for \(m\ge2\),
with
\[
 |\mathfrak a_m|\longrightarrow
 \kappa_*=\frac{\beta_*-\rho^{-1}}{\beta_*-\rho}<1.
\]
For \((h_0,h_1)=(1,0)\) the homogeneous solution satisfies
\[
 h_2=-c_1^-/c_1^+\ne0,\qquad
 \widetilde H_2=\rho^{p-1}L_*^2 h_2\ne0 .
\]
\end{lemma}
\begin{proof}
After division by \(\mathcal B_n(R)\), the first row of
\eqref{eq:rows} determines \(\widetilde H_n\) from \(h_n\)
and the first datum since \(F_R\ne0\). Substitution into the
second row gives the recurrence in \eqref{eq:unit} with only
the right-hand side changed. By \eqref{eq:unitbound},
\(\rho\gamma_{n+1}/\gamma_n-\beta_*\) is negative and bounded
away from zero, so each step determines \(h_{n+1}\) uniquely.

At \(n=1\), both \(\rho^{-1}\gamma_0/\gamma_1\) and
\(\rho\gamma_2/\gamma_1\) equal \(\beta_*^{-1}\) by \eqref{eq:ratios}.
Cancelling the common nonzero factor \(\beta_*^{-1}-\beta_*\)
in the homogeneous equation gives the stated \(h_2\) for \(h_0=1\).
The first row of \eqref{eq:unit} then gives \(\widetilde H_2\).

Finally, \(\gamma_n\to\rho\) by \eqref{eq:series} and
\(c_n^-/c_n^+\to1\). Thus
\[
 |\mathfrak a_{n+1}|=
 \frac{c_n^-}{c_n^+}
 \left|\frac{\rho^{-1}\gamma_{n-1}/\gamma_n-\beta_*}
 {\rho\gamma_{n+1}/\gamma_n-\beta_*}\right|
 \longrightarrow\frac{\beta_*-\rho^{-1}}{\beta_*-\rho}<1,
\]
since \(\beta_*>2/\rho>\rho^{-1}>\rho\).
\end{proof}

In both cases \(\kappa_*<1\) depends only on the fixed radii,
\(d\) and \(\lambda\), so a single exponential weight will suffice
for all sufficiently large orders. We now fix \(h_1=0\) and leave
\(h_0=\tau\) free. Let
\(\mathcal Z_{m_0}\subset\widetilde{\mathcal A}_{m_0}^2\)
be the subspace of pairs with \(h_0=h_1=0\) in the natural angular
basis. Writing \((h,\widetilde H)=(\tau,0)+z\), where
\((\tau,0)\) denotes the constant pair \(h\equiv\tau,\widetilde H\equiv0\),
we write \(\mathcal F(z,\tau,\eps)\) for \(\mathcal F(h,\widetilde H,\eps)\)
near the origin in
\(\mathcal Z_{m_0}\times\R\times[0,\eps_1)\).

Table~\ref{tab:conditions} lists the conditions on the radii and
their uses. We call \(0<r<R\) an \emph{admissible pair} if
\eqref{eq:regular} holds at both radii, \eqref{eq:pair} holds, and
\[
 \begin{cases}
  \text{\eqref{eq:T}--\eqref{eq:low} hold},&\lambda\ne1,\\
  \beta_*>2/\rho\ \text{and \eqref{eq:unitbound} holds},&\lambda=1.
 \end{cases}
\]

\Needspace{3\baselineskip}
\begin{lemma}\label{lem:linear-iso}
Let \(r,R\) be an admissible pair. Choose \(\omega>1\) sufficiently
close to one that \(\omega^2\kappa_*<1\).
Then the restricted Fr\'echet derivative
\[
 D_z\mathcal F(0,0,0)\colon\mathcal Z_{m_0}\longrightarrow
 \widetilde{\mathcal A}_a\times(\operatorname{Id}-\Pi_0)\widetilde{\mathcal A}_a
\]
is an isomorphism of Banach spaces. The full homogeneous system
\eqref{eq:rows} with \(\dot{\cR}_{0,n}=0\) for \(n\ge0\) and
\(\dot{\cR}_{1,n}=0\) for \(n\ge1\) has a unique solution
in \(\widetilde{\mathcal A}_{m_0}^2\) with
\((h_0,h_1)=(1,0)\). It satisfies \(h_2\ne0\) and
\(\widetilde H_2\ne0\).
\end{lemma}
\begin{proof}
The square in \(\omega^2\kappa_*<1\) comes from the step of two
in the recurrence. By \eqref{eq:leg-norm}, the weights
\(w_n=(1+n)^{m_0-p/2}\omega^n\) in the natural basis give a norm
equivalent to \(|\cdot|_{m_0}\) on \(\widetilde{\mathcal A}_{m_0}\).
Given \(\dot{\cR}_0\in\widetilde{\mathcal A}_a\) and
\((\operatorname{Id}-\Pi_0)\dot{\cR}_1\in(\operatorname{Id}-\Pi_0)\widetilde{\mathcal
A}_a\), we normalize the data by setting
\[
 f_n=\frac{\dot{\cR}_{0,n}}{K_n},\quad
 g_n=\frac{\dot{\cR}_{1,n}}{K_n}\quad(\lambda\ne1),\qquad
 f_n=\frac{\dot{\cR}_{0,n}}{K_n\mathcal B_n(R)},\quad
 g_n=\frac{\dot{\cR}_{1,n}}{K_n\mathcal B_n(R)}\quad(\lambda=1).
\]
Here \(f_n\) starts at \(n=0\) and \(g_n\) at \(n=1\).
Since \(|K_n|\asymp1+n\) for \(a=m_0-1\) and \(|K_n\mathcal
B_n(R)|\asymp1\) for \(a=m_0\),
\[
 \sum_{n\ge0}w_n|f_n|+\sum_{n\ge1}w_n|g_n|
 \le C\bigl(|\dot{\cR}_0|_a+|(\operatorname{Id}-\Pi_0)\dot{\cR}_1|_a\bigr).
\]
With \(h_0=h_1=0\), Lemmas~\ref{lem:rec-general} and~\ref{lem:rec-unit}
give a unique coefficient sequence. On any fixed finite set of
initial orders, direct solution of the systems gives a bounded inverse.
This avoids dividing by \(G_{0,m}(R)\), which may vanish for
\(m\ge3\) when \(\lambda\ne1\).

For large \(m\), the normalized coefficients are bounded.
As shown in the proofs of Lemmas~\ref{lem:rec-general}
and~\ref{lem:rec-unit}, the coefficient of \(\widetilde H_m\)
in the first row and that of \(h_m\) after elimination in the
second row have nonzero limits. Eliminating \(\widetilde H_m\)
and \(\widetilde H_{m-2}\) therefore adds only bounded multiples
of \(f_m,f_{m-2}\) to \(g_{m-1}\), without changing the homogeneous
multiplier. Thus
\[
 \begin{aligned}
 h_m&=\mathfrak a_m h_{m-2}+\widetilde f_m,\qquad
 |\mathfrak a_m|\longrightarrow\kappa_*<1,\\
 |\widetilde f_m|&\le C(|f_m|+|f_{m-2}|+|g_{m-1}|),\qquad
 |\widetilde H_m|\le C(|h_m|+|f_m|).
 \end{aligned}
\]
Since \(w_m/w_{m-2}\to\omega^2\) and \(\omega^2\kappa_*<1\),
there are \(m_1\ge2\) and \(0<\kappa<1\) such that
\(w_m|\mathfrak a_m|\le\kappa w_{m-2}\) for \(m\ge m_1\).
Sum \(w_m|h_m|\le\kappa w_{m-2}|h_{m-2}|+w_m|\widetilde f_m|\)
from \(m_1\) to \(J\ge m_1\). Shifting the first sum on the
right by two and absorbing the overlapping terms gives
\[
 (1-\kappa)\sum_{m=m_1}^Jw_m|h_m|
 \le\sum_{m=m_1}^Jw_m|\widetilde f_m|
 +w_{m_1-1}|h_{m_1-1}|+w_{m_1-2}|h_{m_1-2}|.
\]
Since \(w_m/w_{m-1}\) and \(w_m/w_{m-2}\) are bounded, the weighted
sums for \(f,g\) control the sum for \(\widetilde f\) uniformly in
\(J\). The two initial terms are bounded by the estimates for the
finite systems. Letting \(J\to\infty\) first bounds the full
weighted sum for \(h\). Substitution into the first row then
bounds \(\widetilde H\). For \(h_0=h_1=0\) we obtain
\[
 |h|_{m_0}+
 |\widetilde H|_{m_0}
 \le C\left(|\dot{\cR}_0|_a
 +|(\operatorname{Id}-\Pi_0)\dot{\cR}_1|_a\right).
\]
Here \(C\) depends on the fixed radii, \(d,\lambda\) and \(\omega\).
This proves bounded invertibility on \(\mathcal Z_{m_0}\).

For the homogeneous system with \((h_0,h_1)=(1,0)\), we retain the two
initial terms at \(m_1-2\) and \(m_1-1\) in the tail estimate. Together
with the first row for \(m\ge m_1\), this gives \((h,\widetilde
H)\in\widetilde{\mathcal A}_{m_0}^2\). The nonvanishing of both
degree-two coefficients follows from Lemma~\ref{lem:rec-general}
or~\ref{lem:rec-unit}, according to \(\lambda\).
\end{proof}

An axial translation by \(\delta\) changes the radial function
of a sphere by \(\delta\cos\theta+O(\delta^2)\), so fixing \(h_1=0\)
removes this translation to first order. Varying \(h_0=\tau\)
then changes the degree-two terms of both boundaries.

\begin{theorem}\label{prop:local-construction}
Let \(r,R\) be an admissible pair. For \((\tau,\eps)\) near
\((0,0)\) with \(\eps\ge0\), the equation \(\mathcal F=0\) admits a branch
with \(h_0=\tau\) and \(h_1=0\). The corresponding domains
\(D_1(\tau,\eps)\Subset D_2(\tau,\eps)\) have radial functions
\((\varrho_1,\varrho_2)=(r,R)\) at \((\tau,\eps)=(0,0)\).
Both \(\varrho_j\) and \(\partial_\tau\varrho_j\) depend continuously
on \((\tau,\eps)\) in \(C^2(\Sp^{d-1})\).

For every \(\delta>0\) there exist a nonempty open interval
\(I\subset(0,\infty)\) and \(\eps_0>0\) such that for all
\((\tau,\eps)\in I\times(0,\eps_0)\) the domains are nonspherical
and strictly convex with real analytic boundaries, and
\[
 \|\varrho_1-r\|_{C^2(\Sp^{d-1})}+\|\varrho_2-R\|_{C^2(\Sp^{d-1})}<\delta.
\]
For the incident wave \(e^{\ii\eps x}\) their far-field patterns satisfy
\[
 u_{D_1}^\infty(\hat{\mathbf x})=u_{D_2}^\infty(\hat{\mathbf x})\ne0
 \qquad\text{for every }\hat{\mathbf x}\in\Sp^{d-1}.
\]
If, in addition,
\begin{equation}\label{eq:distinct-shapes}
 \rho^{p+3}|G_{0,2}(r)|<|G_{0,2}(R)|,
\end{equation}
the two domains are not similar.
\end{theorem}
\begin{proof}
We use a uniform contraction to obtain continuity down to \(\eps=0\)
and then differentiate in \(\tau\) at fixed \(\eps\). Fix \(\omega\)
as in Lemma~\ref{lem:linear-iso} and write \((h,\widetilde H)=(\tau,0)+z\).
By Lemmas~\ref{lem:direct}--\ref{lem:inside}, \(\mathcal F\) takes values in
\(\widetilde{\mathcal A}_a\times(\operatorname{Id}-\Pi_0)\widetilde{\mathcal A}_a\)
near \((0,0,0)\) and is \(C^1\) in \((z,\tau)\) for fixed \(\eps\).
The map and its derivatives in \(z,\tau\) are jointly continuous
in \((z,\tau,\eps)\) up to \(\eps=0\). With
\(\mathscr A=D_z\mathcal F(0,0,0)\) set
\[
 \mathscr T_{\tau,\eps}(z)=z-\mathscr A^{-1}\mathcal F(z,\tau,\eps).
\]
At the origin both \(\mathscr T\) and \(D_z\mathscr T\) vanish.
On a small closed ball of radius \(a_0\) in \(\mathcal Z_{m_0}\)
we therefore have \(\|D_z\mathscr T_{\tau,\eps}\|\le1/2\) and
\(\|\mathscr T_{\tau,\eps}(0)\|\le a_0/2\) for all small \(|\tau|,\eps\).
Hence \(\mathscr T_{\tau,\eps}\) maps the ball into itself and has
a unique fixed point \(z=z(\tau,\eps)\). For nearby parameters
\((\tau',\eps')\) the contraction estimate gives
\[
 \|z(\tau',\eps')-z\|\le
 2\|\mathscr T_{\tau',\eps'}(z)-\mathscr T_{\tau,\eps}(z)\|\longrightarrow0.
\]
By continuity of the radial functions,
\[
 (\varrho_1,\varrho_2)\longrightarrow(r,R)\quad\text{in }C^2(\Sp^{d-1})^2
 \quad\text{as }(\tau,\eps)\to(0,0).
\]
Since \(\|\operatorname{Id}-\mathscr A^{-1}D_z\mathcal F\|\le1/2\), the inverse of \(D_z\mathcal F\)
exists throughout this neighborhood and depends continuously on the parameters.
The implicit function theorem at each fixed \(\eps\ge0\) gives
\begin{equation}\label{eq:branch}
 \partial_\tau z=-(D_z\mathcal F)^{-1}\partial_\tau\mathcal F
 \quad\text{at }(z(\tau,\eps),\tau,\eps).
\end{equation}
Thus \(\partial_\tau z\) is jointly continuous up to \(\eps=0\).
The exponential weights give joint continuity of the two boundary
parametrizations and their \(\tau\)-derivatives in \(C^3\). Since the
polar angle has derivative bounded away from zero, we can differentiate
its inverse and the resulting radial functions with respect to \(\tau\)
in \(C^2\). The extra angular derivative accounts for differentiation
of the composition, and the estimate at the poles in
the proof of Lemma~\ref{lem:chart} applies also to the \(\tau\)-derivatives.

Let \(h,H\) now denote the two normal velocities as \(\tau\) varies
at \((\tau,\eps)=(0,0)\).
Differentiating \(\mathcal F(z(\tau,0),\tau,0)=0\) at \(\tau=0\)
gives the homogeneous system of Lemma~\ref{lem:linear-iso} with
\((h_0,h_1)=(1,0)\). At a sphere, a change in the angular parameter
is tangential, so the radial velocities are also \(h,H\).
In particular \(h_2\ne0\) and \(H_2=\rho^2\widetilde H_2\ne0\).
The first row of \eqref{eq:rows} gives
\[
 \frac{H_2/R}{h_2/r}=\rho^{p+3}\frac{G_{0,2}(r)}{G_{0,2}(R)}.
\]

To compare shapes, use the support function from
Section~\ref{sec:ideas} and set
\[
 J(D)=\frac{\|\Pi_2s_D\|_{L^2(\Sp^{d-1})}}{\Pi_0s_D}.
\]
The denominator is half the mean width and is positive.
A translation adds a linear function to \(s_D\), leaving its mean
and degree-two part unchanged. Orthogonal maps preserve the mean,
the space of degree-two harmonics and the \(L^2\) norm, while
dilations multiply both numerator and denominator by the same
factor. Thus \(J\) is invariant under similarities and vanishes on balls.

If the radial function is \(\varrho=s+\tau f+o(\tau)\) uniformly,
with \(s>0\) constant and \(f\) continuous, then the support function
has the same expansion. Indeed, for each \(\hat{\mathbf y}\in\Sp^{d-1}\)
choose a maximizing direction \(\hat{\mathbf z}\in\Sp^{d-1}\) so that
\[
 \varrho(\hat{\mathbf y})\le s_D(\hat{\mathbf y})
 =\max_{\hat{\mathbf x}\in\Sp^{d-1}}\varrho(\hat{\mathbf x})\,\hat{\mathbf x}\cdot\hat{\mathbf y}
 =\varrho(\hat{\mathbf z})\,\hat{\mathbf z}\cdot\hat{\mathbf y}\le\varrho(\hat{\mathbf z}).
\]
Since \(\varrho=s+O(\tau)\) uniformly and \(s>0\),
\(\hat{\mathbf z}\cdot\hat{\mathbf y}\ge
\varrho(\hat{\mathbf y})/\varrho(\hat{\mathbf z})\to1\)
uniformly. Uniform continuity gives
\(f(\hat{\mathbf z})-f(\hat{\mathbf y})=o(1)\), so both bounds
for \(s_D(\hat{\mathbf y})\) equal
\(s+\tau f(\hat{\mathbf y})+o(\tau)\).
It follows that, as \(\tau\downarrow0\),
\[
 \bigl(J(D_1(\tau,0)),J(D_2(\tau,0))\bigr)
 =c\tau\bigl(|h_2|/r,|H_2|/R\bigr)+o(\tau),
\]
where \(c>0\) is the \(L^2\) norm of \(2\cos(2\theta)\) for \(d=2\) and of \(P_2(\cos\theta)\) for \(d=3\).
Since both leading coefficients are positive, neither domain is a
ball for small \(\tau>0\). Under \eqref{eq:distinct-shapes} we also
have \(|H_2|/R<|h_2|/r\), so the two values of \(J\) differ.
Choose such a \(\tau_0>0\) small enough for the radial estimate
in the theorem. By continuity of the radial and support functions
these properties persist on an open interval \(I\) about \(\tau_0\)
for all sufficiently small \(\eps\ge0\). By Lemma~\ref{lem:chart}(i)
the domains are strictly nested and strictly convex with real analytic
boundaries. For \(d=2\) the boundaries are symmetric about the first
axis and have positive curvature. For \(d=3\) they are surfaces of
revolution about this axis with positive principal curvatures.

For \(\eps>0\) the two pieces of each \(V_j\) agree in value and
gradient on \(\partial D_1\) by Lemma~\ref{lem:missing}. Thus
\((\Delta+1)V_j=0\) in \(D_2\), first weakly and then classically.
On \(\partial D_2\) we have \(V_j=E_j^+\) and
\(\lambda\partial_\nu V_j=\partial_\nu E_j^+\). Using \eqref{eq:undo} with the
factor \(\beta_\eps\) from \(D_1\) gives
\[
 U_{D_2}^-=\beta_\eps^{-1}\bigl(V_0+\ii\eps(\re\beta_\eps)V_1\bigr)\quad\text{in }D_2,
 \qquad U_{D_2}^+=U_{D_1}^+\quad\text{in }\R^d\setminus\overline{D_2}.
\]
Since these fields solve the transmission problem for \(D_2\)
with the same incident wave, \(u_{D_1}^\infty=u_{D_2}^\infty\).

To prove nonvanishing, set \(U=U_{D_1}^+\), \(v=U-u_\eps\) and
\(a_\eps=|N_0(\eps T)|\). We have \(a_\eps\sim|\log\eps|^{-1}\)
for \(d=2\) and \(a_\eps\to1\) for \(d=3\). In both dimensions the estimates following \eqref{eq:normalize}
in the proof of Lemma~\ref{lem:direct} give \(a_\eps\beta_\eps\to1\)
and \(\eps\re\beta_\eps\to0\) in \(C^1\) with respect to the shapes.
Thus on \(\partial B_T\), by \eqref{eq:undo},
\begin{equation}\label{eq:scaled-trace}
 \frac{U}{a_\eps}-E_0
 =\left(\frac{1}{a_\eps\beta_\eps}-1\right)E_0+
 \frac{\ii\eps\re\beta_\eps}{a_\eps\beta_\eps}E_1\longrightarrow0
\end{equation}
uniformly, together with its \(\tau\)-derivative. By the same lemma
the traces of \(v,\partial_\nu v\) and their \(\tau\)-derivatives are
uniformly bounded. As \((\tau,\eps)\to(0,0)\) with \(\eps>0\),
\eqref{eq:fields} and \(u_\eps\to1\) give
\[
 \Pi_0 v\longrightarrow b_*=
 \begin{cases}-1,&d=2,\\ A(r)/T,&d=3.\end{cases}
\]
For \(d=3\), \(A(r)=r(F_r-1)=\lambda r^2 F_r b_1(r)/b_0(r)\ne0\)
by \eqref{eq:rad}, \eqref{eq:regular} and \eqref{eq:static-resp}.

With \(c_2=e^{\ii\pi/4}/\sqrt{8\pi}\) and \(c_3=1/(4\pi)\), the
far-field representation \cite[(2.14), (3.87)]{ck} gives
\[
 \begin{aligned}
 \frac{u_{D_1}^\infty(\hat{\mathbf x})}{c_d\eps^{(d-3)/2}}
 &= -\int_{\partial B_T}
   e^{-\ii\eps\hat{\mathbf x}\cdot\mathbf y}
   \bigl(\partial_\nu v+\ii\eps(\hat{\mathbf x}\cdot\nu)v\bigr)
   \dd S(\mathbf y)\\
 &= -\frac{|\partial B_T|}{T}N_0(\eps T)\Pi_0 v+O(\eps).
 \end{aligned}
\]
Here \(T\Pi_0\partial_\nu v=N_0(\eps T)\Pi_0v\), and the exponential
is \(1+O(\eps)\) on the fixed sphere. The same \(O(\eps)\) error
bound holds after differentiation in \(\tau\), uniformly in
\(\hat{\mathbf x}\). Put
\[
 C_\eps=-c_d\eps^{(d-3)/2}\frac{|\partial B_T|}{T}N_0(\eps T).
\]
Then \(u_{D_1}^\infty/C_\eps=\Pi_0 v+O(\eps/a_\eps)\to b_*\ne0\)
uniformly in direction. We can therefore take \(\tau_0\), \(I\)
and \(\eps_0\) small enough that the pattern never vanishes.
\end{proof}

\Needspace{6\baselineskip}
To distinguish members of this family by the far-field modulus
in a single direction, we use the mean of \(E_0\) on the fixed
sphere \(\partial B_T\).

\begin{proposition}\label{prop:variation}
Let \(r,R\) be an admissible pair with \(G_{0,0}(r)\ne0\). For each
\(\delta>0\), the interval \(I\) and the constant \(\eps_0\) in
Theorem~\ref{prop:local-construction} can be chosen so that,
for each fixed \(0<\eps<\eps_0\), the inner volume increases strictly
on \(I\) and the common far-field pattern \(u^\infty(\tau)\) is \(C^1\)
in \(\tau\) with values in \(C(\Sp^{d-1})\).
The derivative \(\partial_\tau |u^\infty(\tau)(\hat{\mathbf x})|\)
has the same nonzero sign for all \(\tau\in I\) and
\(\hat{\mathbf x}\in\Sp^{d-1}\).
\end{proposition}
\begin{proof}
At \((\tau,\eps)=(0,0)\) the outward normal velocity of the inner
sphere has mean \(h_0=1\), since all higher angular modes are
orthogonal to the constant function on \(\partial B_r\). Thus
\[
 \left.\partial_\tau |D_1(\tau,0)|\right|_{\tau=0}
 =r^{d-1}\int_{\Sp^{d-1}}\partial_\tau\varrho_1(\hat{\mathbf x};0,0)\dd S(\hat{\mathbf x})
 =|\partial B_r|.
\]
By continuity the derivative stays positive near the origin.

The same coefficient \(h_0=1\) determines the first
variation of \(\mathcal M(\tau,\eps)=\Pi_0 E_0|_{\partial B_T}\)
at \((0,0)\). Applying Lemma~\ref{lem:ball-response} to the
constant mode and using \eqref{eq:G}, we obtain
\[
 \partial_\tau\mathcal M(0,0)=(r/T)^pG_{0,0}(r).
\]
This derivative is real and nonzero by the assumption on \(G_{0,0}(r)\).
Since \(\partial_\tau\mathcal M\) is continuous at \((0,0)\) by
Lemma~\ref{lem:direct} and \eqref{eq:branch}, \(\mathcal M\) is strictly
monotone in \(\tau\) near the origin.

For each fixed \(\eps>0\) the far-field formula in the proof of
Theorem~\ref{prop:local-construction} defines a bounded linear map from the pair of continuous traces
of \(v,\partial_\nu v\) on \(\partial B_T\) to \(C(\Sp^{d-1})\).
Thus \(u^\infty\) and \(\mathcal W=u^\infty/C_\eps\) are \(C^1\)
in \(\tau\). Since \(u_\eps\) is independent of \(\tau\),
\(\partial_\tau v=\partial_\tau U\). The \(O(\eps)\) error in the
differentiated integral in that proof becomes \(O(\eps/a_\eps)\)
in \(\partial_\tau\mathcal W\). Hence \eqref{eq:scaled-trace} gives,
uniformly in direction as
\((\tau,\eps)\to(0,0)\),
\[
 \mathcal W\to b_*,\qquad
 \frac{\partial_\tau \mathcal W}{a_\eps}
 =\Pi_0\frac{\partial_\tau U}{a_\eps}
     +O(\eps/a_\eps^2)\longrightarrow\partial_\tau\mathcal M(0,0).
\]
For \(d=2\), \(\eps/a_\eps^2\sim\eps|\log\eps|^2\to0\), whereas \(a_\eps\to1\) for \(d=3\). Since \(b_*\) is real and nonzero,
\[
 \frac{\partial_\tau|u^\infty|}{|C_\eps|a_\eps}
 =\frac{\re(\ov{\mathcal W}\,\partial_\tau \mathcal W/a_\eps)}{|\mathcal W|}
 \longrightarrow \frac{b_*}{|b_*|}\,\partial_\tau\mathcal M(0,0)\ne0 .
\]
Uniformity allows a single choice of \(\tau_0\),
\(I\) and \(\eps_0\) in Theorem~\ref{prop:local-construction}
for all directions.
\end{proof}

\section{Construction of admissible reference configurations}\label{sec:unit}
We seek admissible radii for which Theorem~\ref{prop:local-construction}
gives nonsimilar domains and Proposition~\ref{prop:variation} gives
a varying far-field pattern.

\begin{theorem}\label{prop:admissible-pairs}
For every \(d\in\{2,3\}\), \(\lambda>0\) and \(L>1\) there exists an
admissible pair \(0<r<R\) satisfying \eqref{eq:distinct-shapes},
\(R/r>L\) and \(G_{0,0}(r)\ne0\).
\end{theorem}

\begin{table}[!htbp]
\centering
\caption{Conditions on the reference radii and their roles in the construction.}\label{tab:conditions}
\begin{tabular}{@{}ll@{}}
\toprule
Condition & Use in the construction\\ \midrule
\eqref{eq:regular} & No Dirichlet or static transmission resonances\\
\(A(r)=A(R),\ C(r)=C(R)\) & Matching at \(\eps=0\)\\
\(M>R^d\) & Contraction in \eqref{eq:contract} for \(\lambda\ne1\)\\
\(Y_{0R}\ne0\) by \eqref{eq:regular} & Elimination at large orders for \(\lambda\ne1\)\\
\eqref{eq:T} (\(\lambda\ne1\)) & Inversion of each block for \(m\ge2\)\\
\eqref{eq:initial} (\(\lambda\ne1\)) & Initial equations and order two\\
\eqref{eq:low} (\(\lambda\ne1\)) & Nonzero \(h_2,\widetilde H_2\) together with \eqref{eq:initial}\\
\(\beta_*>2/\rho\) (\(\lambda=1\)) & Contraction and nonzero \(h_2,\widetilde H_2\)\\
\eqref{eq:unitbound} (\(\lambda=1\)) & Solution of the recurrence in increasing order\\
\eqref{eq:distinct-shapes} & Different shapes up to similarity\\
\(G_{0,0}(r)\ne0\) & Strict monotonicity of \(\mathcal M\) and \(|u^\infty|\)\\
\bottomrule
\end{tabular}
\end{table}

\Needspace{5\baselineskip}
We call \(0<r<R\) an \emph{exact match} if \(b_n(s)\) and \(\mu_n(s)\)
are nonzero for \(s=r,R\) and \(n=0,1\), and the scalar formulas
\eqref{eq:static-resp} give \(A(r)=A(R)\) and \(C(r)=C(R)=-M\)
with \(M>R^d\). Among these matches we exclude resonances at orders
\(n\ge2\) and test the remaining conditions in Table~\ref{tab:conditions}.

\subsection{An array of matched radii}\label{sec:many}
In this section \(I=N^\chi\), \(0<\chi<1\), denotes the scale of
the inner radius. We construct an array of \(P\asymp IN\) exact
matches with \(r\asymp I\) and \(R\asymp N\). Zeros of \(b_0\)
index the rows and zeros of \(b_1\) the columns.

The choice of \(\chi\) comes from two counts. The bound for
resonances at \(R\) is \(O(N^{5/3})\) (Table~\ref{tab:loss}),
and the proof of Lemma~\ref{lem:inner-count} gives a term
\(O(I^{5/3}\sqrt N)\). For both to be \(o(IN)\) we need
\[
 \frac{N^{5/3}}{IN}=N^{2/3-\chi}\to0,\qquad
 \frac{I^{5/3}\sqrt N}{IN}=N^{2\chi/3-1/2}\to0 .
\]
Thus \(2/3<\chi<3/4\), and \(\chi=7/10\) makes both ratios
\(N^{-1/30}\). We use
\[
 I=N^{7/10},\qquad
 \mathcal L_N=\begin{cases}\log(N/I),&d=2,\\1,&d=3,\end{cases}\qquad
 \Delta_*=\left(\frac{I}{N}\right)^d\frac{1}{I}.
\]
The factor \(\mathcal L_N\) comes from \(\log\varrho\) in the planar
field \(E_0^+\), while \(\Delta_*\) measures how far the inner radius
moves along one row. With this choice of scales,
\(N=o(I^2)\), \(I^{-2}=o((I/N)^d)\) and \(I^2/N=N^{2/5}\).

For fixed \(d,\lambda\), we choose \(C_0>4\) and a sufficiently
large integer \(m_*\) before letting \(N\to\infty\). The estimates
are uniform over the indicated rows, columns and orders.
We choose \(\omega\) and \(\eps_0\) only after selecting a pair.

To see why we use different zeros for \(r\) and \(R\), we express
both \(A(s)\) and \(C(s)\) in terms of
\[
 \alpha_s=-\frac{s b_0(s)}{b_1(s)}\qquad\bigl(b_0(s)b_1(s)\ne0\bigr).
\]
By \eqref{eq:rad},
\(d_0(s)=s^2/\alpha_s\) and \(d_1(s)=-\alpha_s-(d-1)\).
In particular, with \(z_s\coloneqq -\mu_1(s)=\lambda\alpha_s+\eta(d-1)\),
we have \(X_s=-d s/z_s\) whenever \(\mu_1(s)\ne0\).
For \(M>R^d\) and \(s=r,R\), put \(\zeta_s=s^d/M\). Then
\[
 C(s)=s^{d-1}(X_s-s)=-M
 \quad\Longleftrightarrow\quad
 1+\frac{d}{z_s}=\frac{1}{\zeta_s}
 \quad\Longleftrightarrow\quad z_s=\frac{d\zeta_s}{1-\zeta_s}.
\]
For the other coefficient, \eqref{eq:static-resp} gives
\(F_s=\alpha_s/(p\alpha_s+\lambda s^2)\) and, for \(d=3\),
\(A(s)=-\lambda s^3/(\alpha_s+\lambda s^2)\).
We solve \(A(r)=A(R)\) for \(\vartheta_R\coloneqq R^2/\alpha_R=d_0(R)\)
and \(C(r)=C(R)\) for \(\alpha_r\). With \(z_R>0\) we obtain
\begin{align}
 \vartheta_R
 &=\begin{cases}
  \bigl(\lambda\log(R/r)+\alpha_r/r^2\bigr)^{-1},&d=2,\\[4pt]
  \rho\bigl(\lambda(1-\rho)+\alpha_r/r^2\bigr)^{-1},&d=3,
 \end{cases}\label{eq:ar}\\
 M&=R^d\left(1+\frac{d}{z_R}\right),\qquad
 \zeta_r=\frac{\rho^d}{1+d/z_R},\qquad
 \alpha_r=\frac{1}{\lambda}\left(\frac{d\zeta_r}{1-\zeta_r}-\eta (d-1)\right).\label{eq:alpha}
\end{align}
Here \(M>R^d\), so \(0<\zeta_r<\rho^d\). As \(\rho\to0\),
we expect from \eqref{eq:ar}--\eqref{eq:alpha} that
\[
 \alpha_r\to-\eta (d-1)/\lambda,\qquad
 \vartheta_R\asymp\rho^p/\mathcal L_N\to0,\qquad
 \frac{b_0(r)}{b_1(r)}=-\frac{\alpha_r}{r},\qquad
 \frac{b_1(R)}{b_0(R)}=-\frac{\vartheta_R}{R}.
\]
These formulas suggest choosing \(r\) near a zero of \(b_0\) and
\(R\) near a zero of \(b_1\).

Let \(s_\ell\) and \(S_j\) be the \(\ell\)-th positive zero of \(b_0\)
and the \(j\)-th positive zero of \(b_1\), respectively. We use
all \(s_\ell\in[I,2I]\) and \(S_j\in[N,2N]\).
With \(\sigma_n=n/2+(p-1)/4\) for \(n=0,1\), the asymptotics
for the positive zeros of \(J_{n+p/2}\) at fixed order \cite{Nemes21} give
\[
 s_\ell=\pi(\ell+\sigma_0)+O(I^{-1}),\qquad
 S_j=\pi(j+\sigma_1)+O(N^{-1}).
\]
Thus there are \(\asymp I\) rows, \(\asymp N\) columns and
\(P\asymp IN\) index pairs \((\ell,j)\).

For \(\lambda>1\), Section~\ref{sec:large} counts the rows in
each column where \(T_m=0\) for some large integer \(m\).
We solve first for a real root \(m\) and count its integer values
at integer row indices. To differentiate the root four times
with respect to this index, we interpolate the zeros \(s_\ell\)
exactly. Put \(s(t)=\pi(t+\sigma_0)\) and
\[
 \widetilde s(t)=\begin{cases}X_0(s(t)),&d=2,\\ \pi t,&d=3.\end{cases}
\]
Here \(X_0\) is the inverse phase function of Nemes
\cite[Theorem~2.2 in the preprint]{Nemes21}, used only at
order zero. It satisfies \(X_0(\pi(\ell-1/4))=s_\ell\) for \(d=2\), is holomorphic for
\(\re w>0\) and obeys \(X_0(w)=w+O(|w|^{-1})\) for
\(|\arg w|\le\pi/4\) as \(|w|\to\infty\). For \(d=3\),
\(b_0(s)=\sin(s)/s\). Thus \(\widetilde s(\ell)=s_\ell\) in either dimension and
\begin{equation}\label{eq:zero-path}
 \frac{\widetilde s(t)}{I}=\frac{s(t)}{I}+O(I^{-2})
 \quad\text{in }C^4\text{ with respect to }t/I,\qquad t\asymp I .
\end{equation}
Indeed, Cauchy's estimates on disks of radius \(c I\) about \(t\),
with \(c>0\) small, give the same bound for each scaled derivative.

Put \(x_\ell=s_\ell/I\) and \(y_j=S_j/N\). To estimate how the
matched radii vary from one grid point to the next, we construct
them as functions of two continuous variables \(x,y\). For \(a>0\)
let
\[
 \mathcal U_a=\{(x,y)\in\C^2:\operatorname{dist}(x,[1,2])<a,\
                           \operatorname{dist}(y,[1,2])<a\}.
\]

\Needspace{6\baselineskip}
\begin{lemma}\label{lem:matched-grid}
For all sufficiently large \(N\), there are functions
\(r,R,\alpha_r,\vartheta_R\) holomorphic on \(\mathcal U_a\)
for some \(a>0\) independent of \(N\), real on \([1,2]^2\),
and satisfying \eqref{eq:ar}--\eqref{eq:alpha} with
\(\alpha_R=R^2/\vartheta_R\). Uniformly on \([1,2]^2\),
\[
 r=Ix+\frac{\alpha_r}{Ix}+O(I^{-3}),\qquad
 R=Ny-\frac{\vartheta_R}{Ny}+O(\vartheta_R N^{-3}).
\]
In particular, \(r\asymp I\) and \(R\asymp N\). The full holomorphic
expansions are given by \eqref{eq:offset} below with \(Ix,Ny\)
in place of \(s_\ell,S_j\). The corresponding uniform estimates are
\[
 \alpha_r=-\frac{\eta(d-1)}{\lambda}+\frac d\lambda\rho^d(1+o(1)),
 \qquad \vartheta_R\asymp\frac{\rho^p}{\mathcal L_N}.
\]
On each row \(x=x_\ell\) we have \(\alpha_r=-r b_0(r)/b_1(r)\),
and on each column \(y=y_j\) we have \(\vartheta_R=d_0(R)\).
At every grid point \((x_\ell,y_j)\), the pair \(r,R\) is an exact
match and satisfies \eqref{eq:regular} at both radii for \(n=0,1\).
\end{lemma}
\begin{proof}
The ratios \(\alpha(s)=-s b_0(s)/b_1(s)\) and
\(\vartheta(s)=-s b_1(s)/b_0(s)\) are regular near \(s_\ell\)
and \(S_j\), respectively. Where defined, they equal \(s^2/d_0(s)\)
and \(d_0(s)\), so \eqref{eq:ric} and continuity give
\[
 \alpha'(s)=s+\frac{(2+p)\alpha(s)}{s}+\frac{\alpha(s)^2}{s},\qquad
 \vartheta'(s)=-s-\frac{p\vartheta(s)}{s}-\frac{\vartheta(s)^2}{s},
\]
with \(\alpha(s_\ell)=0\) and \(\vartheta(S_j)=0\).
In the variables \(\tau_-=s_\ell(s-s_\ell)\) and
\(\tau_+=S_j(s-S_j)\) the respective derivatives are
\(\dd\alpha/\dd\tau_-=1+O(I^{-2})\) and
\(\dd\vartheta/\dd\tau_+=-1+O(N^{-2})\) for bounded offsets and
bounded ratios. For example, the inverse equation at \(s_\ell\) is
\[
 \frac{\dd\tau_-}{\dd\alpha}
 =\left(\frac{s}{s_\ell}+
 \frac{(2+p)\alpha+\alpha^2}{s s_\ell}\right)^{-1}
 =(1+O(I^{-2}))^{-1}.
\]
Likewise \(\dd\tau_+/\dd\vartheta=(-1+O(N^{-2}))^{-1}\).
We first vary \(\alpha_r,\vartheta_R\) independently. Integrating
these inverse equations from zero gives the radii in the form
\begin{equation}\label{eq:offset}
 \begin{aligned}
 r&=s_\ell+\alpha_r/s_\ell+s_\ell^{-3}F_-(s_\ell^{-2},\alpha_r),\\
 R&=S_j-\vartheta_R/S_j+\vartheta_R S_j^{-3}F_+(S_j^{-2},\vartheta_R).
 \end{aligned}
\end{equation}
Here \(F_-,F_+\) are holomorphic on a neighborhood of the parameter
sets used below. Indeed, substitute \(s/s_\ell=1+s_\ell^{-2}\tau_-\)
and \(s/S_j=1+S_j^{-2}\tau_+\) in the respective equations.
Setting \(s_\ell^{-2}=0\) gives \(\tau_-=\alpha_r\), and setting
\(S_j^{-2}=0\) gives \(\tau_+=-\vartheta_R\). The differences
therefore contain factors \(s_\ell^{-2}\) and \(S_j^{-2}\),
respectively, and vanish at zero displacement. This gives
\(F_-(\cdot,0)\equiv0\) and the extra factor \(\vartheta_R\) in \eqref{eq:offset}.

In the inverse equations we replace \(s_\ell,S_j\) by \(Ix,Ny\)
but keep both initial ratios equal to zero. This gives the actual
initial value for the inner ratio when \(x=x_\ell\) and for the
outer ratio when \(y=y_j\). We solve the equations on the closed polydisk
\[
 \mathcal B=\{|\alpha_r+\eta (d-1)/\lambda|\le1,\quad|\vartheta_R|\le C_1\}
\]
for fixed large \(C_1\), integrating along straight segments from
the origin to points of \(\mathcal B\). Take a ball for the scaled
offsets centered at zero with radius greater than twice the maximum
segment length. In this ball the denominators in the inverse
equations are \(\pm1+O(I^{-2}+N^{-2})\), so the inverse derivatives
have modulus at most two for large \(N\). The solutions therefore
stay in the ball along the full segments. Analytic dependence on the
initial values and parameters gives \eqref{eq:offset} with \(Ix,Ny\)
in place of \(s_\ell,S_j\). For small \(a\), \(r/I,R/N\) stay away
from zero in a sector of angle less than \(\pi/4\) about the positive axis.

Given \((\alpha_r,\vartheta_R)\), we compute \(r,R\) from
\eqref{eq:offset}. The map \(\mathcal T_{x,y}\) first updates
\(\vartheta_R\) by \eqref{eq:ar}, then \(\alpha_r\) by
\eqref{eq:alpha} with the new \(\vartheta_R\) in
\(z_R^{-1}=\vartheta_R/(\lambda R^2+\eta(d-1)\vartheta_R)\).
The principal logarithm of \(R/r\) has real part \(\log(N/I)+O(1)\). For
\(d=3\), the denominator in \eqref{eq:ar} tends to \(\lambda\). In particular \(\zeta_r=O((I/N)^d)\).
The derivatives of \(r/(Ix),R/(Ny)\) with respect to the two
ratios are \(O(I^{-2}+N^{-2})\). Differentiating the updates
therefore gives, for large \(N\),
\[
 \mathcal T_{x,y}(\mathcal B)\subset\mathcal B,\qquad
 \sup_{\mathcal U_a\times\mathcal B}\|D_{(\alpha_r,\vartheta_R)}
 \mathcal T_{x,y}\|\le C(I^{-2}+N^{-2})\le\tfrac12 .
\]
Iteration gives a holomorphic fixed point, real for real \(x,y\).
For \(\lambda=1\) the second update reduces to
\(\alpha_r=d\zeta_r/(1-\zeta_r)\). By Cauchy's estimates, the uniform
bounds for holomorphic remainders on \(\mathcal U_a\) hold, up to
constant factors, for their derivatives in \(x,y\) through order four
on \(\mathcal U_{a/2}\).

By uniqueness for the inverse equations, the initial values at
\(s_\ell\) and \(S_j\) give the asserted Bessel identities on the
corresponding rows and columns. Off the grid we use the fixed point
coordinates \(\alpha_r,\vartheta_R\) and set \(\alpha_R=R^2/\vartheta_R\).
We always evaluate higher order Bessel functions at the radii themselves.

By \eqref{eq:offset}, \(r=Ix+O(I^{-1})\) and \(R=Ny+O(N^{-1})\).
The denominators in \eqref{eq:ar} are bounded away from zero
on \(\mathcal U_a\), so \(\vartheta_R\) never vanishes there.
For real \(x,y\in[1,2]\), \eqref{eq:ar} gives
\(\vartheta_R\asymp\rho^p/\mathcal L_N\). Hence
\(z_R\sim\lambda R^2/\vartheta_R>0\) and \eqref{eq:alpha} yields
\(M>R^d\) and \(\zeta_r=\rho^d(1+o(1))\) uniformly. Substitution
in the formula for \(\alpha_r\) gives the stated expansion.
In particular \(\alpha_r\ne0\) for large \(N\), even when
\(\lambda=1\), in which case \(\alpha_r\sim d\rho^d>0\).
On the grid both ratios are finite and nonzero, so
\(b_0(s)b_1(s)\ne0\) for \(s=r,R\).
Since \(d_0(r)=r^2/\alpha_r\) has large modulus and
\(d_0(R)=\vartheta_R>0\), we have \(\mu_0(s)\ne0\) at both radii.
Also \(-\mu_1(s)=z_s=d\zeta_s/(1-\zeta_s)>0\).
Thus \eqref{eq:static-resp} is well defined and
\eqref{eq:ar}--\eqref{eq:alpha} give an exact match at each grid
point. In particular \(Y_{0R}>0\), and for \(d=3\)
\(A(R)=-\lambda R^3/(\alpha_R+\lambda R^2)<0\).
\end{proof}

To count the grid points excluded by a resonance or a failure
of the recurrence conditions, we need both the range of each
radius and the separation between consecutive values.

\Needspace{6\baselineskip}
\begin{lemma}\label{lem:grid-spacing}
For the array in Lemma~\ref{lem:matched-grid}, \(r\) decreases
along each row by a total amount \(\asymp\Delta_*\), and \(R\)
decreases along each column by \(\asymp\rho^p/(N\mathcal L_N^2)\).
Uniformly over adjacent grid points,
\[
 r(x_\ell,y_j)-r(x_\ell,y_{j+1})\asymp\Delta_*/N,\quad
 R(x_\ell,y_j)-R(x_{\ell+1},y_j)\asymp\rho^p/(IN\mathcal L_N^2).
\]
If \(\lambda=1\), then at every grid point \(G_{0,0}(r)>0\),
\(\beta_*>2/\rho\) and
\[
 \sqrt{\rho/\beta_*}=o(\Delta_*/N).
\]
Thus \(\sqrt{\rho/\beta_*}\) is of smaller order than either spacing.
\end{lemma}
\begin{proof}
By \eqref{eq:offset}, \(\partial_y\log\rho=-1/y+o(1)\)
and \(\partial_x\log\rho=1/x+o(1)\). In particular,
\[
 \partial_y\zeta_r=-\frac{d\rho^d}{y}(1+o(1)),\qquad
 \partial_y\alpha_r=\frac{d\,\partial_y\zeta_r}{\lambda(1-\zeta_r)^2}.
\]
Differentiating \eqref{eq:offset} and using \eqref{eq:ar} gives
\begin{equation}\label{eq:grid}
\begin{gathered}
 \partial_y r=-\frac{d^2\rho^d}{\lambda r y}(1+o(1)),\qquad
 \partial_x R=-\frac{\partial_x\vartheta_R}{R}(1+o(1)),\\[3pt]
 \partial_x\vartheta_R\sim\begin{cases}
  \bigl(\lambda x\log^2(R/r)\bigr)^{-1},&d=2,\\[3pt]
  \rho/(\lambda x),&d=3.
 \end{cases}
\end{gathered}
\end{equation}
Both derivatives \(\partial_y r\) and \(\partial_x R\) are negative
for large \(N\), with magnitudes comparable to \(\Delta_*\) and
\(\rho^p/(N\mathcal L_N^2)\), respectively. Each sequence of
consecutive zeros has gaps \(\pi+o(1)\), so the steps in \(y,x\)
are comparable to \(N^{-1},I^{-1}\), respectively. The mean value
theorem gives the two spacings, and summing along each row and
column gives the total decreases.

For \(\lambda=1\), the small value of \(\alpha_r\) makes
\(\beta_*\) large. At each grid point,
\[
 F_r=\frac{\alpha_r}{p\alpha_r+r^2}\sim\frac{d\rho^d}{r^2},
 \qquad F_R=\frac{1}{p+\vartheta_R}\sim\mathcal L_N,\qquad
 G_{0,0}(r)=rF_r^2>0.
\]
Here we used \eqref{eq:ar}, \eqref{eq:G} and
\(\log(R/r)=\log(N/I)+O(1)\). Thus \(L_*=F_r/F_R>0\), and
\eqref{eq:ratios} gives
\begin{equation}\label{eq:unit-scale}
\begin{gathered}
 L_*\asymp\frac{\rho^d}{I^2\mathcal L_N},\qquad
 \beta_*=\frac{\rho^{1-d}}{L_*^2}\asymp I^4\mathcal L_N^2\rho^{1-3d},\\
 \sqrt{\frac{\rho}{\beta_*}}=\rho^{d/2}L_*
 \asymp\frac{\rho^{p/2}}{\mathcal L_N}\frac{\Delta_*}{N}
 =o\left(\frac{\Delta_*}{N}\right).
\end{gathered}
\end{equation}
In particular \(\beta_*>2/\rho\) for large \(N\).
The last line of \eqref{eq:unit-scale} uses \(\rho^{p/2}/\mathcal
L_N\to0\) and shows that \(\sqrt{\rho/\beta_*}\) is smaller than the inner
spacing.
It is smaller than the outer spacing as well, since the ratio
of the inner to the outer spacing is comparable to
\(\rho^2\mathcal L_N^2\to0\).
\end{proof}

Table~\ref{tab:orders} summarizes the remaining tests by angular order.
\begin{table}[!htbp]
\centering
\caption{Exclusion of resonances and verification of the recurrence conditions.}\label{tab:orders}
\small
\begin{tabular}{@{}lll@{}}
\toprule
Condition or range & Argument & Location\\ \midrule
Resonances at \(r\) & Zero spacing, \(O(I)\) orders per row & Lemma~\ref{lem:resonance-count}\\
Resonances at \(R\) & Phase estimate, \(O(N^{2/3})\) orders per column & Lemma~\ref{lem:resonance-count}\\
\(2\le m<m_*\) & Bessel recurrences at fixed orders & Lemma~\ref{lem:fixed-orders}\\
\(m_*\le m\le C_0I\) & Counts along rows and columns & Lemma~\ref{lem:inner-count}\\
\(C_0I<m<R+2\) & Variation of \(R\) along a column & Lemma~\ref{lem:outer-count}\\
\(m\ge R+2,\ \lambda=1\) & Direct bound on Bessel ratios & Lemma~\ref{lem:outer-count}\\
\(m\ge R+2,\ \lambda<1\) & Root variation along a row & Lemma~\ref{lem:outer-count}\\
\(m\ge R+2,\ \lambda>1\) & Root variation along a column & Lemma~\ref{lem:outer-count}\\
\bottomrule
\end{tabular}
\end{table}

\subsection{Bessel estimates and resonance exclusion}\label{sec:resonances}
At \(r\), monotonicity along each row and the spacing of consecutive
zeros of the same function suffice to count resonances. At \(R\)
we must also bound the number of possible orders in each column.
This leads to a count of integer points near a curve. We apply the
next lemma with \(K=2\) here and, for \(\lambda>1\), with \(K=4\)
to the zeros of \(T_m\) in Section~\ref{sec:large}. For related
lattice point estimates see \cite{Huxley03}.

\Needspace{5\baselineskip}
\begin{lemma}\label{lem:lattice}
Let \(K\ge2\) be an integer and \(J\subset\R\) a closed interval of length
at most \(H\), where \(H\ge1\). Let \(f\in C^K(J)\) be real valued with
\[
 0<\gamma_1\le |f^{(K)}(x)|\le\gamma_2\qquad(x\in J).
\]
Let \(0\le\delta<1/2\). There is a constant \(C_K>0\) depending
only on \(K\) such that if
\[
 C_K H^{K(K-1)/2}(\gamma_2 H^K+\delta)<1,
\]
then at most \(C_K(1+(\delta/\gamma_1)^{1/K})\) integer pairs
\((n,m)\) satisfy \(n\in J\) and \(|m-f(n)|\le\delta\).
\end{lemma}
\begin{proof}
For each integer \(n\in J\) there is at most one such \(m\), since
\(\delta<1/2\). Given \(K+1\) of these pairs \((n_j,m_j)\)
with \(n_0<\cdots<n_K\), form the integer determinant
\[
 D_*=\det[1,n_j,\ldots,n_j^{K-1},m_j]_{j=0}^K.
\]
Replacing \(n_j\) by \(\widetilde n_j=n_j-\lfloor\inf J\rfloor\)
leaves \(D_*\) unchanged and gives \(0\le\widetilde n_j\le2H\).
Let \(P\) be the Taylor polynomial of \(f\) of degree \(K-1\) at
\(\inf J\). Since the column of values \(P(n_j)\) is a linear
combination of the first \(K\) columns, we can subtract it from the
last column without changing \(D_*\). Each new entry has modulus
at most \(\gamma_2 H^K/K!+\delta\). Expanding the determinant gives
\[
 |D_*|\le (K+1)!(2H)^{K(K-1)/2}(\gamma_2 H^K+\delta)<1
\]
for \(C_K\ge(K+1)!2^{K(K-1)/2}\). Thus \(D_*=0\).

Suppose \(M_*\ge K+1\) pairs occur. Let \(\mathscr P\) be the
polynomial of degree at most \(K-1\) interpolating any \(K\) of them.
The determinant formed with each remaining pair vanishes, so
all \(M_*\) pairs satisfy \(m=\mathscr P(n)\).
To estimate \(M_*\), list the pairs in increasing order of \(n\),
numbering them from zero. Select the pairs \((n_j,m_j)\) at
positions \(j h_*\), \(0\le j\le K\), where
\(h_*=\lfloor(M_*-1)/K\rfloor\). Then \(n_{j+1}-n_j\ge h_*\).
The \(K\)-th divided difference of \(\mathscr P\) vanishes, while that
of \(f\) equals \(f^{(K)}(x_*)/K!\) for some \(x_*\in J\). Thus
\[
 \frac{\gamma_1}{K!}\le\sum_{j=0}^K\frac{|m_j-f(n_j)|}{\prod_{l\ne j}|n_j-n_l|}
 \le\frac{(K+1)\delta}{h_*^K},
\]
so \(h_*\le((K+1)!\delta/\gamma_1)^{1/K}\). Since
\(M_*\le K(h_*+1)\), this gives the claim after increasing \(C_K\)
to cover also \(M_*\le K\).
\end{proof}

Since \(d_m(s)\) has poles at the zeros of \(b_m(s)\), we test for
both kinds of resonance using a unit vector formed from two adjacent
Bessel functions. For \(m\ge1\) put
\begin{equation}\label{eq:adjacent}\begin{gathered}
 (\mathsf a_s,\mathsf b_s)=\frac{\bigl(b_m(s),b_{m-1}(s)\bigr)}{\bigl(b_m(s)^2+b_{m-1}(s)^2\bigr)^{1/2}},\\
 E_s^*=\lambda \mathsf b_s-\frac{\eta(m+p)}{s}\,\mathsf a_s,\qquad
 D_s^*=\frac{(1+\lambda)(m-1)+p}{s}\,\mathsf b_s-\lambda \mathsf a_s.
\end{gathered}\end{equation}
After clearing denominators, both recurrences in \eqref{eq:rad}
extend by continuity to all \(s>0\). In particular,
\(s b_m'(s)=s b_{m-1}(s)-(m+p)b_m(s)\). A common positive zero of
\(b_m,b_{m-1}\) would also be a zero of \(b_m'\), contradicting
uniqueness for the radial equation. To interpret the last two forms, set
\[
 \mathfrak m_n(s)=\lambda s b_n'(s)+(n+p)b_n(s).
\]
This equals \(\mu_n(s)b_n(s)\) wherever \(b_n(s)\ne0\).
The recurrence \eqref{eq:rad} gives, for every \(s>0\),
\[
 (E_s^*,D_s^*)=
 \frac{(\mathfrak m_m(s),\mathfrak m_{m-1}(s))}
 {s\sqrt{b_m(s)^2+b_{m-1}(s)^2}} .
\]
The zeros of \(\mathsf a_s,\mathsf b_s\) are thus those of
\(b_m,b_{m-1}\), respectively, and the zeros of \(E_s^*,D_s^*\)
are those of \(\mu_m,\mu_{m-1}\), respectively.
We count the four conditions separately even when \(\lambda=1\),
in which case \(E_s^*=\mathsf b_s\).

\Needspace{3\baselineskip}
\begin{lemma}\label{lem:count}
Fix \(c,C>0\). For \(s\asymp X\), \(X\ge1\), there are
\(O(X^{2/3})\) integers \(m\) with \(1\le m\le s+c\) and
\[
 \min\{|\mathsf a_s|,|\mathsf b_s|,|E_s^*|,|D_s^*|\}\le C/X.
\]
The same bound holds for the union of these sets of orders as \(s\)
varies over an interval of length \(C/X\).
\end{lemma}
\begin{proof}
By \eqref{eq:rad},
\[
 \binom{b_m'}{b_{m-1}'}
 =\begin{pmatrix}-(m+p)/s&1\\-1&(m-1)/s\end{pmatrix}
 \binom{b_m}{b_{m-1}} .
\]
Let \(B\) denote this matrix. For bounded \(m/s\) we have \(B=O(1)\), so the
normalized vector \(\mathbf b=(\mathsf a_s,\mathsf b_s)^\top\) satisfies
\(\mathbf b'=B\mathbf b-(\mathbf b^\top B\mathbf b)\mathbf b=O(1)\). Moving \(s\) by \(C/X\) therefore
changes all four quantities by \(O(1/X)\). It suffices to prove the
result at a fixed \(s\), increasing \(C\) and replacing \(c\) by
\(c+1\) for large \(X\).

Put \(\nu_*=m+p/2\). Since \(m\le s+c\), we can count all orders
with \(s-\nu_*\le X^{2/3}\), including those near the turning point
\(s=\nu_*\), at a cost of \(O(X^{2/3})\). We divide the remaining
orders into blocks \(D\le s-\nu_*\le2D\) with \(D\) increasing by
factors of two and \(X^{2/3}/2\le D\le s\).
For \(\varrho>\nu_*\) define \(Q(\varrho)=1-\nu_*^2/\varrho^2\)
and the phase
\[
 \Phi(\varrho)=\sqrt{\varrho^2-\nu_*^2}-\nu_*\arccos(\nu_*/\varrho)-\frac{\pi}{4},\qquad
 \Phi'(\varrho)=\sqrt{Q(\varrho)}.
\]
With \(\Phi\) as independent variable, the function
\(Z_*=Q(\varrho)^{1/4}\varrho^{(d-1)/2}b_m(\varrho)\) satisfies
\[
 \partial_\Phi^2 Z_*+Z_*
 =\left(-\frac{1}{4\varrho^2 Q}+\frac{Q''}{4Q^2}-\frac{5(Q')^2}{16Q^3}\right)Z_*.
\]
Write \(Z_*(\varrho)=z(\Phi(\varrho))\) and denote the coefficient
on the right by \(q_{\mathrm L}(\Phi(\varrho))\).
For \(\nu_*<\varrho\le2\nu_*\), we have
\(Q\asymp(\varrho-\nu_*)/\nu_*\), \(|Q'|\le2/\nu_*\) and
\(|Q''|\le6/\nu_*^2\). Hence
\[
 |q_{\mathrm L}(\Phi(\varrho))|\sqrt{Q(\varrho)}
 \le C\begin{cases}
 \sqrt{\nu_*}(\varrho-\nu_*)^{-5/2},&\nu_*<\varrho\le2\nu_*,\\
 \varrho^{-2},&\varrho>2\nu_*.
 \end{cases}
\]
Since \(\dd\Phi=\sqrt Q\,\dd\varrho\) and \(s-\nu_*\ge D\), integration gives
\[
 \int_{\Phi(s)}^\infty |q_{\mathrm L}(\phi)|\,\dd\phi\le C e_D,\qquad
 e_D\coloneqq \sqrt X\,D^{-3/2}=O(X^{-1/2}).
\]
For each fixed \(m\), the asymptotics in Section~\ref{sec:scaling}
give \(z(\phi)-A_p\cos\phi\to0\) and \(z'(\phi)+A_p\sin\phi\to0\)
as \(\phi\to\infty\), with \(A_0=\sqrt{2/\pi}\) and \(A_1=1\).
Here \(\Phi(\varrho)=\varrho-\nu_*\pi/2-\pi/4+o(1)\).
Variation of constants gives
\[
 z(\phi)=A_p\cos\phi+\int_\phi^\infty\sin(t-\phi)q_{\mathrm L}(t)z(t)\dd t .
\]
The integral is bounded by \(Ce_D\|z\|_\infty\) on
\([\Phi(s),\infty)\), with \(C\) independent of \(m\).
Since \(e_D=o(1)\), we have \(\|z\|_\infty\le2A_p\) for large \(X\).
Differentiation replaces \(\sin(t-\phi)\) by \(-\cos(t-\phi)\)
and gives no endpoint term. Thus
\[
 z(\Phi(s))/A_p=\cos\Phi(s)+O(e_D),\qquad
 z'(\Phi(s))/A_p=-\sin\Phi(s)+O(e_D).
\]
Using \(b_{m-1}=b_m'+(m+p)b_m/s\), we obtain
\begin{equation}\label{eq:osc}
 \frac{s^{(d-1)/2}Q(s)^{1/4}}{A_p}
 \binom{b_m(s)}{b_{m-1}(s)}
 =\binom{\cos\Phi(s)}
 {(\nu_*/s)\cos\Phi(s)-\sqrt{Q(s)}\sin\Phi(s)}+O(e_D),
\end{equation}
since \(s^{-1}+|Q'(s)|/Q(s)=O(D^{-1})=O(e_D)\).

To apply Lemma~\ref{lem:lattice}, we relate small values of
\(L\in\{\mathsf a_s,\mathsf b_s,E_s^*,D_s^*\}\) to the distance of
a phase from \(\pi\Z\). View \(L\) as a linear form in \((\mathsf
a_s,\mathsf b_s)\) and evaluate it on the leading vector in
\eqref{eq:osc}. In the coefficients, replace \((m+p)/s\) by
\(t_0=\nu_*/s\) and \(((1+\lambda)(m-1)+p)/s\) by \((1+\lambda)t_0\).
These two replacements introduce an error of \(O(s^{-1})=O(e_D)\). The resulting expression satisfies
\[
 L_{\mathrm{tr}}=
 \frac{s^{(d-1)/2}Q(s)^{1/4}}{A_p}
 \sqrt{b_m(s)^2+b_{m-1}(s)^2}\,L+O(e_D).
\]
The multiplier is the norm of the vector on the left of
\eqref{eq:osc}, at most \(\sqrt2+O(e_D)\le2\). Thus
\(|L|\le C/X\) implies \(|L_{\mathrm{tr}}|=O(e_D)\).
The coefficients in \(L_{\mathrm{tr}}\) are
\[
 \begin{array}{c|cc}
 &\cos\Phi&\sin\Phi\\ \hline
 \mathsf a_s&1&0\\
 \mathsf b_s&t_0&-\sqrt{Q(s)}\\
 E_s^*&t_0&-\lambda \sqrt{Q(s)}\\
 D_s^*&(1+\lambda)t_0^2-\lambda&-(1+\lambda)t_0 \sqrt{Q(s)}
 \end{array}.
\]
The first two rows have unit norm, and the squared norm of each of
the last two is \(t_0^2+(1-t_0^2)\lambda^2\ge\min(1,\lambda^2)>0\).
Thus for each row we can write
\[
 L_{\mathrm{tr}}=A_*(m)\sin\bigl(\Phi(s)+\psi(m)\bigr),\qquad
 A_*(m)\ge\min(1,\lambda)>0.
\]
If \(|L|\le C/X\), the bound on \(L_{\mathrm{tr}}\) places
\(f(m)=(\Phi(s)+\psi(m))/\pi\) within \(C_1 e_D\) of an integer.
Each coefficient vector is smooth in \(\varphi=\arccos(\nu_*/s)\)
and bounded away from zero. We can therefore choose its phase
\(\psi\) with bounded first and second derivatives in \(\varphi\).
Since \(\varphi'=-(s^2-\nu_*^2)^{-1/2}\) and
\(\varphi''=-\nu_*(s^2-\nu_*^2)^{-3/2}\), differentiation in \(m\) gives
\[
 |\psi''(m)|\le C\bigl(X^{-1/2}D^{-3/2}+(XD)^{-1}\bigr)
 =o((XD)^{-1/2}).
\]
Since \(\partial_{\nu_*}^2\Phi(s)=(s^2-\nu_*^2)^{-1/2}\),
we have \(f''(m)\asymp(XD)^{-1/2}\) and \(f''(m)>0\) on the block.

We apply Lemma~\ref{lem:lattice} with \(K=2\),
\(\gamma_1,\gamma_2\asymp(XD)^{-1/2}\) and \(\delta=C_1 e_D\)
on intervals of length at most \(H=c_0(XD)^{1/6}\) covering the
block. For small fixed \(c_0>0\) and large \(X\), we have
\(H\ge1\) and the determinant condition holds since
\[
 H^3\gamma_2=O(c_0^3),\qquad
 H\delta=O(c_0 X^{2/3}D^{-4/3}),\qquad D\gtrsim X^{2/3}.
\]
Each interval contains \(O(1+(\delta/\gamma_1)^{1/2})=
O(1+\sqrt{X/D})\) possible orders. The bound per block is
\[
 O\bigl((1+D/H)(1+\sqrt{X/D})\bigr)
 =O\bigl(1+\sqrt{X/D}+X^{-1/6}D^{5/6}+X^{1/3}D^{1/3}\bigr).
\]
Summing over \(D\) increasing by factors of two from \(X^{2/3}/2\)
up to \(s\asymp X\) gives \(O(\log X+X^{1/6}+X^{2/3})=O(X^{2/3})\).
\end{proof}

\Needspace{5\baselineskip}
\begin{lemma}\label{lem:resonance-count}
Among the pairs in Lemma~\ref{lem:matched-grid}, the number for which
\eqref{eq:regular} fails at \(r\) or \(R\) is \(O(I^2+N^{5/3})=o(IN)\).
\end{lemma}
\begin{proof}
Lemma~\ref{lem:matched-grid} gives \eqref{eq:regular} at \(s=r,R\)
for \(n=0,1\). For \(n\ge s\), \(n>0\), the radial equation gives
\[
 (\varrho^{d-1} b_n')'=\varrho^{d-3}\bigl(n(n+p)-\varrho^2\bigr)b_n .
\]
Both \(b_n,b_n'\) are positive near zero. As long as \(b_n>0\)
and \(\varrho\le s\), the right side is nonnegative, so \(b_n'\)
cannot first vanish while \(b_n\) is positive. Nor can \(b_n\)
first vanish while it is increasing. Hence \(b_n(s),\mu_n(s)>0\).

For \(1\le n\le s+1\) take \(m=n\) in \eqref{eq:adjacent}.
At a zero of \(\mathsf a_s\), \(|\mathsf b_s|=1\), so
\(|\partial_s\mathsf a_s|=1\). At a zero of \(\mu_n(s)\) we have
\(d_n(s)=-(n+p)/\lambda\). Substitution into \eqref{eq:ric} gives
\[
 \frac{d_n'(s)}{s}
 =-1+\frac{n(n+p)+p(n+p)/\lambda-(n+p)^2/\lambda^2}{s^2}
 \le -\min(1,\lambda^{-2})+O(s^{-1}),
\]
and \(|\mathsf a_s|\ge c>0\) because \(E_s^*=0\) in
\eqref{eq:adjacent}. Differentiating \(E_s^*=\mathsf a_s\mu_n(s)/s\)
at this zero gives \(\partial_s E_s^*=\lambda\mathsf a_s d_n'(s)/s\).
Thus the derivative of each of \(\mathsf a_s,E_s^*\) is bounded
away from zero at its own zeros. Differentiating the normalized
system in the proof of Lemma~\ref{lem:count} bounds both second derivatives
uniformly. Rolle's theorem therefore separates consecutive zeros
of the same function by a fixed positive distance.

By Lemma~\ref{lem:grid-spacing}, \(r\) decreases by \(O(\Delta_*)=o(I^{-1})\)
along each row and \(R\) by \(O(N^{-1})\) along each column.
For each order and each condition, strict monotonicity and zero
spacing therefore exclude at most one entry per row at \(r\), or
per column at \(R\). At \(r\) we count all \(O(I)\) possible orders
in each of \(O(I)\) rows. At \(R\) we apply Lemma~\ref{lem:count}
to the interval covered by each column, leaving only \(O(N^{2/3})\)
possible orders in each of \(O(N)\) columns. These counts give
\(O(I^2)\) exclusions at \(r\) and \(O(N^{5/3})\) at \(R\).
Their sum is \(o(IN)\) since \(I=N^{7/10}\).
\end{proof}

\subsection{Low and intermediate angular orders}\label{sec:blocks}
We test each nonresonant pair at orders \(m\ge2\). For
\(\lambda\ne1\) the matrix in \eqref{eq:matrix} is singular
exactly when \(T_m=0\). For \(\lambda=1\)
we need a uniform bound on the quotients in \eqref{eq:unitbound}.

Suppose first that \(\lambda=1\). Recall that
\[
 \gamma_n=\frac{\mathcal B_n(r)}{\mathcal B_n(R)}
 =\rho\frac{\mu_n(R)}{\mu_n(r)}.
\]
For \(n=m-1\ge1\), let
\[
 \Xi_n(s)\coloneqq \frac{\mu_n(s)}{\mu_{n+1}(s)}
 =\frac{b_{n-1}(s)b_{n+1}(s)}{b_n(s)^2}
 =\frac{\mathsf a_s D_s^*}{\mathsf b_s^2}.
\]
Indeed, \(\mu_n(s)=s b_{n-1}(s)/b_n(s)\), and \(D_s^*\) in
\eqref{eq:adjacent} is \(b_{m-2}(s)\) divided by the same norm
as \(\mathsf a_s,\mathsf b_s\). To ensure the strict bound on the
supremum in \eqref{eq:unitbound}, we discard every pair for which
\begin{equation}\label{eq:unit-test}
 \left|\frac{\rho\gamma_m}{\gamma_{m-1}}\right|
 =\rho\left|\frac{\Xi_{m-1}(r)}{\Xi_{m-1}(R)}\right|
 \ge\frac{\beta_*}{2}.
\end{equation}
The factor \(1/2\) leaves a uniform gap below \(\beta_*\).
Put \(\mathcal U=|\mathsf b_r|\) and
\(\mathcal V=\min\{|\mathsf a_R|,|D_R^*|\}\). Since
\(\mathcal V^2\le|\mathsf a_R D_R^*|\), \eqref{eq:unit-test} implies
\[
 \mathcal U^2\mathcal V^2
 \le\frac{2\rho}{\beta_*}|\mathsf a_r D_r^*|\,|\mathsf b_R|^2 .
\]
For \(2\le m\le C_0 I\) we have \(|D_r^*|=O(1)\) by
\eqref{eq:adjacent}, so \eqref{eq:unit-scale} gives
\begin{equation}\label{eq:unit-product}
 \mathcal U\mathcal V\lesssim\sqrt{\rho/\beta_*}
 =\rho^{d/2}L_*=o(\Delta_*/N).
\end{equation}

For \(\lambda\ne1\) we write \(T_m=0\) in two forms. We use
Bessel ratios for fixed orders and for \(m>s+1\), where
\(b_m(s),b_{m-1}(s)>0\). Near Bessel zeros we use the unit vector
in \eqref{eq:adjacent} to avoid dividing by small values.
The following definitions also apply when \(\lambda=1\). Set
\[
 \delta_n(s)=n-d_n(s),\qquad
 \Theta_s=\frac{(d-1)+\zeta_s}{d},\qquad
 \mathscr L_s=\frac{\lambda s^2(1-\zeta_s)}{d},
\]
and define the two numerators
\begin{equation}\label{eq:numerators}
 N_s^*=\alpha_s-\eta d_m(s)\;(m\ge0),\qquad
 H_s^*=\mathscr L_s+\eta(m-1)-\eta\Theta_s\delta_{m-1}(s)\;(m\ge2).
\end{equation}
By \eqref{eq:static-resp}, \(\lambda s^2 F_s=\alpha_s Y_{0s}\)
and \(Y_{1s}/X_s=-(z_s+(d-1))\).
For \(G_{-,m-1}(s)\), write \(d_{m-1}=m-1-\delta_{m-1}\) and use
\[
 (z_s+(d-1))(1-\zeta_s)/d=\Theta_s,\qquad
 (z_s+d)(1-\zeta_s)/d=1 .
\]
Equation~\eqref{eq:G} becomes
\[
 G_{0,m}(s)=\frac{Y_{0s}N_s^*}{s\mu_m(s)},\qquad
 G_{-,m-1}(s)=\frac{d X_s H_s^*}{s(1-\zeta_s)\mu_{m-1}(s)}.
\]
At \(s=r,R\), \eqref{eq:regular} gives
\(\mu_m(s)\mu_{m-1}(s)\ne0\), and \(M>R^d\) gives \(1-\zeta_s>0\).
Using \(X_s/(1-\zeta_s)=-M/s^{d-1}\) and
\(Y_{0r}/Y_{0R}=\rho^{-p}\), we see that \(T_m=0\) is equivalent to
\begin{equation}\label{eq:bad}
 N_R^* H_r^* \mu_m(r)\mu_{m-1}(R)
 =\rho^2 N_r^* H_R^* \mu_m(R)\mu_{m-1}(r).
\end{equation}
To remove the Bessel denominators, use \eqref{eq:rad} in the form
\(d_m\mathsf a_s=s\mathsf b_s-(m+p)\mathsf a_s\) and
\(\delta_{m-1}\mathsf b_s=s\mathsf a_s\). This gives the linear forms
\[
\begin{aligned}
 A_s^*&\coloneqq \mathsf a_s N_s^*=\bigl(\alpha_s+\eta(m+p)\bigr)\mathsf a_s-\eta s\mathsf b_s,\\
 B_s^*&\coloneqq \mathsf b_s H_s^*=\bigl(\mathscr L_s+\eta(m-1)\bigr)\mathsf b_s-\eta\Theta_s s\mathsf a_s .
\end{aligned}
\]
Multiplication of \eqref{eq:bad} by \(\mathsf a_r \mathsf b_r \mathsf a_R \mathsf b_R/(rR)\) now gives
\begin{equation}\label{eq:clear}
 A_R^* B_r^* E_r^* D_R^*=\rho^2 A_r^* B_R^* E_R^* D_r^*.
\end{equation}
The two quotients used here are
\[
 \begin{array}{c|cc}
  &\text{numerator}&\text{denominator}\\ \hline
  G_{0,m}(s)/Y_{0s}& A_s^*=\mathsf a_s N_s^*&s^2 E_s^*=s \mathsf a_s\mu_m(s)\\
  (1-\zeta_s)G_{-,m-1}(s)/(d X_s)& B_s^*=\mathsf b_s H_s^*&s^2 D_s^*=s \mathsf b_s\mu_{m-1}(s)
 \end{array}.
\]

\Needspace{13\baselineskip}
At fixed orders the Bessel recurrences give more precise estimates
that also settle the conditions on the lowest modes.

\begin{lemma}\label{lem:fixed-orders}
Fix an integer \(m_*>2\). For all sufficiently large \(N\), every
nonresonant pair in the array satisfies \eqref{eq:distinct-shapes}
and \(G_{0,0}(r)\ne0\). For each \(2\le m<m_*\) we have
\[
 \begin{cases}
 T_m\ne0,&\lambda\ne1,\\[3pt]
 \displaystyle\left|\frac{\rho\gamma_m}{\gamma_{m-1}}\right|
 <\frac{\beta_*}{2},&\lambda=1.
 \end{cases}
\]
If \(\lambda\ne1\), then \eqref{eq:initial} and \eqref{eq:low} also hold.
\end{lemma}
\begin{proof}
Set \(a_j^-=j(j+p)/2\) and \(a_j^+=(j-1)(j+1+p)/2\).
Starting with \(b_0(r)/b_1(r)=-\alpha_r/r\) and
\(b_1(R)/b_0(R)=-\vartheta_R/R\), apply
\(b_{j+1}=(2j+p)b_j/s-b_{j-1}\) twice at each step. Since
\(a_{j+2}^\pm-a_j^\pm=2(j+1)+p\), induction gives, for fixed \(h\ge0\),
\[
 \begin{aligned}
 \frac{b_{2h+1}(r)}{b_1(r)}&=(-1)^h(1+O(r^{-2})),&
 \frac{b_{2h}(r)}{b_1(r)}&=(-1)^{h+1}\frac{a_{2h}^-+\alpha_r+O(r^{-2})}{r},\\
 \frac{b_{2h}(R)}{b_0(R)}&=(-1)^h(1+O(R^{-2})),&
 \frac{b_{2h+1}(R)}{b_0(R)}&=(-1)^h\frac{a_{2h+1}^+-\vartheta_R+O(R^{-2})}{R}.
 \end{aligned}
\]

For \(h\ge1\), \(a_{2h}^-+\alpha_r\ge d+\alpha_r>0\) for large \(N\)
since \(\alpha_r\to-\eta (d-1)/\lambda>-(d-1)\).

For \(\lambda=1\) we compare \(\mathcal U\mathcal V\) with
\(\Delta_*/N\) in \eqref{eq:unit-product}. Both factors tend to
one for even \(m\), whereas for odd \(m\ge3\) we have
\(\mathcal U\asymp I^{-1}\) and \(|\mathsf a_R|\asymp N^{-1}\).
The other outer factor \(|D_R^*|\) is comparable to \(N^{-1}\)
for odd \(m\ge5\). At \(m=3\) its numerator is \(b_1(R)\), and
our choice \(b_1(R)/b_0(R)=-\vartheta_R/R\) gives the smaller
value \(|D_R^*|\asymp\vartheta_R/N\). Even in this case,
\[
 \frac{\mathcal U\mathcal V}{\Delta_*/N}
 \gtrsim\frac{\vartheta_R}{I\Delta_*}
 \asymp\frac{1}{\rho^2\mathcal L_N}\longrightarrow\infty .
\]
Thus \eqref{eq:unit-product} rules out \eqref{eq:unit-test} at
all these orders for large \(N\).

Now suppose \(\lambda\ne1\). For fixed even \(m\ge2\), the ratios give
\(d_m(r)\asymp r^2\), \(d_{m-1}(r)=O(1)\), \(d_m(R)=O(1)\)
and \(|d_{m-1}(R)|\gtrsim R^2\), including
\(d_1(R)=-\alpha_R-(d-1)\). Since
\(\mathscr L_R=\lambda R^2/(z_R+d)=O(\vartheta_R)\), we have
\[
 N_R^*\sim\alpha_R,\quad H_r^*\sim\lambda r^2/d,\quad
 N_r^*=O(r^2),\quad H_R^*=O(1+|d_{m-1}(R)|).
\]
In \eqref{eq:bad} the left side has magnitude comparable to
\(\alpha_R r^4|d_{m-1}(R)|\), since \(|\mu_m(r)|\asymp r^2\) and
\(|\mu_{m-1}(R)|\asymp |d_{m-1}(R)|\). The right side is
\(O(\rho^2 r^2 |d_{m-1}(R)|)\). Dividing the right side by the
left gives \(O(\rho^2/(\alpha_R r^2))\to0\), so equality is impossible.

For fixed odd \(m\ge3\), write \(a^-=a_{m-1}^-\),
\(a^+=a_m^+=a^-+m-1\) and
\(\alpha_\infty=-\eta(d-1)/\lambda\). Substituting the Bessel
ratios into \eqref{eq:rad} gives
\begin{align*}
 d_m(r)&=-a^--\alpha_r-m-p+O(I^{-2}),&
 d_{m-1}(r)&\sim\frac{r^2}{a^-+\alpha_\infty},\\
 d_m(R)&\sim\frac{R^2}{a^+},&
 d_{m-1}(R)&=m-1-a^++\vartheta_R+O(N^{-2}),
\end{align*}
and hence
\begin{gather*}
 \mu_m(r)=m-1-\lambda a^+-z_r+O(I^{-2}),\\
 \mu_{m-1}(R)=m-1+p-\lambda a^-+\lambda\vartheta_R+O(N^{-2}),\\
 N_r^*\sim\eta a^+,\qquad
 N_R^*\sim\alpha_R,\qquad
 H_R^*\sim-\eta a^-,\\
 \frac{H_r^*}{r^2}\longrightarrow\frac{\lambda}{d}+\frac{\eta (d-1)}{d(a^-+\alpha_\infty)}
 =\frac{\lambda a^-}{d(a^-+\alpha_\infty)}\ne0.
\end{gather*}
Using \(\mu_m(R)\sim\lambda R^2/a^+\) and
\(\mu_{m-1}(r)\sim\lambda r^2/(a^-+\alpha_\infty)\), we find that
the right side of \eqref{eq:bad} divided by the left is asymptotic to
\[
 \frac{\rho^2}{\mu_m(r)\mu_{m-1}(R)}\cdot
 \frac{(\eta a^+)(-\eta a^-)(\lambda R^2/a^+)\bigl(\lambda r^2/(a^-+\alpha_\infty)\bigr)}
      {(R^2/\vartheta_R)\bigl(\lambda a^- r^2/[d(a^-+\alpha_\infty)]\bigr)}
 =-\frac{d\lambda\eta^2\rho^2\vartheta_R}{\mu_m(r)\mu_{m-1}(R)}.
\]
The constant terms of \(\mu_m(r)\) and \(\mu_{m-1}(R)\) vanish
at the distinct values \(\lambda=2/(m+1+p)\) and
\(\lambda=2/(m-1)\), respectively. For all other values of \(\lambda\)
the ratio is \(O(\rho^2\vartheta_R)\to0\).

If \(\lambda=2/(m-1)\), then \(\mu_{m-1}(R)\sim\lambda\vartheta_R\)
while \(\mu_m(r)\) stays bounded away from zero, so the ratio is
\(O(\rho^2)\to0\).

If \(\lambda=2/(m+1+p)\), then \(I^{-2}=o(\rho^d)\) and
\(z_r\sim d\rho^d\) give \(\mu_m(r)\sim-d\rho^d\). For \(d=2\),
the ratio is \(O(\vartheta_R)=O((\log N)^{-1})\to0\). For \(d=3\),
\(\vartheta_R\sim\rho/\lambda\), \(\eta=-m/(m+2)\) and
\[
 \mu_{m-1}(R)\longrightarrow m-\frac{2}{m+2}\frac{m(m-1)}2
 =\frac{3m}{m+2}.
\]
The ratio tends to \(\eta^2(m+2)/(3m)=m/[3(m+2)]<1\).
Thus for large \(N\) no nonresonant pair satisfies \eqref{eq:bad}
at any \(2\le m<m_*\).

We next verify \eqref{eq:initial} and \eqref{eq:low} for
\(\lambda\ne1\). By the flux conditions,
\(Y_{0s}=\lambda d_0(s)F_s\) and \(Y_{1s}=\lambda d_1(s)X_s\).
Substituting in \eqref{eq:G} gives
\[
 G_{0,0}(s)=\frac{\lambda F_s^2}{s}(s^2-\eta d_0(s)^2),\qquad
 G_{+,1}(s)=\frac{d}{z_s^2}
 [\lambda s^2-\eta(\lambda d_1(s)^2+(d-1))] .
\]
At \(r\), \(|d_0(r)|=|r^2/\alpha_r|\asymp r^2\),
\(F_r\sim1/(\lambda d_0(r))\) and \(d_1(r)=O(1)\).
At \(R\), \(d_0(R)=\vartheta_R=o(1)\) and
\(d_1(R)=-\alpha_R-(d-1)\), so \(z_R\sim\lambda\alpha_R\).
It follows that
\begin{equation}\label{eq:first-orders}
 \begin{aligned}
 G_{0,0}(r)&\sim-\frac{\eta}{\lambda r},&
 G_{0,0}(R)&\sim\lambda R F_R^2\asymp R\mathcal L_N^2,\\
 G_{+,1}(r)&\sim\frac{\lambda d r^2}{z_r^2},&
 G_{+,1}(R)&=O(1).
 \end{aligned}
\end{equation}
Here \(F_R=(p+\lambda\vartheta_R)^{-1}\sim\log(R/r)\) for \(d=2\) and \(F_R\to1\) for \(d=3\). In particular \(G_{0,0}(r)\ne0\),
\(G_{0,0}(R)\ne0\), and \(G_{+,1}(r)G_{0,0}(R)\) dominates
\(\rho^{-1}G_{+,1}(R)G_{0,0}(r)\), proving \eqref{eq:low}.

We already know \(G_{0,1}(R)\ne0\). To verify the two remaining
conditions in \eqref{eq:initial} and compare the shapes, we use
\eqref{eq:rad} at degree two to obtain \(d_2(s)=s^2/(d+\alpha_s)-d\).
Thus \(d_2(r)\asymp r^2\), \(d_2(R)\to-d\) and
\(\mu_2(R)\to-d\eta\ne0\). Since \(Y_{0r}\to1\), \eqref{eq:G} gives
\[
 G_{0,2}(r)\sim-\frac{\eta}{\lambda r},\qquad
 G_{0,2}(R)\sim-\frac{\lambda R F_R}{d\eta}.
\]
This proves \eqref{eq:initial} and \eqref{eq:distinct-shapes}.
For \(\lambda=1\), Lemma~\ref{lem:grid-spacing} gives
\(G_{0,0}(r)>0\), and \eqref{eq:distinct-shapes} follows from
\eqref{eq:ratios} and \eqref{eq:unit-scale}, since
\[
 \rho^{p+3}\frac{G_{0,2}(r)}{G_{0,2}(R)}
 =\rho^{p+3}L_*\gamma_2=\rho^d L_*^2\longrightarrow0.
\]
\end{proof}

For orders \(m\) that grow with \(N\), we count in each column
the rows where one of two outer factors is small. This estimate
also applies in Section~\ref{sec:large}.
For \(2\le m\le R+2\) define
\begin{equation}\label{eq:slopes}
 \kappa_1\coloneqq \frac{\eta R}{\alpha_R+\eta(m+p)}=O(\vartheta_R/N),\qquad
 \kappa_2\coloneqq \frac{(1+\lambda)(m-1)+p}{\lambda R}\asymp\frac mN .
\end{equation}
For \(k=1,2\) put \(\mathcal V_k=|\mathsf a_R-\kappa_k\mathsf b_R|\).
Then
\[
 |A_R^*|=(\alpha_R+\eta(m+p))\mathcal V_1,\qquad
 |D_R^*|=\lambda\mathcal V_2 .
\]
When \(\lambda=1\), \(\mathcal V_1=|\mathsf a_R|\).

\Needspace{6\baselineskip}
\begin{lemma}\label{lem:column-count}
Fix \(C>0\). Uniformly in the column \(j\), the integer \(m\ge2\),
\(k\in\{1,2\}\) and \(0<\delta\le C/N\), we have
\begin{equation}\label{eq:column-count}
 \#\{\ell:m\le R+2,\ \mathcal V_k\le\delta\}
 \ \lesssim\ 1+\frac{\delta IN\mathcal L_N^2}{(I/N)^p}.
\end{equation}
\end{lemma}
\begin{proof}
If the set in \eqref{eq:column-count} is nonempty, boundedness of
\(\kappa_k\) and
\(\mathsf a_R^2+\mathsf b_R^2=1\) give \(|\mathsf b_R|\ge c>0\)
at one such point. Since \(R-S_j=O(N^{-1})\) and \(m/R\le1+o(1)\),
the derivative bound in the proof of Lemma~\ref{lem:count} gives
\(|\mathsf b_R|\ge c/2\) throughout the column. The slope
\(\kappa_1\) is \(O(N^{-1})\) and \(\kappa_2\) varies by \(O(N^{-2})\).
Hence \(w=\mathsf a_R/\mathsf b_R\) satisfies \(w-\kappa_k=O(N^{-1})\)
throughout. By \eqref{eq:ric},
\[
 \frac{\dd w}{\dd R}=1-\frac{2m+p-1}{R}w+w^2 .
\]
For \(k=1\), \(\dd w/\dd R=1+o(1)\). Along this column
\(\vartheta_R=d_0(R)\) exactly, so
\(\dd\vartheta_R/\dd R=-R-(p\vartheta_R+\vartheta_R^2)/R\).
Differentiating
\(\kappa_1=(\eta\vartheta_R/R)(1+\eta(m+p)\vartheta_R/R^2)^{-1}\)
gives \(\dd\kappa_1/\dd R=-\eta+o(1)\). For \(k=2\) use
\(\dd\kappa_2/\dd R=-\kappa_2/R\). We obtain
\[
 \frac{\dd}{\dd R}(w-\kappa_k)=
 \begin{cases}
 \lambda+o(1),&k=1,\\
 1+(\lambda^{-2}-1)(m/R)^2+o(1),&k=2 .
 \end{cases}
\]
Both derivatives are bounded below by a positive constant, so the
possible radii lie in an interval of length \(O(\delta)\).
The spacing \(\asymp\rho^p/(IN\mathcal L_N^2)\) from Lemma~\ref{lem:grid-spacing}
then gives \eqref{eq:column-count}.
\end{proof}

\Needspace{5\baselineskip}
\begin{lemma}\label{lem:inner-count}
Fix \(C_0>4\). For any sufficiently large fixed integer \(m_*\),
the number of nonresonant pairs excluded at some
\(m_*\le m\le C_0 I\) is at most
\[
 \frac{CIN}{m_*-1}+o(IN),
\]
where \(C\) depends only on \(d,\lambda\). We exclude a pair when
\eqref{eq:unit-test} holds for \(\lambda=1\), or when
\eqref{eq:clear} holds for \(\lambda\ne1\).
\end{lemma}
\begin{proof}
We first show that either exclusion condition forces the product
of an inner and an outer factor to be small, as in \eqref{eq:unit-product}.
We estimate the inner factor along each row and use the oscillation
of the outer Bessel functions to restrict the possible columns.
Lemma~\ref{lem:column-count} then bounds the number of rows in
each such column when the outer factor is sufficiently small.

For \(m\le4I\) all constants below are independent of \(C_0\) and
\(m_*\). For \(4I<m\le C_0I\) they may depend on \(C_0\).

Suppose \(\lambda\ne1\). Put
\[
 \mathcal U=\min\left\{\frac{|B_r^*|}{\mathscr L_r+\eta(m-1)},\ |E_r^*|\right\},\qquad
 \mathcal V=\min\left\{\frac{|A_R^*|}{\alpha_R+\eta(m+p)},\ |D_R^*|\right\},
\]
where \(\mathscr L_r+\eta(m-1)\asymp I^2\) and
\(\alpha_R+\eta(m+p)\sim\alpha_R>0\). In particular
\(\mathcal V=\min\{\mathcal V_1,\lambda\mathcal V_2\}\).
The two inner forms are
\(\mathsf b_r-\kappa_0\mathsf a_r\) and
\(\lambda(\mathsf b_r-\eta(m+p)\mathsf a_r/(\lambda r))\), with
\[
 \kappa_0\coloneqq \frac{\eta\Theta_r r}{\mathscr L_r+\eta(m-1)}=O(I^{-1}).
\]
The slopes differ by at least \(c m/I\) for large \(m_*\), since
\(m=o(I^2)\) and the second slope has magnitude \(\asymp m/I\).
For \(a^2+b^2=1\) and slopes \(\kappa,\widetilde\kappa\), write
\(B=\max(|b-\kappa a|,|b-\widetilde\kappa a|)\). Then
\[
 2B\ge |\kappa-\widetilde\kappa|\,|a|,\qquad |b|\le B+|\kappa|\,|a|.
\]
Taking \(a=\mathsf a_r,\ b=\mathsf b_r,\ \kappa=\kappa_0\) and
\(\widetilde\kappa=\eta(m+p)/(\lambda r)\) gives
\(B\gtrsim (m/I)|a|+|b|\gtrsim m/I+|b|\), since \(m/I\) is bounded.
Thus the larger of the two absolute values defining \(\mathcal U\)
is at least \(c(|\mathsf b_r|+m/I)\). For the outer forms,
\eqref{eq:slopes} gives \(|\kappa_1-\kappa_2|\gtrsim m/N\).
Interchanging \(a,b\) in the same argument gives a lower bound
\(c(|\mathsf a_R|+m/N)\) for the larger of the two absolute values
defining \(\mathcal V\).

Combining these bounds with the definitions of \(\mathcal U\)
and \(\mathcal V\) and restoring the denominators gives
\[
 |A_R^* B_r^* E_r^* D_R^*|
 \gtrsim I^2\alpha_R\,\mathcal U\mathcal V
  (|\mathsf b_r|+m/I)(|\mathsf a_R|+m/N).
\]
On the right of \eqref{eq:clear} we have
\[
 |A_r^*|\lesssim I(|\mathsf b_r|+m/I),\qquad
 |B_R^*|\lesssim N(|\mathsf a_R|+m/N),\qquad
 |E_R^*|+|D_r^*|\lesssim1 .
\]
Dividing out the two common positive factors gives
\[
 \mathcal U\mathcal V\lesssim\frac{\rho^2 IN}{I^2\alpha_R}
 \lesssim\frac{\rho^{1+p}}{N^2}.
\]
For \(\lambda=1\) the same definitions give \(\mathcal U=|\mathsf b_r|\)
and \(\mathcal V=\min\{|\mathsf a_R|,|D_R^*|\}\), so we can apply
\eqref{eq:unit-product} directly. Thus for every \(\lambda>0\), each
nonresonant pair excluded at order \(m\) in this range satisfies
\begin{equation}\label{eq:uv}
 \mathcal U\mathcal V\le C\Delta_*/N .
\end{equation}

On a fixed row \(x=x_\ell\) we count the columns where \(\mathcal U\)
is small for a given order, and the orders for which this can occur
anywhere in the row. We claim that
\begin{equation}\label{eq:row-count}
\begin{aligned}
 \#\{j:\mathcal U\le\delta\}&\lesssim 1+N\delta/\Delta_*
 &&(0<\delta\le I^{-1},\ \text{fixed }m),\\
 \#\{m_*\le m\le C_0 I:\min_j\mathcal U\le I^{-1}\}
 &\lesssim I^{2/3}.
\end{aligned}
\end{equation}

Suppose one inner form has modulus at most \(I^{-1}\).
Its bounded slope implies \(|\mathsf a_r|\ge c>0\).
If \(m>r+1\), positivity of \(b_m,b_m'\) on \((0,r]\)
and \eqref{eq:rad} give
\[
 \frac{\mathsf b_r}{\mathsf a_r}=\frac{d_m(r)+m+p}{r}>1,\qquad
 \frac{|E_r^*|}{|\mathsf a_r|}=\frac{\lambda d_m(r)+m+p}{r}>1.
\]
Since \(\kappa_0=O(I^{-1})\), neither form could be that small.
Thus \(m\le r+1\).

As \(r\) varies by \(O(\Delta_*)\) in the row, the derivative bound
in the proof of Lemma~\ref{lem:count} gives \(|\mathsf a_r|\ge c/2\) throughout.
Thus \(w=\mathsf b_r/\mathsf a_r\) varies by \(O(\Delta_*)\).
The first slope is \(O(I^{-1})\) and the second varies by
\(O(\Delta_*/I)\), so \(w\) stays within \(O(I^{-1})\) of the
slope of the small form throughout the row.

By the radial recurrences,
\[
 \partial_r w=-1+(2m+p-1)w/r-w^2,\qquad
 \partial_y w=(\partial_r w)\partial_y r .
\]
If \(w=\eta(m+p)/(\lambda r)+O(I^{-1})\), then
\[
 \partial_r w=-1+(1-\lambda^{-2})(m/r)^2+o(1)
 \le-\min(1,\lambda^{-2})+o(1).
\]
Since \(\partial_y r<0\) has magnitude \(\asymp\Delta_*\) and
the slope has \(y\)-derivative \(O(\Delta_*/I)\), the derivative
of the difference is positive and \(\asymp\Delta_*\).

If \(w=\kappa_0+O(I^{-1})\), then \(\partial_r w=-1+o(1)\), but
we must also differentiate \(\kappa_0\). We have
\[
 \kappa_0=\frac{\eta((d-1)+\zeta_r)}{\lambda r(1-\zeta_r)+d\eta(m-1)/r},\qquad
 \partial_y\kappa_0=\frac{\eta d}{\lambda r}\,\partial_y\zeta_r+o(\Delta_*).
\]
Since \(\partial_y r=\frac{d}{\lambda r}\partial_y\zeta_r+o(\Delta_*)\)
by \eqref{eq:alpha} and \eqref{eq:offset}, we obtain
\[
 \partial_y(w-\kappa_0)
 =-(1+\eta)\frac{d}{\lambda r}\partial_y\zeta_r+o(\Delta_*)
 =-\frac d r\partial_y\zeta_r+o(\Delta_*)\asymp\Delta_* ,
\]
where \(\partial_y\zeta_r\sim-d\rho^d/y\).

For each form a bound of \(\delta\) on its modulus thus restricts
\(y\) to an interval of length \(O(\delta/\Delta_*)\).
There are at most two such intervals, and only one for \(\lambda=1\).
Since consecutive \(y_j\) are \(\asymp N^{-1}\) apart, this proves
the first bound in \eqref{eq:row-count}.

For the second bound use \(\kappa_0=O(I^{-1})\) and
\(r-s_\ell=O(I^{-1})\). If \(\mathcal U\le I^{-1}\) at any entry,
then \(m\le s_\ell+2\) and the radial derivative bounds give
\[
 |\mathsf b_{s_\ell}|\lesssim I^{-1}\quad\text{or}\quad
 |E_{s_\ell}^*|\lesssim I^{-1}.
\]
Lemma~\ref{lem:count} at \(s=s_\ell\) with \(c=2\) gives the
claimed \(O(I^{2/3})\) orders.

To complement these row estimates, we fix \(m\) and count the
columns containing at least one entry where
\(\mathcal V=\min\{\mathcal V_1,\lambda\mathcal V_2\}\) is small.
For this count we need a phase that depends on the column but
is independent of the row. We therefore evaluate \eqref{eq:osc}
at \(R\) and replace \(R\) in its leading term by
\(S_j^0=\pi(j+\sigma_1)\).
Since \(m\le C_0 I=o(N)\), the error in \eqref{eq:osc} is \(O(N^{-1})\).
The replacement costs another \(O(N^{-1})\), since
\(R-S_j^0=O(N^{-1})\) and \(|\Phi'|\le1\).
To the same accuracy we replace \(\kappa_1\) by zero and evaluate
\(\kappa_2\) at \(S_j^0\). For \(s=S_j^0\) and either resulting slope
\(\kappa\), multiply \(\mathsf a_R-\kappa\mathsf b_R\) by the norm of the
vector on the left of \eqref{eq:osc} at \(R\). The leading term is
\[
 (1-\kappa\nu_*/s)\cos\Phi(s)+\kappa\sqrt{Q(s)}\sin\Phi(s).
\]
Its amplitude and the norm of the scaled Bessel pair are bounded
above and below by positive constants, since \(m/N=o(1)\).
The expression is a positive multiple of \(\cos(\Phi(s)-\psi(s))\),
where
\[
 \psi(s)=\arctan\frac{\kappa\sqrt{Q(s)}}{1-\kappa\nu_*/s}
 =O(m/N).
\]
Set \(\tau_m=-(m+1)/2\). For each of the two slopes, define the phase for real \(j\) by
\begin{equation}\label{eq:phasegrid}
 f_m(j)\coloneqq \frac{\Phi(S_j^0)-\psi(S_j^0)}{\pi}-\frac12-j
 =\tau_m+\frac{\nu_*^2}{2\pi^2(j+\sigma_1)}+O\!\left(\frac{m^4}{N^3}+\frac{m}{N}\right).
\end{equation}
The shift by \(1/2\) places the cosine zeros at integers.
Subtracting \(j\) removes the linear term and preserves the distance
to \(\Z\) at integer \(j\).

Substituting \(\Phi(s)=s-\nu_*\pi/2-\pi/4+\nu_*^2/(2s)+O(\nu_*^4/s^3)\)
in \(f_m\) gives the expansion in \eqref{eq:phasegrid} since
\(\sigma_1-\nu_*/2-1/4-1/2=\tau_m\).
Taylor expansion in \(\nu_*/s\) and the formula for \(\psi\)
give the same error bound after one derivative in \(j/N\).
For the slope giving the minimum in \(\mathcal V\), we conclude that
\begin{equation}\label{eq:phase-distance}
 \operatorname{dist}(f_m(j),\Z)\le C(\mathcal V+N^{-1}).
\end{equation}
The same two functions \(f_m\) serve for every row.

First let \(m_*\le m\le c_4\sqrt N\) for a small fixed \(c_4>0\).
The term \(\nu_*^2/[2\pi^2(j+\sigma_1)]\) in \eqref{eq:phasegrid}
lies between \(c_5 m^2/N\) and \(1/8\). It dominates the error once
\(m_*\) is large, since the relative error is
\(O(m^2/N^2+1/m)\). For odd \(m\) the shift \(\tau_m\) is an
integer, so the distance of \(f_m(j)\) to \(\Z\) is bounded below
by a constant times \(m^2/N\). For even \(m\) the shift is a
half-integer, and the distance is bounded below by a positive
constant. Hence \(\operatorname{dist}(f_m(j),\Z)\gtrsim m^2/N\)
in both cases.
Thus \eqref{eq:phase-distance} gives \(\mathcal V\gtrsim m^2/N\)
after increasing the lower bound on \(m_*\) if needed.
For every pair excluded at this order, \eqref{eq:uv} now forces
\(\mathcal U\lesssim\Delta_*/m^2\). Summing \eqref{eq:row-count}
over orders and rows bounds the number of exclusions in this range by
\[
 C I\sum_{m=m_*}^{\lfloor c_4\sqrt N\rfloor}\left(1+\frac{N}{m^2}\right)
 \le C I\left(\sqrt N+\frac{N}{m_*-1}\right).
\]
Here \(c_4\sqrt N<4I\), so \(C\) is independent of \(C_0,m_*,N\).

Now let \(c_4\sqrt N<m\le C_0I\). Write \(B_m=m^2/N\), so
\(c_4^2\le B_m\lesssim N^{2/5}\). For fixed \(m\), only
\(O(\sqrt N)\) columns can contain an entry with
\(\mathcal V\le C/\sqrt N\). Indeed, \eqref{eq:phase-distance} places
one of the two phases within \(O(N^{-1/2})\) of an integer.
Differentiating \eqref{eq:phasegrid} gives
\[
 f_m'(j)=-\frac{\nu_*^2}{2\pi^2(j+\sigma_1)^2}
 \left(1+O(m^2/N^2+1/m)\right).
\]
Hence \(f_m\) decreases with \(|f_m'|\asymp B_m/N\) and varies by
\(O(B_m)\) over all columns. For each of the \(O(1+B_m)\) possible
integers, the derivative bound restricts \(j\) to an interval of
length \(O(\sqrt N/B_m)\). Since \(c_4^2\le B_m\lesssim N^{2/5}<\sqrt N\),
this gives \(O((1+B_m)(1+\sqrt N/B_m))=O(\sqrt N)\) columns in total.

We first count the pairs excluded at some order \(m\) for which \(\mathcal
U\le I^{-1}\). By \eqref{eq:row-count} there are \(O(I^{2/3})\) possible
orders per row. Fix a row and one such order. For each pair excluded at that
order in this row, \eqref{eq:uv} gives either
\(\mathcal U\le\Delta_*/\sqrt N\) or \(\mathcal V\le C/\sqrt N\). In the first case the row estimate
\eqref{eq:row-count} gives \(O(\sqrt N)\) columns, and in the second
the phase estimate just proved gives the same bound. The total is
\(O(I^{5/3}\sqrt N)=o(IN)\).

For a pair excluded at an order with \(\mathcal U>I^{-1}\), \eqref{eq:uv}
gives the stronger bound \(\mathcal V\lesssim I\Delta_*/N=(I/N)^d/N\).
For each of the \(O(\sqrt N)\) possible columns per order,
apply \eqref{eq:column-count} to the two outer forms. The number
of rows is \(O(1+I(I/N)^2\mathcal L_N^2)\), since \(d-p=2\).
Summing over all orders in this range gives
\[
 O\bigl(I\sqrt N(1+I^3N^{-2}\mathcal L_N^2)\bigr)=o(IN),
\]
as \(I^3N^{-2}=N^{1/10}\).
\end{proof}

\Needspace{13\baselineskip}
\subsection{Large angular orders}\label{sec:large}
For \(C_0I<m<R+2\), both tests reduce to the two outer forms of
Lemma~\ref{lem:column-count}. For \(m\ge R+2\), positivity at both
radii settles the case \(\lambda=1\), while for \(\lambda\ne1\)
we must locate the integer roots of \eqref{eq:bad}.

\begin{lemma}\label{lem:outer-count}
For fixed \(C_0>4\), the number of nonresonant pairs excluded at
some \(m>C_0I\) is \(o(IN)\). The exclusion conditions are
\eqref{eq:unit-test} for \(\lambda=1\) and \eqref{eq:bad} for
\(\lambda\ne1\).
\end{lemma}
\begin{proof}
We first consider \(C_0 I<m<R+2\).
Since \(C_0>4\) and \(r\le2I+o(1)\), both \(m-1\) and \(m\)
exceed \(r\). For \(n=m-1,m\), positivity of \(b_n,b_n'\)
and \(b_{n+1}\) at \(r\) gives
\(0\le d_n(r)=n-rb_{n+1}(r)/b_n(r)\le n\). Thus
\[
 n+p\le\mu_n(r)\le(1+\lambda)n+p,\qquad n=m-1,m.
\]
We show that either exclusion condition implies
\begin{equation*}
 \min(\mathcal V_1,\mathcal V_2)\le C\rho^p m/N^3.
\end{equation*}

When \(\lambda=1\), we have
\(\Xi_{m-1}(r)=\mu_{m-1}(r)/\mu_m(r)\le2\).
Thus \eqref{eq:unit-test} gives
\[
 |\mathsf a_R D_R^*|
 =|\Xi_{m-1}(R)|\,|\mathsf b_R|^2
 \le\frac{4\rho}{\beta_*}.
\]
Here \(\kappa_1=0\) and \(D_R^*=\kappa_2\mathsf b_R-\mathsf a_R\).
By \eqref{eq:unit-scale} in the proof of Lemma~\ref{lem:grid-spacing},
\[
 \min(|\mathsf a_R|,|D_R^*|)\le
 2\sqrt{\rho/\beta_*}\le C\Delta_*/N
 =C(I/N)^p I/N^3\le C'\rho^p m/N^3.
\]

For \(\lambda\ne1\), we have \(\mu_m(r),\mu_{m-1}(r)\asymp m\)
and \(|N_r^*|\lesssim m\), since \(\alpha_r=O(1)\). Also
\(H_r^*\sim\lambda r^2/d\asymp I^2\), since \(m=O(N)=o(I^2)\).
Using these estimates and multiplying \eqref{eq:bad} by
\(\mathsf a_R\mathsf b_R/R\) gives
\[
 |A_R^* D_R^*|\le C\rho^2\,\frac{m}{I^2}\,|B_R^* E_R^*|
 \le C'\,\frac{m}{N^2}\cdot N\Bigl(|\mathsf a_R|+\frac{m}{N}|\mathsf b_R|\Bigr).
\]
By \eqref{eq:slopes}, \(|A_R^*D_R^*|\asymp\alpha_R\mathcal V_1\mathcal V_2\).
Since \(|\kappa_1-\kappa_2|\gtrsim m/N\) and \(\kappa_1=O(N^{-1})\),
\[
 (m/N)|\mathsf b_R|\lesssim\mathcal V_1+\mathcal V_2,\qquad
 |\mathsf a_R|\le\mathcal V_1+|\kappa_1\mathsf b_R|.
\]
Dividing by \(\max(\mathcal V_1,\mathcal V_2)>0\) gives
\[
 \min(\mathcal V_1,\mathcal V_2)\le\frac{C m}{N\alpha_R}
 \le\frac{C'\rho^p m}{N^3}.
\]

For fixed \(j,m\), Lemma~\ref{lem:column-count} with
\(\delta=C(I/N)^p m/N^3\) therefore gives
\[
 O(1+ImN^{-2}\mathcal L_N^2)=O(1)
\]
possible rows in both cases. If \(\mathcal V_1\) is this small,
then \(|\mathsf a_R|\lesssim N^{-1}\) since \(\kappa_1=O(N^{-1})\),
whereas the same bound on \(\mathcal V_2\) gives
\(|D_R^*|\lesssim N^{-1}\). Since \(R\) varies by \(O(N^{-1})\)
along the column, Lemma~\ref{lem:count} with \(c=2\) leaves only
\(O(N^{2/3})\) possible orders per column, giving a total of
\(O(N^{5/3})=o(IN)\) exclusions.

It remains to consider \(m\ge R+2\). Since \(r<R<m-1\),
the positivity argument now applies at both radii. For \(\lambda=1\)
it gives
\(n+p\le\mu_n(s)\le2n+p\) at \(s=r,R\) for \(n=m-1,m\).
Since \(m\ge2\),
\[
 \left|\frac{\rho\gamma_m}{\gamma_{m-1}}\right|
 =\rho\,\frac{\mu_{m-1}(r)}{\mu_m(r)}
         \frac{\mu_m(R)}{\mu_{m-1}(R)}
 \le \rho\,\frac{(2m-2+p)(2m+p)}{(m+p)(m-1+p)}
 \le 4\rho<\frac{\beta_*}{2}
\]
for large \(N\). Thus \eqref{eq:unit-test} never holds in this range.

For the rest of the proof suppose \(\lambda\ne1\).
Since \(d_{n+1}(s)\ge0\), the recurrence \eqref{eq:rad} gives
\begin{equation}\label{eq:cf}
 0\le\delta_n(s)=\frac{s^2}{2n+p+2-\delta_{n+1}(s)}\le\frac{s^2}{n+p+1}
 \quad\bigl(s\in\{r,R\},\ n\ge m-1\bigr).
\end{equation}
For \(n=m-1,m\) we have
\(\mu_n(s)=(1+\lambda)n+p-\lambda\delta_n(s)\asymp m\).
Since \(|N_r^*|+|H_R^*|=O(m)\), \eqref{eq:bad} implies
\begin{equation}\label{eq:big}
\begin{gathered}
 |N_R^* H_r^*|\le C\rho^2 m^2,\\
 N_R^*=\alpha_R-\eta m+O(N^2/m),\qquad
 H_r^*=\mathscr L_r+\eta m+O(1+I^2/m),
\end{gathered}
\end{equation}
where \(I^2=o(N^2)\) and \(N^2=o(\alpha_R)\).
For \(R+2\le m\le C_1N\) with any fixed \(C_1\), we have
\(N_R^*\sim\alpha_R\) and \(H_r^*\sim\lambda r^2/d\asymp I^2\).
Their product exceeds the upper bound in \eqref{eq:big}, since
\(\rho^2m^2=O(I^2)\). Thus \(N/m\to0\) along every sequence of
solutions.

To count integer solutions of \eqref{eq:bad}, we follow a real
root as the radii vary and estimate how often it takes an integer
value. Extending the continued fraction in \eqref{eq:cf} to complex orders
and radii allows us to bound derivatives by Cauchy's estimates.
Let \(m_c>0\) satisfy \(N/m_c\to0\) and take
\(|m-m_c|\le m_c/4\), \(|s|\le3N\).
For \(n=m-1+j\), \(j=0,1,\ldots\), the maps
\[
 z\longmapsto\frac{s^2}{2n+p+2-z}
\]
send \(|z|\le 2|s|^2/m_c\) into itself for large \(N\), since
the denominator has modulus at least \(m_c\). Their Lipschitz
constants are at most \(9N^2/m_c^2<1/2\).
Truncating the fraction at depth \(k\) with terminal value zero
therefore gives a locally uniform limit as \(k\to\infty\), holomorphic
in \(m,s\). For the real radii and integer orders under consideration,
\eqref{eq:cf} puts the true tail in the same disk at every depth.
Replacing it by zero changes the initial ratio by at most
\(2^{-k}\,2s^2/m_c\). Thus the limit agrees with
\(\delta_n(s)=s b_{n+1}(s)/b_n(s)\) at these orders.
For real noninteger \(m\) we use this interpolation and set
\(d_n(s)=n-\delta_n(s)\) in \eqref{eq:bad}.

The signs in \eqref{eq:big} determine which factor can be small.
For \(0<\lambda<1\) the leading terms in \(H_r^*\) can cancel,
and we follow the root along a row \(x=x_\ell\).
For \(\lambda>1\) the possible cancellation is in \(N_R^*\),
and we follow the root along a column \(y=y_j\).
\begin{enumerate}
\item Let \(0<\lambda<1\). Then
\(N_R^*=\alpha_R+|\eta|m+O(N^2/m)\gtrsim\alpha_R+m\), so
\[
 \frac{|H_r^*|}{I^2+m}\lesssim
 \frac{\rho^2m^2}{(\alpha_R+m)(I^2+m)}=o(1).
\]
By \eqref{eq:big}, \(m\sim\mathscr L_r/|\eta|
\sim\lambda r^2/(d|\eta|)\asymp I^2\).
Near this value, at fixed \(x,y\), write \eqref{eq:bad} as
\begin{equation}\label{eq:root-small}
 \Psi(m;x,y)\coloneqq H_r^*-\rho^2\,\frac{N_r^* H_R^*}{N_R^*}\,
 \frac{\mu_m(R)\mu_{m-1}(r)}{\mu_m(r)\mu_{m-1}(R)}=0.
\end{equation}
Fix a small \(a>0\) and set \(m_\pm=(1\pm a)\lambda r^2/(d|\eta|)\).
All integer solutions lie between these endpoints for large \(N\).
On small complex disks of radius comparable to \(I^2\) about points
of this interval, the continued fraction gives
\(\delta_{m-1}(r)=O(1)\), \(|N_R^*|\asymp\alpha_R\) and
\(|\mu_n(s)|\asymp I^2\) for \(n=m,m-1\) and \(s=r,R\).
The second term of \(\Psi\) is \(O(\rho^2 I^4/\alpha_R)=o(I^2)\).
Cauchy's estimate gives \(\partial_m H_r^*=\eta+O(I^{-2})\)
and bounds the derivative of the second term by
\(O(\rho^2 I^2/\alpha_R)=o(1)\). Hence
\[
 \Psi(m_\pm;x,y)=\mp a\lambda r^2/d+o(I^2),\qquad
 \partial_m\Psi=\eta+o(1)<0 .
\]
There is a unique real zero \(\widetilde m(x,y)\) between the endpoints.
Along a fixed row \(x=x_\ell\), we have \(r\partial_y r=O(\rho^d)\)
and \(\partial_y\zeta_r\sim-d\rho^d/y\). Differentiating
\(\mathscr L_r=\lambda r^2(1-\zeta_r)/d\) gives
\[
 \partial_y\mathscr L_r=\frac{\lambda r^2\rho^d}{y}(1+o(1))
 \asymp I^2\rho^d\asymp
 \begin{cases}N^{4/5},&d=2,\\ N^{1/2},&d=3.\end{cases}
\]
The bounds for the continued fraction and the second term of
\(\Psi\) hold also in a fixed small complex neighborhood in \(y\).
At fixed \(m\), Cauchy's estimate bounds their contributions to
\(\partial_y\Psi\) by \(O(1+\rho^2 I^4/\alpha_R)=o(I^2\rho^d)\).
Indeed \(I^2\rho^d\to\infty\) and \(I^2\rho^{2-d}/\alpha_R\to0\).
Implicit differentiation gives
\(\partial_y\widetilde m=-\partial_y\Psi/\partial_m\Psi\asymp I^2\rho^d>0\).
As \(y\) runs from 1 to 2, the root therefore crosses each integer
at most once and varies by \(O(I^2(I/N)^d)\). Summing over the
\(O(I)\) rows excludes \(O(I+I^3(I/N)^d)=o(IN)\) pairs.

\item Let \(\lambda>1\). Then \(H_r^*\gtrsim I^2+m\), so
\eqref{eq:big} gives
\[
 |\alpha_R-\eta m|\le C(N^2/m+\rho^2m).
\]
Since \(N/m\to0\) and \(\rho\to0\), we have
\(m\sim\alpha_R/\eta\). With \(y=y_j\) fixed and \(x\) variable,
we write \eqref{eq:bad} as
\[
 \alpha_R-\eta m+\eta\delta_m(R)
 -\rho^2\,\frac{N_r^* H_R^*}{H_r^*}\,
 \frac{\mu_m(R)\mu_{m-1}(r)}{\mu_m(r)\mu_{m-1}(R)}=0,
\]
and denote the last two terms by \(\mathcal E(m,x)\).

Fix \(x_0\in[1,2]\) and set \(m_c=\alpha_R(x_0)/\eta\).
Consider \(|m-m_c|\le m_c/4\) and \(|x-x_0|\le a_1\), with
\(a_1>0\) small independently of \(j,N\). On this disk we use
the holomorphic functions of Lemma~\ref{lem:matched-grid} with
\(y=y_j\). By \eqref{eq:offset} and \eqref{eq:ar},
\(|r|\asymp I\), \(|R|\asymp N\) and
\(|\alpha_R|\asymp m_c\). The continued fraction gives
\[
 \mu_n(s)=(1+\lambda)n+p+O(N^2/m_c),\qquad
 H_r^*=\eta m+O(I^2+1),\qquad n=m-1,m .
\]
Each denominator \(H_r^*,\mu_m(r),\mu_{m-1}(R)\) therefore has
modulus at least \(c m_c\). Thus \(\mathcal E\) is holomorphic and
\[
 |\mathcal E|\le C(N^2/m_c+(I/N)^2m_c),\qquad
 |\partial_m\mathcal E|\le C(N^2/m_c^2+(I/N)^2)=o(1),
\]
where the second estimate holds on \(|m-m_c|\le m_c/8\)
by Cauchy's estimate in \(m\). Shrinking \(a_1\) ensures
\(|\alpha_R(x)/\eta-m_c|\le m_c/16\) by the uniform bounds
on the analytic radius functions. Thus
\(m\mapsto(\alpha_R(x)+\mathcal E(m,x))/\eta\) is a contraction
of the smaller disk into itself. Its fixed point, which is real
for real \(x\), depends holomorphically on \(x\). Every integer solution belongs
to this disk for large \(N\), since \(m\sim\alpha_R/\eta\) uniformly.
On overlapping real intervals the two fixed points are both
\(o(m_c)\) from \(\alpha_R(x)/\eta\), so they lie in each other's
disks and agree. By the identity theorem they also agree on the
complex overlaps. For the resulting root \(\widetilde m(x)\),
Cauchy's estimates in \(x\) on disks of half the radius give
\begin{equation}\label{eq:root-large}
 \widetilde m(x)=\frac{\alpha_R}{\eta}+O\!\left(\frac{N^2}{\alpha_R}+\rho^2\alpha_R\right),
\end{equation}
with the same error bound through four derivatives in \(x\),
uniformly in the column.

We now express the root as a function of the row index. Since
\(\widetilde s'(t)=\pi+O(I^{-2})>0\) by \eqref{eq:zero-path},
\(\widetilde s(t)/I\) stays in \([1,2]\) between the first and
last row indices. For these real values of \(t\), set \(f(t)=\widetilde
m(\widetilde s(t)/I)\), so a zero of \(T_m\) at row \(\ell\) requires
\(m=f(\ell)\) exactly. Writing
\(s=\pi(t+\sigma_0)\) and \(S=S_j\), we obtain from \eqref{eq:offset}
in the \(C^4\) norm with respect to \(t/I\)
\[
 r=s(1+O(I^{-2})),\qquad R=S(1+O(N^{-2}\vartheta_R)),\qquad
 \alpha_r/r^2=O(I^{-2}).
\]
Substituting \eqref{eq:ar} into \eqref{eq:root-large} gives, in the
same norm,
\[
 f(t)=\begin{cases}
 \displaystyle\frac{\lambda S^2}{\eta}\log(S/s)+o(N^2),&d=2,\\[5pt]
 \displaystyle\frac{\lambda S^2}{\eta}\left(S/s-1\right)+o(N^3/I),&d=3.
 \end{cases}
\]
For \(d=2\), the term \(S^2\log S\) disappears on differentiation,
so we need the error to be \(o(N^2)\) even though \(f\asymp N^2\log N\).
The error in \eqref{eq:root-large} is \(O(1+I^2\log N)\).
The term \(R^2\alpha_r/r^2\) and the change from \(r\) to \(s\)
in the logarithm after multiplication by \(S^2\) are \(O(N^2/I^2)\).
The change from \(R\) to \(S\) costs \(O(1)\) since
\(R-S=O((N\log N)^{-1})\).

For \(d=3\), the error in \eqref{eq:root-large} is \(O(1+IN)\).
The term \(R^3\alpha_r/r^3\) is \(O(N^3/I^3)\), and
\[
 \frac{R^3}{r}-R^2-\left(\frac{S^3}{s}-S^2\right)
 =\frac{R^3-S^3}{r}+\frac{S^3(s-r)}{rs}-(R^2-S^2).
\]
The terms on the right are \(O(N\rho/I)\), \(O(N^3/I^3)\) and
\(O(\rho)\), respectively, since \(\vartheta_R\asymp\rho\).
All these bounds hold through four derivatives in \(t/I\) by the
analytic estimates and the chain rule.

Each derivative in \(t\) contributes a factor \(I^{-1}\) to the
error bounds. The fourth derivatives of \(-\log(t+\sigma_0)\)
and \((t+\sigma_0)^{-1}\) are \(6(t+\sigma_0)^{-4}\) and
\(24(t+\sigma_0)^{-5}\), respectively. Hence
\[
 |f^{(4)}(t)|\asymp\begin{cases}
 N^2/I^4=N^{-4/5},&d=2,\\
 N^3/I^5=N^{-1/2},&d=3.
 \end{cases}
\]
Apply Lemma~\ref{lem:lattice} with \(K=4\), \(H=\log N\)
and \(\delta=0\). Since \(K(K-1)/2+K=10\), the determinant
condition holds in both dimensions by
\(H^{10}\sup|f^{(4)}|=O((\log N)^{10}N^{-1/2})=o(1)\).
Each interval of length \(H\) therefore contains only \(O(1)\)
integer pairs \((\ell,f(\ell))\). There are \(O(1+I/\log N)\)
intervals per column and \(O(N)\) columns, giving \(o(IN)\) exclusions.
\end{enumerate}

\end{proof}

\begin{table}[!htbp]
\centering\small
\caption{Total exclusion bounds for the array of matched radii.}\label{tab:loss}
\begin{tabular}{@{}lll@{}}
\toprule
Condition or angular range & Excluded entries as \(N\to\infty\) & Location\\
\midrule
Resonances in \eqref{eq:regular} & \(O(I^2+N^{5/3})=o(IN)\) & Lemma~\ref{lem:resonance-count}\\
Initial tests and \(2\le m<m_*\) & \(0\) for large \(N\) & Lemma~\ref{lem:fixed-orders}\\
\(m_*\le m\le C_0I\) & \(\le CIN/(m_*-1)+o(IN)\) & Lemma~\ref{lem:inner-count}\\
\(C_0I<m<R+2\) & \(O(N^{5/3})=o(IN)\) & Lemma~\ref{lem:outer-count}\\
\(m\ge R+2,\ \lambda=1\) & \(0\) for large \(N\) & Lemma~\ref{lem:outer-count}\\
\(m\ge R+2,\ \lambda<1\) & \(O(I+I^3(I/N)^d)=o(IN)\) & Lemma~\ref{lem:outer-count}\\
\(m\ge R+2,\ \lambda>1\) & \(O(N(1+I/\log N))=o(IN)\) & Lemma~\ref{lem:outer-count}\\
\bottomrule
\end{tabular}
\end{table}

\begin{proof}[Proof of Theorem~\ref{prop:admissible-pairs}]
Start with the exact matches of Lemma~\ref{lem:matched-grid}
and remove the resonant pairs counted in Lemma~\ref{lem:resonance-count}.
Fix \(C_0>4\) and a sufficiently large integer \(m_*\).
By Lemma~\ref{lem:fixed-orders}, every remaining pair satisfies
\eqref{eq:distinct-shapes} and \(G_{0,0}(r)\ne0\) and passes the
tests for \(2\le m<m_*\). For \(\lambda\ne1\) it also satisfies
\eqref{eq:initial} and \eqref{eq:low}.

After the exclusions in Lemmas~\ref{lem:inner-count} and~\ref{lem:outer-count},
each surviving pair satisfies \eqref{eq:T} if \(\lambda\ne1\),
by the equivalence of \(T_m=0\), \eqref{eq:bad} and \eqref{eq:clear}.
If \(\lambda=1\), no order \(m=n+1\ge2\) satisfies \eqref{eq:unit-test}, so
\[
 \sup_{n\ge1}\left|\frac{\rho\gamma_{n+1}}{\gamma_n}\right|
 \le\frac{\beta_*}{2}<\beta_*.
\]
Since \(\beta_*>2/\rho\) in this case by Lemma~\ref{lem:grid-spacing},
the surviving pairs meet all the requirements except possibly \(R/r>L\).

In fact the proportion of pairs satisfying the theorem tends
to one. Let \(P_0\) be the number of grid points failing at least
one of its requirements. Since \(R/r\asymp N^{3/10}\to\infty\)
uniformly, \(R/r>L\) holds throughout the grid for large \(N\).
The threshold for \(N\) and the \(o(IN)\) terms in the counts
may depend on \(m_*\). For each sufficiently large fixed \(m_*\),
Table~\ref{tab:loss} and \(P\asymp IN\) give
\[
 \limsup_{N\to\infty}\frac{P_0}{P}\le\frac{C'}{m_*-1}.
\]
The requirements defining \(P_0\) are independent of the cutoff,
and \(C'\) is uniform in \(m_*\). We may therefore let \(m_*\to\infty\)
to obtain \(P_0=o(P)\). In particular \(P_0<P\) for all sufficiently
large \(N\).
\end{proof}

\section{Proof of the main results}\label{sec:conclusion}\leavevmode
\begin{proof}[Proof of Theorem~\ref{thm:nested-counterexample}]
For fixed \(d,\lambda\), choose \(r,R\) by
Theorem~\ref{prop:admissible-pairs} with \(L=2\).
With \(\delta=1\), Theorem~\ref{prop:local-construction} gives
rescaled domains \(\widetilde D_1\Subset\widetilde D_2\) for
\(0<\eps<\eps_0\) and \(\tau\) in a fixed interval. Fix any such
\(\tau\), take \(\eps_0<1\) and set
\(Q(d,\lambda)=\eps_0^{-2}\), so that \(q>Q(d,\lambda)\) gives
\(0<\eps=q^{-1/2}<\eps_0\).

To recover the prescribed incident direction, choose a rotation
\(\mathsf Q\in SO(d)\) with \(\mathsf Q(1,0,\ldots,0)^\top=\hat{\mathbf d}\).
Write \(\widetilde U^\pm_{\widetilde D_j}\) and
\(\widetilde u^\infty_{\widetilde D_j}\) for the rescaled fields
and their far-field patterns. For any \(k>0\) define
\[
 D_j=(k\sqrt q)^{-1}\mathsf Q\widetilde D_j,\qquad
 U_{D_j}^\pm(\mathbf x)=\widetilde U_{\widetilde D_j}^\pm(k\sqrt q\,\mathsf Q^\top\mathbf x).
\]
The normal derivatives on both sides acquire the same factor
\(k\sqrt q\). Since \(\eps k\sqrt q=k\), the incident field
becomes \(p_{\hat{\mathbf d}}(\mathbf x)\).
By \eqref{eq:farfield},
\[
 u_{D_j}^\infty(\hat{\mathbf x})=(k\sqrt q)^{-(d-1)/2}
 \widetilde u_{\widetilde D_j}^\infty(\mathsf Q^\top\hat{\mathbf x}).
\]
Thus the two patterns agree and are nonzero in every direction.
The rotation and dilation preserve strict convexity, positive
curvatures and analyticity, and carry the symmetry axis to
\(\R\hat{\mathbf d}\).
\end{proof}

\begin{proof}[Proof of Corollary~\ref{cor:ratio}]
Given \(L>1\), Theorem~\ref{prop:admissible-pairs} provides
radii \(r,R\) satisfying \(R>Lr\), \eqref{eq:distinct-shapes}
and \(G_{0,0}(r)\ne0\).
For any \(\delta>0\), take
\[
 0<a<\min\{\delta,r,(R-Lr)/(L+1)\}.
\]
Apply Theorem~\ref{prop:local-construction} with \(a\) in place
of \(\delta\). Choose \(I,\eps_0\) as in Proposition~\ref{prop:variation}
and set
\(Q(d,\lambda,L,\delta)=\max\{Q(d,\lambda),\eps_0^{-2}\}\).
For \(q>Q(d,\lambda,L,\delta)\) and \(\tau\in I\), neither rescaled
domain is a ball and the two are not similar. Rotation and dilation
preserve both properties, and rotation also preserves the spherical
\(C^2\) norm in the radial estimate for \(k\sqrt q\,D_j\).
Our choice of \(a\) gives \(L(r+a)<R-a\), so
\[
 L\overline{\widetilde D_1}\subset\overline{B_{L(r+a)}}
 \subset B_{R-a}\subset\widetilde D_2.
\]
Dilation by \(L\) commutes with the change of variables, so
\(L\overline{D_1}\subset D_2\).
\end{proof}

\begin{proof}[Proof of Corollary~\ref{cor:family}]
Take \(I\) and \(Q\) as in the proof of Corollary~\ref{cor:ratio}.
The rotation and dilation in the proof of
Theorem~\ref{thm:nested-counterexample} preserve the \(C^1\) dependence
of the radial functions and the strict increase of \(|D_1(\tau)|\).
The far-field scaling formula above and Proposition~\ref{prop:variation}
show that the common pattern is \(C^1\) in \(\tau\) with values
in \(C(\Sp^{d-1})\), and its modulus has a nowhere vanishing
\(\tau\)-derivative in every fixed direction. Hence the curve is
regular and injective.
\end{proof}

\section{Discussion and open questions}\label{sec:discussion}

In Corollary~\ref{cor:ratio} the far-field pattern of a single
plane wave determines neither the shape nor the volume of the
medium. Yet in every pair we construct, one domain lies strictly
inside the other. How much of the geometry does the measurement
determine?

Fix \(k>0\), an incident direction \(\hat{\mathbf d}\in\Sp^{d-1}\)
and known material parameters \(q,\lambda>0\) with
\((q,\lambda)\ne(1,1)\). Consider bounded strictly convex domains
with real analytic boundary. If two such domains \(D_1,D_2\)
give the same nonzero far-field pattern \(g\), must
\(D_1\subseteq D_2\) or \(D_2\subseteq D_1\)?
In Corollary~\ref{cor:family} the pattern varies with the pair.
Can three distinct domains in this class give the same \(g\)?

To narrow the range of possible shapes, one can illuminate the
same medium from a second direction. With \(k,q,\lambda\) fixed,
do the far-field patterns for any two linearly independent incident
directions uniquely determine the domain in this class?

\section*{Statements and Declarations}
\noindent\textbf{Competing interests.} The authors declare no competing interests.

\section*{AI declaration}
We used ChatGPT (OpenAI) to help locate and check references and to
assist in developing and checking parts of the proofs. These include
the matching map and estimates for inward continuation in Section~\ref{sec:space},
the comparison of shapes and analysis of the far-field pattern in
Section~\ref{sec:der}, and the choice of radii and counting arguments
in Section~\ref{sec:unit}. Both ChatGPT and Gemini (Google) assisted
with drafting, reviewing and revising the manuscript. The authors
take responsibility for the results, proofs and references.

\raggedbottom
\phantomsection

\end{document}